\documentclass[11pt, reqno]{amsart}

\usepackage[hmargin=1.1in,vmargin=1.05in]{geometry}
\usepackage{amssymb,upref}
\usepackage{amsmath, amsthm}
\usepackage{enumerate, graphicx, float}
\usepackage{relsize, mathrsfs, upgreek}

\usepackage{color}
\usepackage{esint}
\definecolor{linkblue}{rgb}{0.04,0.19,0.69}
\usepackage[colorlinks=true,allcolors=linkblue,linktoc=all,
  bookmarksnumbered=true,bookmarksdepth=2]{hyperref}
\theoremstyle{plain}

\newtheorem{thm}{Theorem}[section]
\newtheorem{lem}[thm]{Lemma}
\newtheorem{coro}[thm]{Corollary}
\newtheorem{prop}[thm]{Proposition}

\theoremstyle{remark}

\newtheorem{remark}[thm]{Remark}
\numberwithin{equation}{section}

\newcommand{\thmref}[1]{Theorem~\ref{#1}}
 \newcommand{\lemref}[1]{Lemma~\ref{#1}}
 \newcommand{\corref}[1]{Corollary~\ref{#1}}
 
\newcommand{\remref}[1]{Remark~\ref{#1}}

\def\XXint#1#2#3{{\setbox0=\hbox{$#1{#2#3}{\int}$ }
\vcenter{\hbox{$#2#3$ }}\kern-.6\wd0}}

\newcommand{\la}{{\langle}}
\newcommand{\ra}{{\rangle}}

\newcommand{\bee}{\begin{equation}}
\newcommand{\eee}{\end{equation}}
\newcommand{\be}{\begin{equation*}}
\newcommand{\ee}{\end{equation*}}

\newcommand{\re}{\mathbb{R}}
\newcommand{\rn}{\mathbb{R}^n}

\newcommand{\sn}{\mathbb{S}^{n-1}}

\newcommand{\diam}[1]{{\rm diam}(#1)}

\newcommand{\dist}[1]{{\rm dist}(#1)}

\newcommand{\dx}{\, dx}

\DeclareMathOperator*{\esssup}{ess\,sup\,}

\begin{document}



\thanks{Partially supported by Simons Foundation grant MPS-TSM-00007229}

\address{Diego Maldonado, Kansas State University, Department of Mathematics. 138 Cardwell Hall, Manhattan, KS-66506, USA.} \email{dmaldona@ksu.edu}
\title[Relative mean oscillation and sharp $W^{2,p}$ estimates]{Sharp interior Hessian estimates for the Monge--Amp\`ere equation I: Relative mean oscillation and $W^{2,p}$ regularity on sections}
\author{Diego Maldonado}
\date{\today}

\begin{abstract}
Let $u\in C^1(\Omega)$ be a strictly convex Aleksandrov solution of
$\det D^2u=f\ge0$ in dimension $n\ge2$. Suppose that
$\delta_R:=(\fint_R|(f/f_R)^{1/n}-1|^n)^{1/n}\le\varepsilon$ on a section
$S_0=S_u(x_0,h_0)\Subset\Omega$ and on every section $R\Subset S_0$,
where $f_R$ is the mean of $f$ on $R$. If $0\le\varepsilon\le\varepsilon_*(n)$,
then for every $0<h\le h_0$ the mean oscillation of $D^2u$ on
$S=S_u(x_0,h)$ is at most
$C(n)(\sqrt{h/h_0}+\varepsilon)\fint_S\|D^2u\|$.
Both orders are sharp in every dimension. If the centered density oscillation
decays as $(h/h_0)^\theta$, the relative Hessian oscillation has sharp order
$(h/h_0)^{\min\{\theta,1/2\}}$, with an additional logarithmic factor at $\theta=1/2$.
Relative intrinsic VMO of $f$ implies relative section VMO of $D^2u$ and local
$W^{2,p}$ regularity for every $1<p<\infty$. It is characterized by vanishing
mean $n$th-power deviation of the Hessian from the identity after normalization
by its sectional mean matrix.
For each $p>1$, the bound $\varepsilon\le c_n/p$ yields a reverse
H\"older estimate for $\|D^2u\|$ with the same dimensional constant for
every admissible $p$. The order $p^{-1}$ is sharp, with an explicit upper bound for the optimal threshold. For a prescribed height modulus $\omega$ of $\delta_R$ we estimate
the distribution of $\|D^2u\|$ through $\int_h^H\omega(s)\,ds/s$.
When $\omega(h)/\sqrt h$ is nonincreasing at small heights, the Dini
condition is necessary and sufficient for local boundedness of the
Hessian for every solution with that modulus.
\end{abstract}

\maketitle
\enlargethispage{4pt}
\tableofcontents

\section{Introduction and main results}
We study the interior regularity of strictly convex
Aleksandrov solutions $u$ of the Monge--Amp\`ere equation $\det D^2u=f$.
In \cite{Caffarelli}, Caffarelli proved that if the density $f$ is positive
and continuous, then $u\in W^{2,p}_{\rm loc}$ for every $1<p<\infty$.
Even for such a density, the Hessian $D^2u$ can be unbounded.
In \cite[Theorem~A]{Huang2006}, Huang estimated the mean oscillation of $D^2u$
on interior balls in terms of the modulus of continuity of $f$.
In \cite[Theorem~B(i)]{Huang2009}, he obtained vanishing mean oscillation
of $D^2u$ on interior balls under the two-sided bounds $\lambda\le f\le\Lambda$,
where $0<\lambda\le\Lambda$ are constants, and a
decay condition on its mean oscillation over the Monge--Amp\`ere sections of $u$.

Here the density $f$ may have zero essential infimum or infinite
essential supremum on an interior section. For a section $S$, let
$f_S:=\fint_S f\dx$ be the average of $f$ over $S$ with respect to Lebesgue measure, and quantify the oscillation of $f$ by
\[
 \delta_S:=\operatorname{osc}_n(f;S):=\left(\fint_S\left|(f/f_S)^{1/n}-1\right|^n\dx\right)^{1/n}.
\]
The relative oscillation of $f$ controls both the mean oscillation and the integrability of $D^2u$.
Theorem~\ref{thm:relative-hessian} estimates the mean oscillation of $D^2u$
relative to the average of $\|D^2u\|$ on the same section. Normalizing instead by the
mean matrix $(D^2u)_S$ yields the converse characterization in Proposition~\ref{prop:relative-converse}.
For each $p>1$,
\thmref{thm:rh} shows that $\delta_R\le c_n/p$ on an interior section and
its subsections suffices for an interior $W^{2,p}$ estimate. The order
$p^{-1}$ is sharp, and the reverse H\"older constant $C_{\mathrm{RH}}(n)$
is the same for every admissible $p$.
\corref{cor:localized-sharp} requires the $c_n/p$ bound only at small heights and at centers in the inner eighth of the given section.
For densities with vanishing relative oscillation, \thmref{thm:orlicz}
bounds the distribution of $\|D^2u\|$ in terms of the integral of the
prescribed modulus. For moduli with $\omega(h)/\sqrt h$ nonincreasing at
small heights, the Dini condition characterizes local boundedness of the
Hessian for every solution in this class.

Fix $n\ge2$ and a nonempty open convex set $\Omega\subset\rn$.
Let $u\in C^1(\Omega)$ be strictly convex. We write $D^2u(x)$ for
its Aleksandrov Hessian at points of twice differentiability and
$D_s^2u$ for the singular part of its distributional Hessian.
Write $\|B\|$ for the operator norm of $B\in\mathbb R^{n\times n}$.
For $x,y\in\Omega$ set
\[
 \delta_u(x,y):=u(y)-u(x)-\la\nabla u(x),y-x\ra.
\]
The Monge--Amp\`ere section of $u$ centered at $x \in \Omega$ and with height $h > 0$ is the open convex set
$$
S_u(x,h):=\{y\in\Omega:\delta_u(x,y)<h\}.
$$
For a set $S\subset\rn$, we write $S\Subset\Omega$ if its closure
$\overline S$ is compact and contained in $\Omega$. A subsection of $S$ is a section $R\Subset S$, with arbitrary center.  For $S=S_u(x,h)$ and $0<\sigma<1$, we write $S^\sigma:=S_u(x,\sigma h)$. 
Let $f\in L^1_{\mathrm{loc}}(\Omega)$ be nonnegative. We say that $u$ is a
strictly convex Aleksandrov solution of $\det D^2u=f$ in $\Omega$ if
\begin{equation}\label{eq:aleksandrov}
 \mu_u(E):=|\nabla u(E)|=\int_Ef\dx\qquad\forall E\subset\Omega\text{ Borel},
\end{equation}
and we call $\mu_u$ the Monge--Amp\`ere measure of $u$.
By \eqref{eq:aleksandrov}, $\mu_u$ is absolutely continuous with respect to $dx$,
so $|\nabla u(E)|=0$ whenever $E\subset\Omega$ has Lebesgue measure zero.
The area formula for the injective map $\nabla u$ then gives $f=\det D^2u$
almost everywhere in $\Omega$.
We use the same notation $f_E$ and $\operatorname{osc}_n(f;E)$ on any
measurable $E\subset\Omega$ with $0<|E|<\infty$ and $0<\int_E f\dx<\infty$.
For every $S=S_u(x,h)\Subset\Omega$, the Aleksandrov maximum principle
\cite[Theorem~1.4.2]{Gutierrez}, applied to $\delta_u(x,\cdot)-h$ on $S$,
yields $h^n\le C(n)(\diam{S})^n\int_S f\dx$.
Thus $0<f_S<\infty$, since $f\in L^1_{\mathrm{loc}}(\Omega)$.

For every measurable set $S\subset\rn$ with $0<|S|<\infty$
and every nonnegative $f\in L^1(S)$ with $f_S>0$, define
\[
 \eta_f(S):=\fint_S\left|\frac{f}{f_S}-1\right|\dx.
\]
For every nonempty open set $U\Subset\Omega$ and every $\rho>0$, define
\[
 \mathcal V_{f,U}(\rho):=
 \sup_{\substack{x\in U,\ 0<h\le\rho\\S_u(x,h)\Subset U}}
 \eta_f(S_u(x,h)).
\]
We say that $f$ has \emph{relative intrinsic VMO} on the sections
of $u$ if
\begin{equation}\label{eq:relative-vmo-definition}
 \lim_{\rho\downarrow0}\mathcal V_{f,U}(\rho)=0
 \quad\forall U\Subset\Omega\text{ nonempty and open}.
\end{equation}

For an integrable Hessian on $S$, write $(D^2u)_S:=\fint_S D^2u\dx$.

\subsection{Relative mean oscillation on sections}
\begin{thm}[Relative oscillation of the Hessian]\label{thm:relative-hessian}
Let $n\ge2$, let $\Omega\subset\rn$ be a nonempty open convex set, and let
$f\in L^1_{\mathrm{loc}}(\Omega)$ be nonnegative. Let $u\in C^1(\Omega)$
be a strictly convex Aleksandrov solution of $\det D^2u=f$ in $\Omega$.
There exist $\tau,\varepsilon_*\in(0,1)$, $\tau_0\in(0,1/8)$ and $C_{\mathrm{rel}}>0$,
depending only on $n$, with the following property. Fix $x\in\Omega$ and
$h_0>0$ such that $S_0:=S_u(x,h_0)\Subset\Omega$.
Suppose that $0\le\varepsilon\le\varepsilon_*$ and that
\begin{equation}\label{eq:relative-parent-hypothesis}
 \delta_R\le\varepsilon\qquad
 \text{for }R=S_0\text{ and every section }R\Subset S_0.
\end{equation}
Then $u\in W^{2,1}_{\mathrm{loc}}(S_0)$ and, for $S=S_u(x,h)$,
\begin{equation}\label{eq:relative-hessian-rate}
 \frac{\fint_S\|D^2u-(D^2u)_S\|\dx}{\fint_S\|D^2u\|\dx}
 \le C_{\mathrm{rel}}\bigl(\sqrt{h/h_0}+\varepsilon\bigr)
 \qquad\forall\,0<h\le h_0.
\end{equation}
For every integer $j\ge0$ put $S_j:=S_u(x,\tau^jh_0)$. For every integer $k\ge1$,
the estimate at $h=\tau^kh_0$ holds with $\max_{0\le j\le k}\delta_{S_j}$ in place of $\varepsilon$.
More precisely, there is $C=C(n)$ such that, with
$L_{j,k}:=\exp(C\sum_{i=j}^k\delta_{S_i})$ for $0\le j\le k$,
\begin{equation}\label{eq:relative-scale-by-scale}
 \frac{\fint_{S_k}\|D^2u-(D^2u)_{S_k}\|\dx}{\fint_{S_k}\|D^2u\|\dx}
 \le C\left(L_{0,k}\tau^{k/2}+
 \sum_{j=0}^{k-1}L_{j,k}\tau^{(k-1-j)/2}\delta_{S_j}\right)
 \quad\forall\,k\ge1.
\end{equation}
For \eqref{eq:relative-hessian-rate} and \eqref{eq:relative-scale-by-scale} alone, with $D^2u$ replaced by the density $D^2_{\rm ac}u$ of the Hessian measure, it suffices to assume
\begin{equation}\label{eq:centered-small}
 \delta_{S_u(x,t)}\le\varepsilon\qquad\forall\,0<t\le h_0 .
\end{equation}
Under \eqref{eq:relative-parent-hypothesis} we also have the following conclusions.
On each section $S_u(y,t)\Subset S_0$, \eqref{eq:relative-hessian-rate}
holds with center $y$ and initial height $t$. In particular, $t=\tau_0h_0$
is admissible for every $y\in S_0^{1/8}$.
If $f$ satisfies \eqref{eq:relative-vmo-definition}, then
$u\in W^{2,1}_{\mathrm{loc}}(\Omega)$ and $D^2u$ has relative section VMO, that is,
\begin{equation}\label{eq:relative-hessian-vmo}
 \lim_{s\downarrow0}
 \sup_{\substack{x\in U,\ 0<h\le s\\S=S_u(x,h)\Subset U}}
 \frac{\fint_S\|D^2u-(D^2u)_S\|\dx}{\fint_S\|D^2u\|\dx}=0
 \qquad\forall U\Subset\Omega\text{ nonempty and open}.
\end{equation}

\begin{samepage}
In addition, given a function $\Theta:(0,\varepsilon_*]\to[0,\infty)$,
the following are equivalent.
\begin{enumerate}[(i)]
\item $\displaystyle\inf_{0<\varepsilon\le\varepsilon_*}
       \frac{\Theta(\varepsilon)}{\varepsilon}>0$.
\item There exists $A>0$ such that for every $0<\varepsilon\le\varepsilon_*$,
every solution $u$ and section $S_0$ satisfying \eqref{eq:relative-parent-hypothesis}
under the hypotheses above, and every $0<h\le h_0$, \eqref{eq:relative-hessian-rate}
holds with $A\Theta(\varepsilon)$ in place of $\varepsilon$ on the right-hand side.
\end{enumerate}
\end{samepage}
\end{thm}

\begin{remark}[Sharpness in height and in density oscillation]\label{rem:hessian-oscillation-comparison}
The two terms in \eqref{eq:relative-hessian-rate} are separately sharp in
every dimension $n\ge2$. Even for $f\equiv1$, the relative mean oscillation
of $D^2u$ can have order $\sqrt{h/h_0}$ as $h\downarrow0$ with $h_0$ fixed,
as in Proposition~\ref{prop:height-sharp}. For each
$0<\varepsilon\le\varepsilon_*$, a density taking only the values $1$ and
$1+\varepsilon$ yields relative mean oscillation of order $\varepsilon$
on every section centered at the origin (proof of the equivalence in
\thmref{thm:relative-hessian}).
\end{remark}

\begin{coro}[Sharp relative oscillation for a power of the height]\label{cor:relative-powers}
Assume the solution hypotheses of \thmref{thm:relative-hessian}, $S_0\Subset\Omega$, \eqref{eq:centered-small} with $\varepsilon\le\varepsilon_*$, and
$\delta_{S_u(x,t)}\le K(t/h_0)^\theta$ for $0<t\le h_0$, with $K,\theta>0$.
Write $D^2u=D^2_{\rm ac}u$ in this estimate. Then for $S=S_u(x,h)$ and $s=h/h_0$,
\begin{equation}\label{eq:relative-powers}
 \frac{\fint_S\|D^2u-(D^2u)_S\|\dx}{\fint_S\|D^2u\|\dx}
 \le C(n,K,\theta)
 \begin{cases}
 s^\theta,&0<\theta<1/2,\\
 \sqrt{s}\,[1+\log(1/s)],&\theta=1/2,\\
 \sqrt{s},&\theta>1/2
 \end{cases}
 \qquad\forall\,0<h\le h_0.
\end{equation}
Each order is attained at the origin by a uniformly convex solution in every dimension.
\end{coro}

\begin{remark}
\thmref{thm:relative-hessian} controls the mean oscillation of each
directional second derivative relative to its own mean, with the same
bound in every direction. Indeed, with $M:=(D^2u)_S$, one has
\begin{equation}\label{eq:affine-mean}
 \fint_S\|M^{-1/2}D^2u M^{-1/2}-I\|\dx
 \le n C_{\rm rel}(\sqrt{h/h_0}+\varepsilon).
\end{equation}
Here $M>0$, since $e^{\mathsf T}Me=0$ for a unit vector would imply
$\partial_{ee}u=0$ distributionally in $S$ and affinity on almost every interior segment parallel to $e$.
Apply \eqref{eq:relative-hessian-rate} to $u(M^{-1/2}y)$.
The sectional heights and density oscillations are preserved, the transformed
mean matrix equals $I$, and the mean norm is at most its trace $n$.
\end{remark}

\begin{remark}[Comparison of relative and absolute oscillation]

In \cite[Theorem~B(i)]{Huang2009}, Huang estimated the absolute mean oscillation
of $D^2u$ on interior balls for solutions with zero boundary values on a
normalized convex domain. In \thmref{thm:relative-hessian}, the estimate is
relative to $\fint_S\|D^2u\|\dx$ on each section $S$. In the table below,
Huang's modulus $\psi$ is continuous and nondecreasing,
$\psi(r)>0$ for $r>0$, and $\psi(r)\log(4/r)\to0$ as $r\downarrow0$.
For some $0<\gamma<1$ and $K\ge1$ it satisfies
$r^\gamma/\psi(r)\le K s^\gamma/\psi(s)$ for $0<r\le s$.
Fix an open set $U\Subset\Omega$. In the middle column the oscillation bound
on $f$ is assumed on every section $R\Subset\Omega$ centered in $U$.
For each $0<\beta<1$, the Hessian estimate holds on $B_r(x)$ for every
$x\in U$ and all sufficiently small $r>0$. In the last column the
oscillation bound is assumed on $R=S_0$ and every section $R\Subset S_0$,
and $S=S_u(x,h)$ with $0<h\le h_0$.

\begin{center}
\small
\renewcommand{\arraystretch}{1.55}
\begin{tabular*}{\linewidth}{@{\extracolsep{\fill}}lcc@{}}
\hline
 & \cite[Theorem~B(i)]{Huang2009} & \thmref{thm:relative-hessian} \\
\hline\hline
Density & $0<\lambda\le f\le\Lambda$ & $f\ge0\ \text{and}\ f\in L^1_{\rm loc}(\Omega)$ \\
Oscillation of $f$
 & $\operatorname{mosc}^{(n)}_R f\le L_U\psi(\diam{R})$
 & $\operatorname{osc}_n(f;R)\le\varepsilon\le\varepsilon_*$ \\
Hessian estimate
 & $\begin{gathered}
 \fint_{B_r(x)}\|D^2u-(D^2u)_{B_r(x)}\|\dx\\[-1pt]
 \le C_{U,\beta}(\log(4/r))^{\beta-1}
 \end{gathered}$
 & $\begin{gathered}
 \dfrac{\fint_S\|D^2u-(D^2u)_S\|\dx}{\fint_S\|D^2u\|\dx}\\[2pt]
 \le C_{\mathrm{rel}}\bigl(\sqrt{h/h_0}+\varepsilon\bigr)
 \end{gathered}$ \\
\hline
\end{tabular*}
\end{center}

In \cite[Theorem~A]{Huang2006}, Huang obtained local VMO of $D^2u$ on balls
for continuous positive $f$ satisfying $\omega_f(r)\log(1/r)\to0$ as $r\downarrow0$. In \thmref{thm:relative-hessian},
$\mathcal V_{f,U}(\rho)\to0$ as $\rho\downarrow0$ for every open $U\Subset\Omega$ implies
\eqref{eq:relative-hessian-vmo}. 

\end{remark}

\begin{prop}[Relative density VMO and normalization by the mean Hessian]\label{prop:relative-converse}
Let $n\ge2$, let $\Omega\subset\rn$ be nonempty, open and convex, and let
$u\in C^1(\Omega)$ be a strictly convex Aleksandrov solution of \eqref{eq:aleksandrov}
with $0\le f\in L^1_{\rm loc}(\Omega)$. For every section $S\Subset\Omega$, let
$M_S:=(D^2u)_S$ and $B_S:=M_S^{-1/2}D^2u\,M_S^{-1/2}$. The matrix $M_S$ is positive definite.
For $1\le q<\infty$ set
\[
 e_q(S):=\left(\fint_S\|B_S-I\|^q\dx\right)^{1/q}.
\]
Then the following conditions are equivalent. In \textup{(ii)} and \textup{(iii)},
$e_q(S)\to0$ means that for every nonempty open $U\Subset\Omega$ the supremum over
$S=S_u(x,h)\Subset U$ with $x\in U$ and $0<h\le s$ tends to zero as $s\downarrow0$.
\begin{enumerate}[\rm (i)]
\item $f$ has relative intrinsic VMO as in \eqref{eq:relative-vmo-definition}.
\item $e_n(S)\to0$.
\item $e_q(S)\to0$ for every $1\le q<\infty$.
\end{enumerate}
More precisely, on every section with $e_n(S)<1$,
\begin{equation}\label{eq:affine-vmo-converse}
 \delta_S\le\frac{2e_n(S)}{1-e_n(S)} .
\end{equation}
For the normalization by $\fint_S\|D^2u\|\dx$ in \eqref{eq:relative-hessian-vmo},
there exists a solution satisfying both \eqref{eq:relative-hessian-vmo} and
\eqref{eq:relative-parent-hypothesis} for which \textup{(i)} fails.
\end{prop}

\subsection{Reverse H\"older estimates on sections}
\begin{thm}[Sharp reverse H\"older estimate]\label{thm:rh}
Let $n\ge2$, let $\Omega\subset\rn$ be a nonempty open convex set, and let
$f\in L^1_{\mathrm{loc}}(\Omega)$ be nonnegative. Let $u\in C^1(\Omega)$
be a strictly convex Aleksandrov solution of $\det D^2u=f$ in $\Omega$.
There exist $c_n,C_{\mathrm{RH}}(n)>0$, depending only on $n$, with the following property.
Fix $x_0\in\Omega$ and $h_0>0$ with $S_0:=S_u(x_0,h_0)\Subset\Omega$.
Set
\begin{equation}\label{eq:small-osc-def}
 \varepsilon:=\max\left\{\operatorname{osc}_n(f;S_0),
 \sup_{\substack{y\in S_0,\ t>0\\ S_u(y,t)\Subset S_0}}
            \operatorname{osc}_n(f;S_u(y,t))\right\}.
\end{equation}
Fix $p>1$ and assume that
\begin{equation}\label{eq:small-osc}
 \varepsilon\le\varepsilon_p:=\frac{c_n}{p}.
\end{equation}
Then $f>0$ almost everywhere in $S_0$, $u\in W^{2,p}_{\mathrm{loc}}(S_0)$, and
\begin{equation}\label{eq:rh}
 \left(\fint_{S_0^{1/8}}\|D^2u(x)\|^p\dx\right)^{1/p}\le C_{\mathrm{RH}}(n) \fint_{S_0^{1/8}}\|D^2u(y)\|\,dy.
\end{equation}

In addition, given a function $d:(1,\infty)\to[0,\infty)$, set
$M_d:=\sup_{p>1}p\,d(p)$. Then the following are equivalent.
\begin{enumerate}[(i)]
\item $M_d<\infty$.
\item There exists $a>0$ such that for every
$p>1$, every strictly convex $C^1$ Aleksandrov solution as above, and
every section $S_0=S_u(x_0,h_0)\Subset\Omega$ for which the oscillation
in \eqref{eq:small-osc-def} satisfies $\varepsilon\le a\,d(p)$, one has
$f>0$ almost everywhere in $S_0$, $u\in W^{2,p}_{\rm loc}(S_0)$, and
\eqref{eq:rh} with the same $C_{\mathrm{RH}}(n)$.
\end{enumerate}
If $0<M_d<\infty$, one may take $a=c_n/M_d$ in \textup{(ii)}, and every
admissible $a$ satisfies $a\le C_{\rm up}(n)/M_d$, with $C_{\rm up}(n)$ given in \corref{cor:necessary-thresholds}. If $M_d=0$, every $a>0$ is
admissible.
\end{thm}

\begin{remark}\label{rem:individual-rh}
If $0<\varepsilon<c_n$, then \eqref{eq:small-osc} holds for every
$1<p\le c_n/\varepsilon$. Applying Chebyshev's inequality to
\eqref{eq:rh} at $p=c_n/\varepsilon$ yields
\begin{equation}\label{eq:hessian-distribution}
 \frac{\big|\big\{x\in S_0^{1/8}:\|D^2u(x)\|>
 t\fint_{S_0^{1/8}}\|D^2u(y)\|\,dy\big\}\big|}{|S_0^{1/8}|}
 \le \min\left\{1,\left(\frac{C_{\mathrm{RH}}(n)}{t}\right)^{c_n/\varepsilon}\right\}
 \qquad\forall t>0.
\end{equation}

Proposition~\ref{prop:distribution-sharp} provides, for every sufficiently large $p$, a solution with
$1/2\le f\le3/2$ and $\varepsilon\asymp_n p^{-1}$ for which the left-hand
side of \eqref{eq:hessian-distribution} is comparable to $t^{-p}$ for every
$t\ge2$. Thus the exponent in \eqref{eq:hessian-distribution} has optimal
order $\varepsilon^{-1}$ even under these density bounds.

For $\varepsilon=0$, \eqref{eq:rh} holds for all $p>1$ with the same
$C_{\mathrm{RH}}(n)$. Letting $p\to\infty$ yields
\[
 \esssup_{x\in S_0^{1/8}}\|D^2u(x)\|
 \le C_{\mathrm{RH}}(n)\fint_{S_0^{1/8}}\|D^2u(y)\|\,dy .
\]

The equivalence in \thmref{thm:rh} shows that $p^{-1}$ is the sharp order
of the oscillation threshold in \eqref{eq:small-osc} for an estimate uniform
over all solutions and sections. For $d(p)=1/p$, one has $M_d=1$ and may
take $a=c_n$. For $d(p)=\log(1+p)/p$, the coordinate power in
Proposition~\ref{prop:coordinate-power} with $\varsigma=1/p$ satisfies
$\delta_R\le K_n/p$ on every section for all sufficiently large $p$.
Nevertheless $u_{11}=|x_1|^{-1/p}$ fails to belong
to $L^p$ on every section centered at the origin.
Even within $1/2\le f\le3/2$, the threshold has order $p^{-1}$ for large $p$
by Proposition~\ref{prop:distribution-sharp}.

For an individual solution, \eqref{eq:rh} can hold for every $p>1$ with
$\varepsilon>0$. Indeed, on $\Omega=(1/2,1)\times\mathbb R^{n-1}$ take
$u(x)=x_1^3/6+|x'|^2/2$, where $x=(x_1,x')$.
Then $D^2u=\operatorname{diag}(x_1,I_{n-1})$ and $f(x)=x_1$, so
$\lVert D^2u\rVert=1$ throughout $\Omega$ and $\operatorname{osc}_n(f;S_0)>0$
on every section $S_0\Subset\Omega$.
\end{remark}

\begin{remark}[Huang's interior $L^p$ estimate]\label{rem:huang-interior-lp}
For a section $R\Subset\Omega$, write
$\operatorname{mosc}^{(n)}_R f:=(\fint_R|f-f_R|^n\dx)^{1/n}$. If
$0<\lambda\le f\le\Lambda$ on $R$, the mean value theorem applied to
$t^{1/n}$ between $f(x)$ and $f_R$ yields
\[
 \frac{\operatorname{mosc}^{(n)}_R f}{n\Lambda}\le\operatorname{osc}_n(f;R)
 \le\frac{\operatorname{mosc}^{(n)}_R f}{n\lambda}.
\]
Huang's oscillation hypothesis holds on every section $R\Subset\Omega$.
In \thmref{thm:rh} the hypothesis is imposed on $R=S_0$ and every section
$R\Subset S_0$. The last three rows specialize both estimates to
$1/2\le f\le3/2$ and $\operatorname{mosc}^{(n)}_R f\le a$ on the respective
families of sections, with $a>0$ sufficiently small. In the proof of \cite[Theorem~A]{Huang2009}, using
\cite[Theorem~6.3, (6.12) and (6.13)]{Huang2009}, Huang sums the Hessian
distribution estimate under $2a^{\delta_0/2}M^{2p(n-1)}<1$, with $M>1$
and $\delta_0>0$ fixed for these density bounds. In Huang's normalized Dirichlet problem, $\Omega_{1/2}=\{u<\tfrac12\min_\Omega u\}$.
The $L^p$ bound in the left column is \cite[(6.13)]{Huang2009}, obtained in the proof
of \cite[Theorem~A]{Huang2009} by iterating \cite[Theorem~6.3]{Huang2009} in
\cite[(6.12)]{Huang2009}.

\begin{center}
\small
\renewcommand{\arraystretch}{1.45}
\begin{tabular*}{\linewidth}{@{\extracolsep{\fill}}lcc@{}}
\hline
 & \cite[Theorem~6.3 and (6.13)]{Huang2009} & \thmref{thm:rh} \\
\hline\hline
Density hypothesis
 & $0<\lambda\le f\le\Lambda<\infty$ & $f\ge0\ \text{and}\ f\in L^1_{\rm loc}(\Omega)$ \\
Sectional oscillation
 & $\operatorname{mosc}^{(n)}_R f\le a$ & $\operatorname{osc}_n(f;R)\le c_n/p$ \\
\hline
Sufficient $a$ for $p>1$
 & $a<2^{-2/\delta_0}M^{-4(n-1)p/\delta_0}$ & $a\le nc_n/(2p)$ \\
Exponents for fixed $a$
 & $1<p<\dfrac{\log(1/(2a^{\delta_0/2}))}{2(n-1)\log M}$
 & $1<p\le\dfrac{nc_n}{2a}$ \\[3pt]
Hessian estimate
 & $\lVert D^2u\rVert_{L^p(\Omega_{1/2})}\le C(n,p,a)$
 & $\begin{gathered}
 \bigl(\fint_{S_0^{1/8}}\lVert D^2u\rVert^p\bigr)^{1/p}\\[-1pt]
 \le C_{\mathrm{RH}}(n)\fint_{S_0^{1/8}}\lVert D^2u\rVert
 \end{gathered}$ \\
\hline
\end{tabular*}
\end{center}
If $2a^{\delta_0/2}M^{2p(n-1)}\le1/2$, the geometric sum in
\cite[(6.12)--(6.13)]{Huang2009} is at most two.
The right column uses the same $C_{\mathrm{RH}}(n)$ for every indicated $p$.
For $1/2\le f\le3/2$, the order $p^{-1}$ in that column is optimal
also for $\operatorname{mosc}^{(n)}_R f$, by Proposition~\ref{prop:distribution-sharp}.
\end{remark}
\begin{coro}[Localization of the sharp threshold]\label{cor:localized-sharp}
Let $u,f$ and $S_0=S_u(x_0,h_0)\Subset\Omega$ be as in \thmref{thm:rh}, and fix $p>1$.
Let $\tau_0$ be the constant of
\thmref{thm:relative-hessian}, and let $c_n$ be the constant of \thmref{thm:rh}.
Suppose $\eta_f(R)\le2^{-n}$ for $R=S_0$ and every section $R\Subset S_0$, and
\begin{equation}\label{eq:localized-sharp}
 \delta_{S_u(y,t)}\le c_n/p\qquad\forall y\in S_0^{1/8},\quad\forall\,0<t\le\tau_0h_0 .
\end{equation}
Then \eqref{eq:rh} holds with the same $C_{\mathrm{RH}}(n)$.
\end{coro}
\begin{coro}[Directional second derivatives]\label{cor:directional-rh}
Under the hypotheses of \thmref{thm:rh}, let $p>1$ satisfy \eqref{eq:small-osc}.
Then, with $C_{\mathrm{RH}}(n)$ as in \eqref{eq:rh},
\begin{equation}\label{eq:directional-rh}
 \left(\fint_{S_0^{1/8}}\la D^2u(x)e,e\ra^p\dx\right)^{1/p}
 \le C_{\mathrm{RH}}(n)\fint_{S_0^{1/8}}\la D^2u(x)e,e\ra\dx
 \qquad\forall e\in\sn .
\end{equation}
For $S=S_0^{1/8}$ and $M=(D^2u)_S$, one also has
$(\fint_S\|M^{-1/2}D^2u\,M^{-1/2}\|^p\dx)^{1/p}\le n C_{\mathrm{RH}}(n)$.
\end{coro}
\begin{coro}[Small relative mean oscillation]\label{cor:relative-vmo}
Let $n\ge2$, let $\Omega\subset\rn$ be a nonempty open convex set, and let
$f\in L^1_{\mathrm{loc}}(\Omega)$ be nonnegative. Let $u\in C^1(\Omega)$
be a strictly convex Aleksandrov solution of $\det D^2u=f$ in $\Omega$.
Given $p>1$ and a nonempty open set $U\Subset\Omega$, suppose
that there exists $\rho_p>0$ such that
\[
 \mathcal V_{f,U}(\rho_p)\le\varepsilon_p^n,
\]
where $\varepsilon_p$ is the threshold in \thmref{thm:rh}.
Then \eqref{eq:rh} holds
for every $x_0\in U$ and $0<h_0\le\rho_p$ such that
$S_0:=S_u(x_0,h_0)\Subset U$.
In particular, $u\in W^{2,p}_{\mathrm{loc}}(U)$. If
\eqref{eq:relative-vmo-definition} holds, then $u\in W^{2,p}_{\rm loc}(\Omega)$
for every $1<p<\infty$.
\end{coro}

Condition \eqref{eq:relative-vmo-definition} is equivalent to uniform vanishing
of $\delta_S$ over the same families of sections (\lemref{lem:density-oscillation}).
For a fixed $p>1$, the hypothesis $\mathcal V_{f,U}(\rho_p)\le(c_n/p)^n$
ensures $\delta_S\le c_n/p$ on each such section through $\delta_S^n\le\eta_f(S)$.
\subsection{An Orlicz estimate for the Hessian}\label{subsec:orlicz}

\begin{thm}[Distribution of the Hessian for a prescribed section modulus]\label{thm:orlicz}
Let $u$ and $f$ satisfy the solution hypotheses of \thmref{thm:rh}.
Let $U\Subset\Omega$ be nonempty and open. Suppose $\omega:(0,1]\to(0,\infty)$
is nondecreasing, $\omega(h)\to0$ as $h\downarrow0$, and there exists
$h_U\in(0,1]$ such that
\begin{equation}\label{eq:orlicz-height}
 \delta_{S_u(x,h)}\le\omega(h)
 \qquad\forall\,x\in U,\quad\forall\,0<h\le h_U\ \text{with }S_u(x,h)\Subset U .
\end{equation}
For $0<h\le H\le1$ put $I_H(h):=\int_h^H\omega(s)\,ds/s$.
Then $u\in W^{2,1}_{\rm loc}(U)$. For every nonempty compact $K\subset U$
there exist $H\in(0,h_U]$, $A_K\ge1$ and $C_K<\infty$ with the following
properties. The constants $C(n)$ and $\kappa_n>0$ depend only on $n$.
\begin{enumerate}[\rm (i)]
\item If $I_H(0):=\lim_{h\downarrow0}I_H(h)<\infty$, then
$\operatorname*{ess\,sup}_{x\in K}\|D^2u(x)\|\le A_K\exp(C(n)I_H(0))$.
\item If $I_H(0)=\infty$, let $h_t\in(0,H]$ be determined by
$I_H(h_t)=\kappa_n\log(t/A_K)$ for $t\ge A_K$.
Then
\begin{equation}\label{eq:inverse-tail}
 |K\cap\{\|D^2u\|>t\}|\le C_K(h_t/H)^n\qquad\forall t\ge A_K .
\end{equation}
\end{enumerate}
In addition, given $\omega$ as above such that $r\mapsto\omega(r^2)/r$
is nonincreasing for all sufficiently small $r>0$, the following are equivalent.
\begin{enumerate}[\rm (i)]
\item $\displaystyle\int_0^1\omega(h)\,\frac{dh}{h}<\infty$.
\item For every $u,f$ as in \thmref{thm:rh} and every nonempty open
$U\Subset\Omega$ on which \eqref{eq:orlicz-height} holds with this $\omega$,
one has
$\lVert D^2u\rVert\in L^\infty_{\rm loc}(U)$.
\end{enumerate}

When $I_1(0)=\infty$, the order of $\log(1+\|D^2u\|)$ in decreasing
rearrangement is also sharp. For compact $K\subset U$ of positive measure, let
\[
 (\|D^2u\|)^*_K(s):=\inf\{t\ge0:|K\cap\{\|D^2u\|>t\}|\le s|K|\}
 \qquad\forall\,0<s<1 .
\]
Every solution satisfying \eqref{eq:orlicz-height} satisfies
\begin{equation}\label{eq:rearrangement-upper}
 \limsup_{s\downarrow0}
 \frac{\log(1+(\|D^2u\|)^*_K(s))}{I_1(s)}\le\kappa_n^{-1}.
\end{equation}
For each such $\omega$ with $\omega(h)/\sqrt h$ nonincreasing at small
heights, there exist a solution satisfying \eqref{eq:orlicz-height} and
a compact cube $K\subset U$ for which
\begin{equation}\label{eq:rearrangement-lower}
 \liminf_{s\downarrow0}
 \frac{\log(1+(\|D^2u\|)^*_K(s))}{I_1(s)}\ge c(n)>0 .
\end{equation}
\end{thm}

\begin{remark}
The hypothesis that $\omega(h)/\sqrt h$ is nonincreasing cannot be removed from the
converse in \thmref{thm:orlicz}. For the modulus in
Proposition~\ref{prop:irregular-modulus}, the Dini integral diverges, and
\eqref{eq:orlicz-height} forces $f$ to be constant on each connected component of $U$,
so that $\lVert D^2u\rVert\in L^\infty_{\rm loc}(U)$.
\end{remark}

\begin{coro}[Logarithmic section moduli]\label{cor:orlicz-regimes}
Under \eqref{eq:orlicz-height}, assume that
$\omega(h)\le L[\log(e/h)]^{-\gamma}$ at all sufficiently small heights,
where $L,\gamma>0$. Then the following assertions hold for every compact
$K\subset U$.
\begin{subequations}\label{eq:orlicz-regimes}
\begin{enumerate}[\rm (i)]
\item If $0<\gamma<1$, then there exists $b>0$ such that
\begin{equation}\label{eq:orlicz-log-subcritical}
 \int_K\exp\!\left(b[\log(e+\|D^2u(x)\|)]^{1/(1-\gamma)}\right)\dx<\infty .
\end{equation}
For every $q>1/(1-\gamma)$ there is a solution for which
\eqref{eq:orlicz-log-subcritical} fails on some compact $K\subset U$
with $q$ in place of $1/(1-\gamma)$ for every $b>0$.
\item If $\gamma=1$, then there exists $b>0$ such that
\begin{equation}\label{eq:orlicz-log-critical}
 \int_K\exp\!\left(b\|D^2u(x)\|^{\kappa_n/L}\right)\dx<\infty .
\end{equation}
There exists $C_n>0$, depending only on $n$, such that for every $q>C_n/L$
there is a solution for which \eqref{eq:orlicz-log-critical} fails on some
compact $K\subset U$ with $q$ in place of $\kappa_n/L$ for every $b>0$.
\item If $\gamma>1$, then $D^2u\in L^\infty(K)$.
\end{enumerate}
\end{subequations}
\end{coro}

\begin{remark}[Comparison with Huang's Orlicz estimate]\label{rem:orlicz-huang}
With $c_n$ from \thmref{thm:rh}, define the Young function
\begin{equation}\label{eq:orlicz-young}
 \Phi_\omega(t):=
 \begin{cases}
 t, &0\le t\le1,\\[2pt]
 1+\displaystyle\int_1^t s^{\,c_n/(16\omega(s^{-1/2}))}\,ds, &t>1 .
 \end{cases}
\end{equation}
Under \eqref{eq:orlicz-height} there exists $C_U<\infty$ such that for every
compact $K\subset U$ there exists $T_K\ge2$ satisfying
\begin{align}
 |K\cap\{\lVert D^2u\rVert>t\}|&\le C_U t^{-c_n/(4\omega(t^{-1/2}))}
 \qquad\forall t\ge T_K\label{eq:orlicz-distribution}\\
 \intertext{and}
 \int_K\Phi_\omega(\lVert D^2u\rVert)\dx&\le |K|\Phi_\omega(T_K)+C_U/T_K .
 \label{eq:orlicz-modular}
\end{align}

For each compact $K\subset U$, $d>0$ and $0<\kappa<1$, there is $T_{K,d,\kappa}\ge2$
such that
\begin{equation}\label{eq:orlicz-general-tail}
 |K\cap\{\|D^2u\|>t\}|\le C_U t^{-\kappa c_n/\omega(t^{-d})}
 \qquad\forall t\ge T_{K,d,\kappa}.
\end{equation}
In addition, given a nondecreasing $\psi:(0,1/2]\to(0,1)$ with $\lim_{r\downarrow0}\psi(r)=0$,
define $\Psi_a(t):=t^{a\log(1/\psi(1/t))}$ for $a>0$ and $t\ge2$.
Then the following are equivalent.
\begin{enumerate}[(i)]
\item The functions $\psi$ and $\Phi_\omega$ satisfy
\begin{equation}\label{eq:orlicz-growth}
 \lim_{t\to\infty}
 \frac{\log t\,\log(1/\psi(1/t))}{\log\Phi_\omega(t)}=0.
\end{equation}
\item For every $a>0$ there exists $C_a<\infty$, depending only
on $n,a,\omega,\psi$, such that for every $\Omega,U,u,f$ satisfying the
hypotheses of \thmref{thm:orlicz} with this $\omega$ and every compact $K\subset U$,
\begin{equation}\label{eq:orlicz-huang}
 \int_{K\cap\{\lVert D^2u\rVert\ge2\}}\Psi_a(\lVert D^2u\rVert)\dx
 \le C_a\int_K\Phi_\omega(\lVert D^2u\rVert)\dx<\infty .
\end{equation}
\end{enumerate}
The least admissible constant in \eqref{eq:orlicz-huang} is
$\sup_{t\ge2}\Psi_a(t)/\Phi_\omega(t)$.

In \cite[Theorem~A(ii)]{Huang2009}, Huang considered normalized convex
domains with zero Dirichlet data and a diameter modulus $\psi$ satisfying,
for some $J\ge1$,
\begin{equation}\label{eq:orlicz-modulus-ratio}
 \frac{\log(1/\psi(r))}{\log(1/r)}
 \le J\,\frac{\log(1/\psi(s))}{\log(1/s)}
 \qquad\forall\,0<r\le s\le1/2 .
\end{equation}
Here $S=S_u(x,h)\Subset U$ and $\omega(h)\to0$ as $h\downarrow0$ in
\eqref{eq:orlicz-height}. The last two rows assume Huang's hypotheses in
both columns.

\begin{center}
\small
\renewcommand{\arraystretch}{1.5}
\begin{tabular*}{\linewidth}{@{\extracolsep{\fill}}lcc@{}}
\hline
 & \cite[Theorem~A(ii)]{Huang2009} & \corref{cor:orlicz-regimes} and \eqref{eq:orlicz-modular} \\
\hline\hline
Density & $0<\lambda\le f\le\Lambda$ & $f\ge0\ \text{and}\ f\in L^1_{\rm loc}(\Omega)$ \\
Oscillation on $S$
 & $\operatorname{mosc}^{(n)}_S f\le L_U\psi(\diam{S})$
 & $\operatorname{osc}_n(f;S)\le\omega(h)$ \\
Orlicz estimate
 & $\displaystyle\int_{K\cap\{\lVert D^2u\rVert\ge2\}}\Psi_a(\lVert D^2u\rVert)\dx<\infty$
 & $\begin{gathered}
 \int_K\Phi_\omega(\lVert D^2u\rVert)\dx\\[-1pt]
 \le |K|\Phi_\omega(T_K)+C_U/T_K
 \end{gathered}$ \\
\hline
$a$ in $\Psi_a$
 & some $a=a(n,\lambda,\Lambda,\psi)>0$ & every $a>0$ \\
$\psi(r)=1/\log(e/r)$
 & $\exp\!\big(a\log t\,\log\log(et)\big)$
 & $\exp(bt^{\kappa_n/L}),\quad b>0\text{ small}$ \\
\hline
\end{tabular*}
\end{center}

By \cite[Lemma~2.1]{Huang2009}, $\diam{S_u(x,h)}\le B_U h^q$ for
$x\in U$ and all sufficiently small $h$, where $q=q(n,\lambda,\Lambda)>0$.
The mean value theorem applied to $t^{1/n}$ yields
\[
 \operatorname{osc}_n(f;S_u(x,h))
 \le\frac{\operatorname{mosc}^{(n)}_{S_u(x,h)} f}{n\lambda}
 \le\frac{L_U}{n\lambda}\,\psi(B_Uh^q).
\]
Thus $\omega(h)=L_U\psi(B_Uh^q)/(n\lambda)$ for small $h$ is admissible
in \eqref{eq:orlicz-height}.

More generally, suppose that $\omega(h)\le L\psi(Bh^q)$ for some $L,B,q>0$
and all sufficiently small $h>0$. Fix $0<b<\min\{1,q/2\}$.
For all sufficiently large $t$, $B(t/2)^{-q/2}\le t^{-b}$, and
\eqref{eq:orlicz-modulus-ratio} with $r=t^{-1}$ and $s=t^{-b}$ yields
\[
 \omega((t/2)^{-1/2})\le L\psi(t^{-b})\le L\psi(1/t)^{b/J}.
\]
Integrating over $[t/2,t]$ in \eqref{eq:orlicz-young} therefore gives
\[
 0\le\frac{\log t\,\log(1/\psi(1/t))}{\log\Phi_\omega(t)}
 \le\frac{32L}{c_n}\,\psi(1/t)^{b/J}\log(1/\psi(1/t))
 \longrightarrow0\quad\text{as }t\to\infty .
\]
Thus \eqref{eq:orlicz-huang} holds for every $a>0$.
For the last row, take $\psi(r)=1/\log(e/r)$ and
$\omega(h)=L_U\psi(B_Uh^q)/(n\lambda)$ for all sufficiently small $h>0$.
Choose $L$ so that $\omega(h)\le L/\log(e/h)$ for small $h$ and apply
\eqref{eq:orlicz-log-critical}.
\end{remark}
\section{Normalization, oscillation, and section geometry}\label{sec:preliminaries}

\subsection{Differentiability conventions}

Let $O\subset\rn$ be open, let $w:O\to\re$, and let $x\in O$.
We say that $w$ is twice differentiable in the Aleksandrov sense
at $x$ if there exist $\zeta\in\rn$ and a symmetric matrix
$Q\in\mathbb R^{n\times n}$ such that
\begin{equation}\label{eq:aleksandrov-expansion}
 w(x+z)=w(x)+\la \zeta,z\ra+\frac12\la Qz,z\ra+o(|z|^2)
 \quad\text{as }z\to0.
\end{equation}
The vector $\zeta$ and the matrix $Q$ are unique; $\zeta=\nabla w(x)$,
and $Q$ is the Aleksandrov Hessian at $x$. We also call $x$ a
point of Aleksandrov differentiability of $w$.
In \cite[Section~6.4, Theorem~1]{EvansGariepy}, Evans and Gariepy prove
Aleksandrov's theorem on almost-everywhere twice differentiability of finite
convex functions on open convex sets. The distributional Hessian is a positive semidefinite
matrix-valued Radon measure with Lebesgue decomposition
\begin{equation}\label{eq:hessian-decomposition}
 D^2_{\mathrm{dist}}w=D^2w\,dx+D_s^2w \quad\text{and}\quad D_s^2w\perp dx,
\end{equation}
where $D^2w$ is the Aleksandrov Hessian almost everywhere
by the same theorem. In particular,
$w\in W^{2,1}_{\mathrm{loc}}(O)$ if and only if $D_s^2w=0$ in $O$.
At every point $x\in\Omega$ of Aleksandrov differentiability of $u$,
we write $D^2u(x)$ for its Aleksandrov Hessian and use
\eqref{eq:aleksandrov-expansion} with $\zeta=\nabla u(x)$ and $Q=D^2u(x)$.

\subsection{Normalization}\label{subsec:normalization}

For every $r>0$, write $B_r:=B(0,r)$.
For every $z\in\Omega$ and $h>0$ with $S:=S_u(z,h)\Subset\Omega$,
let $E_S$ be the ellipsoid of maximal volume inscribed in
$\overline S$. Write
\begin{equation}\label{eq:john-ellipsoid}
 E_S=c_S+A_S^{-1}\overline{B(0,1)},
\end{equation}
where $c_S\in\rn$ is its center and $A_S$ is symmetric positive
definite. For every $y\in\rn$, define the John normalization by
\begin{equation}\label{eq:john-normalization}
 T_S(y):=A_S(y-c_S).
\end{equation}
By John's ellipsoid theorem (see \cite{Gutierrez}),
\begin{equation}\label{eq:john-inclusions}
 B(0,1)\subset T_S(S)\subset B(0,n).
\end{equation}
For each such section, define
\begin{equation}\label{eq:section-comparison-quantities}
 \alpha_S:=h\|A_S\|^2.
\end{equation}

\begin{lem}\label{lem:normalization-formulas}
Let $n\ge2$, let $\Omega\subset\rn$ be a nonempty open convex set, and let
$f\in L^1_{\mathrm{loc}}(\Omega)$ be nonnegative. Let $u\in C^1(\Omega)$
be a strictly convex Aleksandrov solution of $\det D^2u=f$ in $\Omega$.
Fix $z\in\Omega$ and $h>0$ with $S:=S_u(z,h)\Subset\Omega$.
Let $T_S$ be given by \eqref{eq:john-normalization}, and put $O:=T_S(S)$.
For every $y\in O$, define
\[
 \widetilde u(y):=h^{-1}\bigl(\delta_u(z,T_S^{-1}y)-h\bigr)
\]
and, for almost every $y\in O$, define $\widetilde f(y):=\det D^2\widetilde u(y)$.
Then the following assertions hold.
\begin{enumerate}[\rm (i)]
\item The function $\widetilde u$ attains its minimum $-1$ at $T_Sz$,
vanishes on $\partial O$, and satisfies
\[
 |\nabla\widetilde u(F)|=\int_F\widetilde f\,dy
 \quad\forall F\subset O\text{ Borel}.
\]
\item For almost every $x\in S$, with $y:=T_Sx$,
\begin{equation}\label{eq:change-hessian}
 \widetilde f(y)=h^{-n}|\det A_S|^{-2}f(T_S^{-1}y)
 \quad\text{and}\quad
 D^2u(x)=hA_S^{\mathsf T}D^2\widetilde u(T_Sx)A_S.
\end{equation}
\item For every measurable set $E\subset S$,
\begin{equation}\label{eq:change-integral}
 |T_S(E)|=|\det A_S|\,|E|\quad\text{and} 
 \int_E\|D^2u\|\dx\le\alpha_S|\det A_S|^{-1}
       \int_{T_S(E)}\|D^2\widetilde u\|\,dy.
\end{equation}
\item For every measurable $E\subset S$ and $0<\lambda\le\Lambda<\infty$,
if $\lambda I\le D^2\widetilde u\le\Lambda I$ almost everywhere on $T_S(E)$, then
\begin{equation}\label{eq:change-good}
 \lambda hA_S^{\mathsf T}A_S\le D^2u\le \Lambda hA_S^{\mathsf T}A_S
 \quad\text{and}\quad \lambda\alpha_S\le \|D^2u\|\le \Lambda\alpha_S
 \quad\text{a.e. on }E.
\end{equation}
\item For every measurable $E\subset S$ with $|E|>0$ and $\int_Ef\dx>0$,
\begin{equation}\label{eq:oscillation-normalization}
 \operatorname{osc}_n(\widetilde f;T_S(E))
 =\operatorname{osc}_n(f;E).
\end{equation}
\item For every strictly convex $u\in C^1(\Omega)$, every section $R\Subset S$,
and all $C_d\ge1$ and $\beta\in(0,1)$,
\[
 \mu_{\widetilde u}(T_S R)\le C_d\mu_{\widetilde u}(\beta T_S R)
 \quad\Longleftrightarrow\quad
 \mu_u(R)\le C_d\mu_u(\beta R),
\]
where each dilation is taken about the center of mass of the corresponding section.
\end{enumerate}
\end{lem}
\begin{proof}
Since $S=S_u(z,h)$, strict convexity gives
$\min_{\overline S}\delta_u(z,\cdot)=\delta_u(z,z)=0$ and
$\delta_u(z,\cdot)=h$ on $\partial S$.
Substituting in $\widetilde u=h^{-1}(\delta_u(z,T_S^{-1}\cdot)-h)$
gives $\min_O\widetilde u=-1$ and $\widetilde u=0$ on $\partial O$.
For almost every $y\in O$, the quadratic expansion in \eqref{eq:aleksandrov-expansion} gives
\[
 D^2\widetilde u(y)
 =h^{-1}A_S^{-\mathsf T}D^2u(T_S^{-1}y)A_S^{-1}.
\]
Taking determinants and solving for $D^2u$ proves \eqref{eq:change-hessian}.
Changing variables in \eqref{eq:change-hessian} and using
\eqref{eq:section-comparison-quantities} gives \eqref{eq:change-integral}. The bounds in \eqref{eq:change-good}
follow from \eqref{eq:change-hessian} by congruence with $A_S$.
To transform the full measure $\mu_u$, we use the gradient map. Its affine change of variables is
\[
 \nabla\widetilde u(y)=h^{-1}A_S^{-\mathsf T}
 \bigl(\nabla u(T_S^{-1}y)-\nabla u(z)\bigr)\quad\forall y\in O.
\]
Thus, for every strictly convex $u\in C^1(\Omega)$,
\[
 \mu_{\widetilde u}(T_S E)=h^{-n}|\det A_S|^{-1}\mu_u(E)
 \qquad\forall\,E\subset S\text{ Borel}.
\]
Since $T_S$ sends the center of mass of $R$ to that of $T_S(R)$,
$T_S(\beta R)=\beta T_S(R)$. Applying the measure identity to $R$ and $\beta R$
preserves $C_d$ and $\beta$ in the equivalence of part~(vi).
Under \eqref{eq:aleksandrov}, taking $E=T_S^{-1}F$ and changing variables
by \eqref{eq:change-hessian} yields
$|\nabla\widetilde u(F)|=\int_F\widetilde f\,dy$ for every Borel $F\subset O$.
The density and its average acquire the same factor under this change of variables.
For every measurable $E\subset S$ with $|E|>0$ and $\int_Ef\dx>0$,
we have
\[
 (\widetilde f)_{T_S(E)}=h^{-n}|\det A_S|^{-2}f_E
 \quad\text{and}\quad
 \frac{\widetilde f(T_Sx)}{(\widetilde f)_{T_S(E)}}
 =\frac{f(x)}{f_E}\quad\text{for a.e. }x\in E.
\]
Changing variables proves \eqref{eq:oscillation-normalization}.
\end{proof}

\subsection{Density oscillation}\label{subsec:density-oscillation}

\begin{lem}[Comparison of density oscillations]\label{lem:density-oscillation}
Let $n\ge2$, let $S\subset\rn$ be measurable with $0<|S|<\infty$, and let
$f\in L^1(S)$ be nonnegative with $f_S>0$. Then
\begin{equation}\label{eq:relative-osc-equivalence}
 \operatorname{osc}_n(f;S)^n\le\eta_f(S)
 \le n\operatorname{osc}_n(f;S).
\end{equation}
\end{lem}
\begin{proof}
The first inequality in \eqref{eq:relative-osc-equivalence} follows from
$|s^{1/n}-1|^n\le|s-1|$ for every $s\ge0$.
Indeed, put $a:=s^{1/n}$. If $a\ge1$, then
\[
 (a-1)^n\le(a-1)\sum_{j=0}^{n-1}a^j=a^n-1.
\]
If $0\le a\le1$, then $(1-a)^n\le1-a\le1-a^n$.
For the reverse inequality, estimate the terms in the factorization of $g^n-1$ with $g:=(f/f_S)^{1/n}$, defined almost everywhere on $S$.
For each integer $k\in\{0,\ldots,n-1\}$, H\"older's inequality gives
\[
 \fint_S|g-1|g^k\dx
 \le\left(\fint_S|g-1|^n\dx\right)^{1/n}
     \left(\fint_Sg^{kn/(n-1)}\dx\right)^{(n-1)/n}
 \le\operatorname{osc}_n(f;S).
\]
Indeed, for every integer $k\in\{1,\ldots,n-1\}$,
\[
 \left(\fint_Sg^{kn/(n-1)}\dx\right)^{(n-1)/n}
 \le\left(\fint_Sg^n\dx\right)^{k/n}=1;
\]
for $k=0$ the factor equals $1$. Factoring $g^n-1$ yields
\[
 \eta_f(S)=\fint_S|g-1|\sum_{k=0}^{n-1}g^k\dx
 \le n\operatorname{osc}_n(f;S).
\]

\end{proof}

\subsection{Doubling and normalized geometry}

For every bounded measurable set $S\subset\rn$ with $|S|>0$ and
$\beta\in(0,1)$, define
\[
 z_S:=\fint_Sx\dx\quad\text{and}\quad
 \beta S:=\{z_S+\beta(x-z_S):x\in S\}.
\]
We say that $\mu_u$ satisfies the $(\mathrm{DC})$ doubling property on a family $\mathcal F$
of sections if there exist $C_d\ge1$ and $\beta\in(0,1)$ such that
\begin{equation}\label{eq:doubling-definition}
 \mu_u(S)\le C_d\mu_u(\beta S)\quad\forall S\in\mathcal F.
\end{equation}
When no family is specified, $\mathcal F$ consists of all sections
$S\Subset\Omega$.

\begin{lem}[Small density oscillation implies doubling on sections]\label{lem:oscillation-doubling}
Let $n\ge2$, let $\Omega\subset\rn$ be a nonempty open convex set, and let $u\in C^1(\Omega)$
be strictly convex. Let $f\in L^1_{\mathrm{loc}}(\Omega)$ be nonnegative, and let
$u$ be an Aleksandrov solution of $\det D^2u=f$ in $\Omega$.
Then, for every section $S\Subset\Omega$,
\begin{equation}\label{eq:osc-dc}
 \frac{\mu_u(\frac12 S)}{\mu_u(S)}
 \ge 2^{-n}-\frac{\eta_f(S)}2 .
\end{equation}
If $\eta_f(S)\le 2^{-n}$, the right-hand side of \eqref{eq:osc-dc} is at least $2^{-n-1}$.
In particular, if $\mathcal F$ is a family of such sections with
$\eta_f(S)\le2^{-n}$ for every $S\in\mathcal F$, then
\eqref{eq:doubling-definition} holds on $\mathcal F$ with
$C_d=2^{n+1}$ and $\beta=1/2$.
\end{lem}
\begin{proof}
Fix a section $S\Subset\Omega$. The deficit in mass on $\tfrac12 S$ is controlled by the negative part of $f/f_S-1$ on $S$.
Since $f/f_S-1$ has mean zero on $S$,
the integral of its negative part is $\eta_f(S)|S|/2$. Thus
\[
 \frac{\mu_u(\frac12 S)}{\mu_u(S)}
 =\frac1{|S|}\int_{\frac12 S}\frac f{f_S}\dx
 \ge2^{-n}-\frac1{|S|}\int_S(1-f/f_S)_+\dx
 =2^{-n}-\frac{\eta_f(S)}2.
\]
If $\eta_f(S)\le2^{-n}$, then \eqref{eq:osc-dc} yields
$\mu_u(S)\le2^{n+1}\mu_u(\tfrac12 S)$. Applying this inequality to each
$S\in\mathcal F$ proves \eqref{eq:doubling-definition} on $\mathcal F$.

\end{proof}

\begin{lem}[Normalization and section size]\label{lem:geometry}
Let $n\ge2$, let $\Omega\subset\rn$ be a nonempty open convex set, and let
$u\in C^1(\Omega)$ be strictly convex, with Monge--Amp\`ere measure
$\mu_u(E)=|\nabla u(E)|$ for Borel $E\subset\Omega$.
Fix $x\in\Omega$ and $h>0$ with $S:=S_u(x,h)\Subset\Omega$. Suppose
$\mu_u(S)\le C_d\mu_u(\beta S)$ for some $C_d\ge1$ and $\beta\in(0,1)$.
Then the following assertions hold.
\begin{enumerate}[\rm (i)]
\item With $O:=T_S(S)$ and
$\widetilde u(y):=h^{-1}(\delta_u(x,T_S^{-1}y)-h)$ for $y\in O$,
\begin{equation}\label{eq:mean-normalized}
 (2n^2)^{-n}\le\frac{\mu_{\widetilde u}(O)}{|O|}
 \le C_d\left(\frac{2n^n}{1-\beta}\right)^n.
\end{equation}
If $\mu_u=f\,dx$ with $0\le f\in L^1_{\rm loc}(\Omega)$, then
$\mu_{\widetilde u}(O)/|O|=\fint_O\widetilde f\,dy$,
where $\widetilde f$ is given by \eqref{eq:change-hessian}.
\item There exists $c_{\rm in}\in(0,1)$, depending only on $n,C_d,\beta$, such that
\begin{equation}\label{eq:center-ellipsoid}
 x+c_{\rm in} A_S^{-1}B_1\subset S.
\end{equation}
\item For every $z\in\Omega$, $s>0$, and $L>1$ with $S_u(z,Ls)\Subset\Omega$,
\begin{equation}\label{eq:size-comparison}
 C_L^{-1}\alpha_{S_u(z,s)}\le\alpha_{S_u(z,Ls)}
 \le C_L\alpha_{S_u(z,s)} \quad\text{where}\quad C_L:=n^2L.
\end{equation}
This estimate holds for every strictly convex $u\in C^1(\Omega)$.
\item For every $t\in(0,1)$ there exist $v_t,d_t>0$, depending only on
$t,n,C_d,\beta$, such that for every $x\in\Omega$ and $h>0$ with
$S=S_u(x,h)\Subset\Omega$ and $\mu_u(S)\le C_d\mu_u(\beta S)$,
\begin{equation}\label{eq:normalized-inner-sections}
 |T_S(S_u(x,th))|\ge v_t
 \quad\text{and}\quad
 \dist{T_S(S_u(x,th)),\partial T_S(S)}\ge d_t.
\end{equation}
\item If $\mu_u(R)\le C_d\mu_u(\beta R)$ for $R=S_u(x,2^{-j}h)$, $j\ge1$,
there is a function $\omega_{\rm sh}:(0,1)\to(0,\infty)$, depending only on $n,C_d,\beta$, such that
\begin{equation}\label{eq:normalized-section-shrinking}
 \diam{T_S(S_u(x,th))}\le\omega_{\rm sh}(t)
 \quad\forall t\in(0,1)\quad\text{and}\quad \lim_{t\downarrow0}\omega_{\rm sh}(t)=0.
\end{equation}
\end{enumerate}
\end{lem}

\begin{proof}
Let $O:=T_S(S)$ and $y_0:=T_Sx$, and normalize $u$ as in the statement. Then
$B_1\subset O\subset B_n$, $\widetilde u(y_0)=-1$ and $\widetilde u=0$ on $\partial O$.
For $e\in\sn$ set $m(e):=\sup_{z\in O}\la e,z\ra$, and let $b_O$ be the center of mass of $O$.
Since $m(e)\ge1$ and $\int_{B_1}z\,dz=0$,
\[
 m(e)-\la e,b_O\ra=\fint_O(m(e)-\la e,z\ra)\,dz
 \ge |B_1|m(e)/|O|\ge n^{-n}.
\]
Hence, for every $z\in O$,
\[
 m(e)-\la e,(1-\beta)b_O+\beta z\ra
 =(1-\beta)\bigl(m(e)-\la e,b_O\ra\bigr)+\beta\bigl(m(e)-\la e,z\ra\bigr)
 \ge(1-\beta)n^{-n}.
\]
For $t=(1-\beta)n^{-n}/2$, $w\in\beta O$ and $e\in\sn$, both $w\pm te$ belong to $O$.
Convexity and $-1\le\widetilde u\le0$ imply
\[
 |\la\nabla\widetilde u(w),e\ra|
 \le t^{-1}\max_{\pm}|\widetilde u(w\pm te)-\widetilde u(w)|\le t^{-1}.
\]
By \eqref{eq:doubling-definition} on $S$ and its affine transformation,
\[
 \mu_{\widetilde u}(O)\le C_d\mu_{\widetilde u}(\beta O)
 \le C_d|B(0,2n^n/(1-\beta))|.
\]
For every $\zeta\in B(0,1/(2n))$, the function $y\mapsto\widetilde u(y)-\langle\zeta,y-y_0\rangle$
equals $-1$ at $y_0$ and is strictly greater than $-1$ on $\partial O$.
Its minimum lies in $O$, so $B(0,1/(2n))\subset\nabla\widetilde u(O)$.
Since $|B_1|\le|O|\le n^n|B_1|$, division by $|O|$ proves
\eqref{eq:mean-normalized}. If $\mu_u=f\,dx$, part~(i) of
\lemref{lem:normalization-formulas} yields
$\mu_{\widetilde u}(O)=\int_O\widetilde f\,dy$. The Aleksandrov maximum principle
\cite[Theorem~1.4.2]{Gutierrez} gives
\begin{equation}\label{eq:normalized-boundary-depth}
 |\widetilde u(y)|^n\le C(n)(2n)^{n-1}\dist{y,\partial O}\,\mu_{\widetilde u}(O)
 \le C\dist{y,\partial O}\qquad\forall y\in O.
\end{equation}
At $y_0$, \eqref{eq:normalized-boundary-depth} proves
\eqref{eq:center-ellipsoid}. For $0<t<1$, \eqref{eq:normalized-boundary-depth} implies
$\dist{\{\widetilde u<t-1\},\partial O}\ge c(1-t)^n$. Convexity yields
$y_0+t(O-y_0)\subset\{\widetilde u<t-1\}$, of volume at least $t^n|B_1|$.
These are the two bounds in \eqref{eq:normalized-inner-sections}.

To pass from the interior distance in \eqref{eq:normalized-inner-sections} to a diameter estimate on descendants, we track the width in each direction.
For every bounded nonempty $E\subset\rn$ and unit vector $e$, set
$w_e(E):=\sup_{z\in E}\langle z,e\rangle-\inf_{z\in E}\langle z,e\rangle$. With $Q=T_S(S_u(x,h/2))$, decrease $d_{1/2}$ to at most
$1/2$. By \eqref{eq:normalized-inner-sections}, $Q+B(0,d_{1/2})\subset O$.
Since $w_e(O)\le 2n$,
\[
 w_e(Q)\le w_e(O)-2d_{1/2}
 \le (1-d_{1/2}/n)w_e(O)\qquad\forall |e|=1.
\]
For every invertible $B$ and $e\in\sn$,
$w_e(BE)=|B^{\mathsf T}e|w_{B^{\mathsf T}e/|B^{\mathsf T}e|}(E)$.
For $R_i:=S_u(x,2^{-i}h)$, apply the preceding bound with $S=R_i$ and return
to the original coordinates using $B=A_{R_i}^{-1}$. Then
$w_e(R_{i+1})\le(1-d_{1/2}/n)w_e(R_i)$ for every $i\ge0$ and $e\in\sn$.
Iterate for $0\le i<j$ and use the width formula with $B=A_S$. Since
$\operatorname{diam} E=\sup_{e\in\sn}w_e(E)$,
\[
 \diam{T_S(S_u(x,2^{-j}h))}\le 2n(1-d_{1/2}/n)^j
 \qquad\forall j\ge0.
\]
Taking $j=\lfloor\log_2(1/t)\rfloor$ proves \eqref{eq:normalized-section-shrinking}.

To prove \eqref{eq:size-comparison}, fix $z\in\Omega$, $s>0$, and $L>1$ with
$S_u(z,Ls)\Subset\Omega$, and write $S_s:=S_u(z,s)$ and
$S_{Ls}:=S_u(z,Ls)$. For $y\in S_{Ls}$, convexity gives
$\delta_u(z,z+(y-z)/L)\le L^{-1}\delta_u(z,y)<s$. Hence
\begin{equation}\label{eq:size-section-inclusions}
 S_s\subset S_{Ls}\subset z+L(S_s-z).
\end{equation}
For every nonempty bounded open convex set $R\subset\rn$, define its minimum
width by
\[
 w_{\min}(R):=\inf_{e\in\sn} w_e(R).
\]
For $R=S_s$ and $R=S_{Ls}$, \eqref{eq:john-ellipsoid} and \eqref{eq:john-inclusions} imply
\begin{equation}\label{eq:minimum-width-bounds}
 \frac2{\|A_R\|}\le w_{\min}(R)\le\frac{2n}{\|A_R\|}.
\end{equation}
By \eqref{eq:size-section-inclusions},
$w_{\min}(S_s)\le w_{\min}(S_{Ls})\le Lw_{\min}(S_s)$.
Combining these inequalities with \eqref{eq:minimum-width-bounds} and
$\alpha_{S_{Ls}}/\alpha_{S_s}=L\|A_{S_{Ls}}\|^2/\|A_{S_s}\|^2$ gives
\[
 \frac{\|A_{S_s}\|}{nL}\le\|A_{S_{Ls}}\|
 \le n\|A_{S_s}\|
 \quad\text{and}\quad
 \frac{\alpha_{S_s}}{n^2L}\le\alpha_{S_{Ls}}
 \le n^2L\alpha_{S_s}.
\]

\end{proof}

\subsection{Section inclusion and covering}

In \cite[Theorem~1]{ForzaniMaldonado}, Forzani and Maldonado proved the
equivalence of doubling and engulfing for convex functions on $\rn$ with
bounded sections. For the engulfing property, see also \cite[Theorem~3.3.7]{Gutierrez}.
In \cite[Theorem~2.4(i)]{GutierrezHuang}, Guti\'errez and Huang proved an
inclusion for sections with different centers under doubling on all sections.
This is condition~{\rm(GH1)} in \cite[Theorems~1.3(d) and~1.6]{MaldonadoWilliams}
and \cite[Theorem~3.3.10]{Gutierrez}.

\begin{lem}[Inclusion of sections with different centers]\label{lem:recenter}
Let $n\ge2$, let $\Omega\subset\rn$ be a nonempty open convex set, and let $u\in C^1(\Omega)$
be strictly convex, with Monge--Amp\`ere measure $\mu_u(E)=|\nabla u(E)|$ for Borel $E\subset\Omega$. Fix $x\in\Omega$ and $r>0$ with
$S_u(x,2r)\Subset\Omega$. Suppose that $\mu_u$ satisfies
\eqref{eq:doubling-definition} on $S_u(x,2r)$ and every section
$R\Subset S_u(x,2r)$, with constants $C_d\ge1$ and $\beta\in(0,1)$.
Then there exists $\sigma_g\in(0,1)$, depending only on $n,C_d,\beta$,
such that
\begin{equation}\label{eq:recenter}
 S_u(y,\sigma_g r)\subset S_u(x,2r)
 \quad\forall y\in S_u(x,r).
\end{equation}
\end{lem}
\begin{proof}
Fix $y\in S_u(x,r)$ and put $D:=S_u(x,3r/2)$ and
$v:=2\delta_u(x,\cdot)/(3r)-1$. Then $-1\le v\le0$ on $\overline D$,
$v=0$ on $\partial D$, and $v(y)<-1/3$. Let $\ell$ be the supporting affine
function of $v$ at $y$. Set $e:=-\max_{\partial D}\ell$ and $L:=-\ell-e$.
Then $L\ge0$ on $\overline D$, $v+L\ge-e$, and
$e=\min_{z\in\partial D}2\delta_u(y,z)/(3r)>0$ by strict convexity.

A lower bound for $e$ will put a section centered at $y$ inside $D$. We obtain it by comparing successive sublevel sets of affine perturbations of $v$.
Let $d:=\min\{1,d_{15/16}\}$ with $d_{15/16}$ from \eqref{eq:normalized-inner-sections}.
Choose $N\ge4$ with $2(1-d/(2n))^{N-1}<1/4$. Suppose $e<2^{-N}$.
For $1\le j\le N$ put
\[
 F_j:=v+(1-2^{-j})L,\qquad R_j:=\{F_j<0\} \quad\text{and}\quad M_j:=\max_{\overline R_j}L.
\]
Since $F_j(y)<0$ and $F_j\ge0$ on $\partial D$, convexity gives
$y\in R_j\subset D$. Subtracting the minimum of $F_j$ identifies $R_j$
as a section of $v$, hence of $u$, with $\overline R_j\subset\overline D
\Subset S_u(x,2r)$. At a maximizer of $\ell$ on $\partial D$, both $L$ and
$F_j$ vanish. The segment from $y$ to that point shows
$\min_{\overline R_j}L=0$. Since $v\ge-1$ and $L(y)=-v(y)-e>1/4$,
\[
 M_1\le2,\qquad M_j>1/4 \quad\text{and}\quad -\min_{\overline R_j} F_j\le 2^{-j}+e\le 2^{1-j}.
\]
The last bound follows from $F_j=2^{-j}v+(1-2^{-j})(v+L)$ on $R_j$.

For $j<N$, take $p\in\overline R_{j+1}$ with $L(p)=M_{j+1}$. Then
$-F_j(p)\ge 2^{-j-1}M_{j+1}>2^{-j-3}\ge(-\min_{\overline R_j} F_j)/16$.
Thus $p$ lies in the concentric section of relative height $15/16$ in $R_j$.
By \eqref{eq:normalized-inner-sections},
$B(T_{R_j}p,d)\subset T_{R_j}(R_j)\subset B_n$.
The gradient of $L\circ T_{R_j}^{-1}$ is $A_{R_j}^{-\mathsf T}\nabla L$.
Since $L(p)=M_{j+1}$ and $\min_{\overline R_j}L=0$, the radii of these balls give
\[
 M_j-M_{j+1}\ge d|A_{R_j}^{-\mathsf T}\nabla L| \quad\text{and}\quad M_j\le2n|A_{R_j}^{-\mathsf T}\nabla L|.
\]
Consequently $1/4<M_N\le2(1-d/(2n))^{N-1}<1/4$. Hence $e\ge2^{-N}$.
Since $\delta_u(y,z)\ge(3r/2)e$ for every $z\in\partial D$,
convexity gives $S_u(y,2^{-N}r)\subset D\subset S_u(x,2r)$.
\end{proof}

\begin{lem}[Intersection and covering]\label{lem:covering}
Let $n\ge2$, let $\Omega\subset\rn$ be a nonempty open convex set, and let
$u\in C^1(\Omega)$ be strictly convex.
Fix $x_0\in\Omega$ and $h_0>0$ with $S_0:=S_u(x_0,h_0)\Subset\Omega$.
Suppose that its Monge--Amp\`ere measure $\mu_u(E)=|\nabla u(E)|$ satisfies
$\mu_u(R)\le C_d\mu_u(\beta R)$ for $R=S_0$ and all sections $R\Subset S_0$,
with $C_d\ge1$ and $0<\beta<1$. Put $r:=h_0/8$. Then there exist $\sigma,\nu\in(0,1)$, depending only on $n,C_d,\beta$, such
that, for every $x\in S_0^{1/8}$ and $0<h\le r$,
\begin{equation}\label{eq:intersection}
 |S_u(x,\sigma h)\cap S_0^{1/8}|\ge\nu|S_u(x,h)|.
\end{equation}
For all $x,y\in S_0^{1/8}$ and $0<h\le k\le r$, one has
\begin{equation}\label{eq:cover-engulf}
 S_u(x,\sigma h)\cap S_u(y,\sigma k)\ne\varnothing
 \quad\Longrightarrow\quad S_u(x,\sigma h)\subset S_u(y,k).
\end{equation}
\end{lem}

\begin{proof}
Fix $w\in S_0$ and $t>0$ with $R:=S_u(w,2t)\Subset S_0$. For $z,z'\in S_u(w,t)$,
put $v:=T_Rz$ and $v':=T_Rz'$. By \eqref{eq:normalized-inner-sections},
$B(v,d_{1/2})\subset T_R(R)$. As $-1\le\widetilde u\le0$ there, convexity gives
$|\nabla\widetilde u(v)|\le1/d_{1/2}$. The normalization of $R$ yields
\[
 \delta_u(z,z')=2t\delta_{\widetilde u}(v,v')
 \le 2t\bigl(1+|v-v'|/d_{1/2}\bigr)\le 2t(1+2n/d_{1/2}).
\]
Thus, with $C_{\rm eng}:=3+4n/d_{1/2}$,
\begin{equation}\label{eq:local-engulfing}
 z\in S_u(w,t)\quad\Longrightarrow\quad
 S_u(w,t)\subset S_u(z,C_{\rm eng}t)\qquad\text{if } S_u(w,2t)\Subset S_0.
\end{equation}
Choose $\sigma\in(0,1)$ so that $8C_{\rm eng}^2\sigma<\min\{1,\sigma_g\}$.
Applying \eqref{eq:recenter} at $r$ and $2r$ gives
\begin{equation}\label{eq:cover-buffer}
 \begin{aligned}
 S_u(w,\sigma_g r)&\subset S_u(x_0,2r)
     &&\text{for every }w\in S_0^{1/8}\\
 \text{and}\qquad S_u(w,2\sigma_g r)&\subset S_u(x_0,4r)
     &&\text{for every }w\in S_u(x_0,2r).
 \end{aligned}
\end{equation}
The sections $S_u(x_0,2r)$ and $S_u(x_0,4r)$ in
\eqref{eq:cover-buffer} are compactly contained in $S_0$. In
particular, for every $w\in S_u(x_0,2r)$ and
$0<t\le8C_{\rm eng}^2\sigma r<2\sigma_g r$,
\[
 \overline{S_u(w,t)}\subset S_u(w,2\sigma_g r)
 \subset S_u(x_0,4r)\Subset S_0.
\]

For \eqref{eq:intersection}, it suffices to find a ball of fixed radius in the normalized intersection. Normalize $S_u(x,\sigma h)$, translate its center to $0$, and write $v$ for the transformed
$\delta_u(x,\cdot)/(\sigma h)$ on the transformed domain. By
\eqref{eq:center-ellipsoid} and \eqref{eq:john-inclusions} there exists
a uniform $b>0$ such that
\[
 v(0)=0,\quad \nabla v(0)=0 \quad\text{and}\quad B_b\subset\{v<1\}\subset B_{2n}.
\]
Convexity gives $|\nabla v|\le 4/b$ on $B_{b/2}$. Fix
$0<r_1<b/8$ so that $\delta_v(w,0)<1/2$ for $w\in B_{r_1}$.
For $\delta_v(w,0)<s<1$, \eqref{eq:local-engulfing} applied to
$0\in S_v(w,s)$ gives $v(w)\le C_{\rm eng}s$. Indeed, the original center
lies in $S_u(x_0,2r)$ by \eqref{eq:cover-buffer}, and the original
double height is $2s\sigma h\le2\sigma r$. Letting $s$ decrease to
$\delta_v(w,0)$ gives $v(w)\le C_{\rm eng}(\langle\nabla v(w),w\rangle-v(w))$.
For $|e|=1$, the function $t^{-1-1/C_{\rm eng}}v(te)$ therefore has
nonnegative derivative on $(0,r_1)$. In particular
\begin{equation}\label{eq:intersection-center-growth}
 v(te)\le(t/r_1)^{1+1/C_{\rm eng}}\qquad\forall |e|=1,\quad\forall\,0<t\le r_1.
\end{equation}

In these coordinates $S_0^{1/8}=\{v<c+\langle \zeta,w\rangle\}$ for a
vector $\zeta$ and $c=(r-\delta_u(x_0,x))/(\sigma h)>0$.
At the image of $x_0$ the affine function exceeds $v$ by $r/(\sigma h)$.
If $c<1/2$, it follows that $|\zeta|\ge1/(4n)$. Indeed, on $B_{2n}$ one has
$\langle \zeta,w\rangle-v(w)\le 2n|\zeta|$. Outside $B_{2n}$, convexity along
rays gives $v(w)\ge |w|/(2n)$, so $|\zeta|<1/(4n)$ would imply
$r/(\sigma h)-c\le1/2$, contrary to $\sigma h<r$.
Choose $0<r_2<\min\{1,r_1\}$ so that $(r_2/r_1)^{1+1/C_{\rm eng}}<r_2/(16n)$.
If $c\ge1/2$, the half-ball $\{w\in B_{r_2}:\langle \zeta,w\rangle\ge0\}$
lies in the intersection. If $c<1/2$, the cap
$\{w\in B_{r_2}:\langle \zeta,w\rangle>|\zeta|r_2/2\}$ lies in it, by
\eqref{eq:intersection-center-growth}. Put $e=\zeta/|\zeta|$ if $\zeta\ne0$ and take any
$e\in\sn$ otherwise. In either case the intersection contains
$B(3r_2e/4,r_2/8)$. Its volume divided by $|B_{2n}|$ is $(r_2/(16n))^n$.
Since $x+\sigma(S_u(x,h)-x)\subset S_u(x,\sigma h)$, affine change of
variables proves \eqref{eq:intersection} with $\nu=\sigma^n(r_2/(16n))^n$.

For \eqref{eq:cover-engulf}, take $z\in S_u(x,\sigma h)\cap S_u(y,\sigma k)$. The
first inclusion of \eqref{eq:cover-buffer} puts $z$ in
$S_u(x_0,2r)$. Applying \eqref{eq:local-engulfing} to
$z\in S_u(x,\sigma h)\cap S_u(y,\sigma k)$ gives
$S_u(x,\sigma h)\subset S_u(z,C_{\rm eng}\sigma h)$ and
$y\in S_u(z,C_{\rm eng}\sigma k)$. Since $h\le k$ and
$y\in S_u(z,2C_{\rm eng}\sigma k)$, \eqref{eq:local-engulfing}, with center $z$
and height $2C_{\rm eng}\sigma k$, yields
\[
 S_u(x,\sigma h)\subset S_u(z,2C_{\rm eng}\sigma k)
 \subset S_u(y,2C_{\rm eng}^2\sigma k)\subset S_u(y,k).
\]
In these applications of \eqref{eq:local-engulfing}, the centers
$x,y,z$ belong to $S_u(x_0,2r)$ and the heights are at most
$2C_{\rm eng}\sigma r$, so the display following \eqref{eq:cover-buffer}
verifies the hypothesis of \eqref{eq:local-engulfing}.
\end{proof}

\begin{lem}[Height of a subsection]\label{lem:subsection-height}
Let $n\ge2$, let $\Omega\subset\rn$ be a nonempty open convex set, and let
$u\in C^1(\Omega)$ be strictly convex.
Fix $x_0,x\in\Omega$ and $h_0,h>0$ with $S_0=S_u(x_0,h_0)\Subset\Omega$
and $S_u(x,h)\Subset S_0$. Then
$h\le h_0-\delta_u(x_0,x)$.
\end{lem}
\begin{proof}
Define $v(y):=\delta_u(x_0,y)$ for every $y\in\Omega$.
Since $\nabla v(x)=\nabla u(x)-\nabla u(x_0)$, for every
$y\in\partial S_u(x,h)$ we have
\[
 v(y)-v(x)-\la\nabla v(x),y-x\ra=\delta_u(x,y)=h.
\]
If $\nabla v(x)\ne0$, choose $e:=\nabla v(x)/|\nabla v(x)|$;
otherwise choose any unit vector $e$. Since $S_u(x,h)$ is bounded
and contains $x$, this ray meets its boundary at $y=x+re$ for some
$r>0$. Then $\la\nabla v(x),y-x\ra=r|\nabla v(x)|\ge0$, and
$y\in\overline{S_u(x,h)}\subset S_0$ gives $v(y)<h_0$. Thus
\begin{equation}\label{eq:subsection-height}
 h=v(y)-v(x)-\la\nabla v(x),y-x\ra\le h_0-v(x)\le h_0.
\end{equation}
\end{proof}

\subsection{Mean oscillation and section heights}\label{subsec:oscillation-preliminaries}

Let $n\ge2$, let $\Omega\subset\rn$ be a nonempty open convex set, and let
$u\in C^1(\Omega)$ be strictly convex. Fix a nonempty open set $U\Subset\Omega$
and $0<r<\diam{U}$. By compactness and strict convexity,
$m_U(r):=\min\{\delta_u(x,y):x,y\in\overline U,\ |x-y|\ge r\}>0$.
For every $S=S_u(x,h)\Subset U$,
\begin{equation}\label{eq:height-controls-diameter}
 h<m_U(r)\ \Longrightarrow\ \diam{S}\le2r
 \qquad\text{and}\qquad
 h\le\sup_{\substack{z,w\in\overline U\\ |z-w|\le\diam{S}}}\delta_u(z,w).
\end{equation}
Indeed, $S\subset B(x,r)$ in the first implication, and
$h=\delta_u(x,y)$ for $y\in\partial S$ in the second.
The supremum tends to zero with $\diam{S}$ by uniform continuity.
Moreover, for every $x\in U$, $r>0$ with $\overline{B(x,r)}\subset U$, and $h>0$,
\begin{equation}\label{eq:small-sections-inside}
 h<\min_{|y-x|=r}\delta_u(x,y)
 \ \Longrightarrow\ \overline{S_u(x,h)}\subset B(x,r).
\end{equation}
Indeed, the minimum is positive by strict convexity. If $y\in\overline{S_u(x,h)}$
and $|y-x|\ge r$, then $y':=x+r(y-x)/|y-x|$ satisfies
$\delta_u(x,y')\le(r/|y-x|)\delta_u(x,y)\le h$ by convexity of $\delta_u(x,\cdot)$
and $\delta_u(x,x)=0$.

For $0<\lambda\le f\le\Lambda$, the identity
$\fint_S |f-f_S|\dx=f_S\eta_f(S)$ bounds the absolute mean oscillation
between $\lambda\eta_f(S)$ and $\Lambda\eta_f(S)$ on every section $S$.
By \eqref{eq:height-controls-diameter}, the vanishing oscillation hypothesis in
\cite[Theorem~A]{Huang2009} is then equivalent to \eqref{eq:relative-vmo-definition}.

If $f$ is positive and continuous, then for every nonempty open
$U\Subset\Omega$ and every section $S\Subset U$,
$\eta_f(S)\le\omega_{f,U}(\diam{S})/\min_{\overline U} f$, where
$\omega_{f,U}$ is the modulus of continuity on $\overline U$.
Thus \eqref{eq:height-controls-diameter} implies \eqref{eq:relative-vmo-definition}.

\section{Constant-density comparison and Hessian concentration}\label{sec:concentration}

\subsection{Interior estimates for constant-density solutions}

\begin{lem}\label{lem:constant-density-regularity}
Let $n\ge2$, let $O\subset\rn$ be open and convex with $B_1\subset O\subset B_n$,
and fix $0<\lambda\le\Lambda<\infty$. Then for every constant
$c\in[\lambda,\Lambda]$ the Dirichlet problem
\[
 \det D^2V=c\quad\text{in }O\quad\text{and}\quad V=0\quad\text{on }\partial O
\]
has a unique convex Aleksandrov solution $V\in C(\overline O)\cap C^\infty(O)$.
For every $d>0$, define $O_d:=\{y\in O:\dist{y,\partial O}>d\}$.
For every $d>0$ with $O_d\ne\varnothing$, there are constants
$\ell_d,L_d>0$, depending only on $n,\lambda,\Lambda,d$, such that
\begin{equation}\label{eq:comparison-interior-ellipticity}
 \ell_d I\le D^2V\le L_d I\quad\text{on }O_d.
\end{equation}
For every integer $k\ge2$, there is $C_{d,k}>0$, depending only on
$n,\lambda,\Lambda,d,k$, such that
\begin{equation}\label{eq:comparison-interior-derivatives}
 \|D^kV\|_{L^\infty(O_d)}\le C_{d,k}.
\end{equation}
Moreover, there is $C_d'>0$, depending only on $n,\lambda,\Lambda,d$, such that
\begin{equation}\label{eq:comparison-inverse-derivatives}
 \|(D^2V)^{-1}\|_{C^2(O_d)}\le C_d'.
\end{equation}
\end{lem}
\begin{proof}
In \cite[Proposition~2.4 and Remark~2.5]{CaffLi}, Caffarelli and Li proved
existence, uniqueness, and interior smoothness on bounded convex domains
for positive smooth densities and zero boundary values. The smooth convex
solution is an Aleksandrov solution, and uniqueness in this class follows
from the comparison principle \cite[Lemma~2.7]{DFSurvey}.

Set $W:=c^{-1/n}V$, so $\det D^2W=1$ in $O$ and $W=0$ on $\partial O$.
Comparison with $(|z|^2-n^2)/2$ on $O$ and with
$(|z-y|^2-d^2/4)/2$ on $B(y,d/2)$ yields
\[
 -n^2/2\le W\le0\quad\text{on }O \quad\text{and}\quad W(y)\le-d^2/8\quad\forall y\in O_{d/2}.
\]
The bound $W\le-d^2/8$ places $O_{d/2}$ strictly below a single interior level of $W$.
Since $B_1\subset O\subset B_n$, the interior estimate of Pogorelov
\cite[Sections~4.1--4.2]{Gutierrez}, applied to $W+d^2/16$ on the section
$\{W<-d^2/16\}$, bounds
$\|D^2W\|_{L^\infty(O_{d/2})}$ by $C(n,d)$
(see also \cite[(3.2)]{CaffLi}). The identity $\det D^2W=1$ then gives
$D^2W\ge C(n,d)^{1-n}I$ on $O_{d/2}$.
The interior estimate of Evans and Krylov \cite[Theorem~17.14]{GT} for $\log\det D^2W=0$, followed by
the interior Schauder estimates \cite[Theorem~6.2]{GT} for
$\operatorname{tr}((D^2W)^{-1}D^2\partial_iW)=0$, yields
$\|D^kW\|_{L^\infty(O_d)}\le C(n,d,k)$ for every $k\ge2$.
Now $V=c^{1/n}W$ with $\lambda\le c\le\Lambda$, and
$(D^2V)^{-1}=c^{-1}\operatorname{cof}(D^2V)$.
Differentiating this identity through order two and using the bounds for $k=2,3,4$
proves \eqref{eq:comparison-inverse-derivatives}.
\end{proof}

\subsection{Hessian comparison}

In \cite[Lemma~3.1]{Huang2009}, Huang proved the following comparison principle,
which allows the difference of the density roots to change sign.

\begin{lem}\label{lem:huang-comparison}
Let $n\ge2$ and let $D\subset\rn$ be a nonempty bounded open convex set. For $i=1,2$,
let $g_i\in L^n(D)$ be nonnegative and let $u_i\in C(\overline D)$ be a convex
Aleksandrov solution of $\det D^2u_i=g_i^n$ in $D$, that is,
$|\partial u_i(E)|=\int_E g_i^n\,dy$ for every Borel set $E\subset D$, where
$\partial u_i$ is the subdifferential of $u_i$. Then
\begin{equation}\label{eq:huang-comparison}
 \max_{\overline D}(u_1-u_2)\le\max_{\partial D}(u_1-u_2)
 +c_n\diam{D}\left(\int_D\bigl((g_2-g_1)_+\bigr)^n\,dy\right)^{1/n},
\end{equation}
where $c_n>0$ depends only on $n$.
\end{lem}

\begin{lem}[Constant-density comparison on one section]\label{lem:one-section-comparison}
Let $u$ be a strictly convex $C^1$ Aleksandrov solution as in \eqref{eq:aleksandrov}
and let $S=S_u(x,h)\Subset\Omega$. Assume $\mu_u(S)\le C_d\mu_u(\beta S)$
with $C_d\ge1$ and $0<\beta<1$. Then there exists a unique convex Aleksandrov
solution $v_S\in C(\overline S)\cap C^\infty(S)$ of
\begin{equation}\label{eq:comparison-dirichlet}
 \det D^2v_S=f_S\quad\text{in }S
 \quad\text{and}\quad v_S=u\quad\text{on }\partial S.
\end{equation}
Write $O:=T_S(S)$. For every $y\in O$, define
\begin{equation}\label{eq:comparison-normalization}
 \begin{aligned}
 \widetilde u(y)&:=h^{-1}\bigl(\delta_u(x,T_S^{-1}y)-h\bigr)\\
 \text{and}\qquad V(y)&:=h^{-1}\bigl(v_S(T_S^{-1}y)-u(x)
       -\la\nabla u(x),T_S^{-1}y-x\ra-h\bigr).
 \end{aligned}
\end{equation}
There exist $d,c,C>0$, depending only on $n,C_d,\beta$, such that
$\dist{T_Sx,\partial O}\ge d$ and
\begin{equation}\label{eq:one-section-comparison}
 chA_S^{\mathsf T}A_S\le D^2v_S(x)\le ChA_S^{\mathsf T}A_S
 \quad\text{and}\quad \|u-v_S\|_{L^\infty(S)}\le Ch\delta_S .
\end{equation}
If $\eta_f(S)\le2^{-n}$, the constants $d,c,C$ depend only on $n$.
\end{lem}
\begin{proof}
By \eqref{eq:comparison-normalization}, \eqref{eq:comparison-dirichlet}
is equivalent to
\begin{equation}\label{eq:normalized-comparison-problem}
 \det D^2V=c\quad\text{in }O\quad\text{and}\quad V=0\quad\text{on }\partial O,
\end{equation}
where $c:=\fint_O\widetilde f$.
Since $B_1\subset O\subset B_n$ and $c$ satisfies \eqref{eq:mean-normalized},
\lemref{lem:constant-density-regularity} applies with $\lambda=(2n^2)^{-n}$ and
$\Lambda=C_d(2n^n/(1-\beta))^n$. Thus $V$ exists, is unique, and satisfies
\eqref{eq:comparison-interior-ellipticity}--\eqref{eq:comparison-inverse-derivatives}.

By \lemref{lem:normalization-formulas}, $\det D^2\widetilde u=\widetilde f$
in the Aleksandrov sense. Both functions vanish on $\partial O$.
Apply \eqref{eq:huang-comparison} on $D=O$ with
$(u_1,g_1)=(\widetilde u,\widetilde f^{1/n})$ and $(u_2,g_2)=(V,c^{1/n})$, and
again with the two pairs interchanged. By \eqref{eq:oscillation-normalization},
\begin{equation}\label{eq:bmo-sup-comparison}
 \|\widetilde u-V\|_{L^\infty(O)}
 \le C(n)\diam{O}
       \|\widetilde f^{1/n}-c^{1/n}\|_{L^n(O)}
 =C(n)\diam{O}|O|^{1/n}c^{1/n}\delta_S
 \le C\delta_S,
\end{equation}
where $C$ depends only on $n,C_d,\beta$.

By \eqref{eq:center-ellipsoid}, $B(T_Sx,c_{\rm in})\subset O$.
Apply \eqref{eq:comparison-interior-ellipticity} at $T_Sx$ with
$d=c_{\rm in}/2$ and use the identities
\[
 D^2v_S(x)=hA_S^{\mathsf T}D^2V(T_Sx)A_S
 \quad\text{and}\quad
 \|u-v_S\|_{L^\infty(S)}=h\|\widetilde u-V\|_{L^\infty(O)}.
\]
Together with \eqref{eq:bmo-sup-comparison}, these prove \eqref{eq:one-section-comparison}.
If $\eta_f(S)\le2^{-n}$, \eqref{eq:osc-dc} yields
$\mu_u(S)\le2^{n+1}\mu_u(\tfrac12 S)$.
\end{proof}

\begin{lem}[A quadratic bound for the Hessian trace defect]\label{lem:local-defect}
Let $n\ge2$ and write $B_s=B_s(0)\subset\rn$ for $s>0$. Let $U$ be convex on $B_2$ with Aleksandrov measure $f\,dy$, where $0\le f\in L^1(B_2)$. Suppose that $V$ is smooth on $B_2$ and that $P=D^2V$ satisfies $\lambda I\le P\le\Lambda I$ and $\det P=c$ for a constant $c>0$. Set $g=(f/c)^{1/n}$. Suppose that for some affine function $L$ and $0\le d\le D$,
\begin{equation}\label{eq:local-defect-input}
 \|U-V-L\|_{L^\infty(B_2)}+\|g-1\|_{L^n(B_2)}\le d .
\end{equation}
Then $\mathcal N:=\operatorname{tr}(P^{-1}D^2_{\rm dist}U)-ng\,dy$ is a nonnegative measure, and
\begin{equation}\label{eq:local-defect-bounds}
 \mathcal N(B_1)\le Cd^2
 \qquad\text{and}\qquad
 \int_{B_1}\|D^2_{\rm ac}U-P\|\,dy\le Cd ,
\end{equation}
where $C$ depends only on $n,\lambda,\Lambda,D$.
\end{lem}
\begin{proof}
Subtract $L$ from $U$ and a common affine function from $U,V$ so that $V(0)=0$ and $\nabla V(0)=0$. The Hessian bound on $V$ and \eqref{eq:local-defect-input} bound both potentials on $B_2$. Fix a smooth $0\le\psi\le1$, equal to one on $B_1$ and supported in $B_{3/2}$. Put $\chi=\psi^4$ and $K=\overline B_{3/2}$. Then $|D^2\chi|\le C\sqrt\chi$. Mollify $U$ at radius $\epsilon<1/8$ and write
\[
 A=D^2U_\epsilon,\qquad M=P^{-1/2}AP^{-1/2},\qquad g_\epsilon=(\det M)^{1/n},
 \qquad w=U_\epsilon-V .
\]
On $K$, $\|w\|_\infty+\|g_\epsilon-1\|_n\le d+o(1)=:d_\epsilon$, with the upper error chosen nonnegative. Indeed, $A\to D^2_{\rm ac}U$ almost everywhere by differentiation of the Hessian measure. Hence $\det A\to f$ almost everywhere by Aleksandrov's theorem. Local uniform convergence of the potentials gives weak convergence $\det A\,dy\rightharpoonup f\,dy$ by \cite[Proposition~2.4]{DFSurvey}. Multiplying by a nonnegative cutoff in $C_c(B_2)$ equal to one on $K$ gives convergence of the integrals to the integral of the almost everywhere limit. Scheff\'e's lemma then yields local $L^1$ convergence of the determinants. The inequality $|s^{1/n}-t^{1/n}|^n\le|s-t|$ for $s,t\ge0$ proves the assertion about $g_\epsilon$.

For $1\le j\le n-1$, let $T_j=\bigwedge^j M$, $N_j=\binom nj$ and $e_j=\operatorname{tr} T_j-N_jg_\epsilon^j$. The eigenvalues of $T_j$ are the products of $j$ distinct eigenvalues of $M$. Their geometric mean is $g_\epsilon^j$, so $e_j\ge0$. Put $E=\int\chi\sum_{j=1}^{n-1}e_j\,dy$. The following bound controls the traces independently of $\epsilon$.
\begin{equation}\label{eq:local-minor-mass}
 \int_K\operatorname{tr} T_j\,dy\le C\int_K\det(I+A)\,dy\le C .
\end{equation}
For the first inequality use $\|\bigwedge^j P^{-1/2}\|\le\lambda^{-j/2}$ and positivity of $\bigwedge^j A$. For the second, $y\mapsto y+\nabla U_\epsilon(y)$ is one-to-one by monotonicity, with Jacobian $\det(I+A)$. The interior gradient bound for bounded convex functions puts its image of $K$ in a fixed ball.

If $a_k$ are the eigenvalues of $T_j$ and $b=g_\epsilon^j$, the arithmetic--geometric mean inequality for $\sqrt{a_k}$ yields $\sum_k(\sqrt{a_k}-\sqrt b)^2\le e_j$. Thus
$\max_k|a_k-b|\le2\sqrt{(\operatorname{tr} T_j)e_j}$. Moreover, factorization of $g_\epsilon^j-1$ and H\"older's inequality give $\|g_\epsilon^j-1\|_{L^1(K)}\le C d_\epsilon$. By \eqref{eq:local-minor-mass} and Cauchy--Schwarz it follows that
\begin{equation}\label{eq:local-exterior-powers}
 \int_K\sqrt\chi\,\|T_j-I\|\,dy\le C(\sqrt E+d_\epsilon)
 \qquad\forall\,1\le j<n .
\end{equation}

To estimate $E$, write $F(t)=\int\chi\det((1-t)P+tA)\,dy$. The expansion of $\det(I+M)$ in elementary symmetric functions gives the exact identity
\[
 c2^{-n}E=F(1/2)-\tfrac12[F(0)+F(1)]
  +c\int\chi\left[\tfrac{1+g_\epsilon^n}{2}
                      -\left(\tfrac{1+g_\epsilon}{2}\right)^n\right]\,dy .
\]
The scalar polynomial in brackets vanishes to second order at $g_\epsilon=1$. Its integral is bounded by $C\sum_{j=2}^n\|g_\epsilon-1\|_{L^n(K)}^j\le C d_\epsilon^2$. For the other term, the cofactor of the Hessian of $(1-t)V+tU_\epsilon$ has divergence-free rows. Integrating twice by parts gives
\[
 F'(t)=\int w\,\operatorname{tr}\big(\operatorname{cof}((1-t)P+tA)D^2\chi\big)\,dy .
\]
The midpoint difference is half the integral of $F'$ over $[0,1/2]$ minus half its integral over $[1/2,1]$. We can therefore subtract $\operatorname{cof} P$ from the cofactor. In an eigenbasis of $M$ each diagonal entry of $\operatorname{cof}((1-t)I+tM)$ is $\prod_{k\ne l}(1-t+t\lambda_k(M))$ for some $l$. Subtracting the corresponding product with all eigenvalues one, and expanding by subsets, bounds each difference by $C\sum_{j<n,\ j\ge1}\|T_j-I\|$ for $0\le t\le1$. Congruence by $P^{1/2}$ multiplies the cofactor on its two sides by $P^{-1/2}$ and contributes the scalar $c$. Thus \eqref{eq:local-exterior-powers} and $|D^2\chi|\le C\sqrt\chi$ yield
\[
 E\le C d_\epsilon^2+C\|w\|_{L^\infty(K)}(\sqrt E+d_\epsilon)
 \le \tfrac12 E+C' d_\epsilon^2 .
\]
In particular $\int\chi e_1\,dy\le C d_\epsilon^2$. As $\epsilon\downarrow0$, $\chi\operatorname{tr}(P^{-1}A)\,dy$ converges weakly to $\chi\operatorname{tr}(P^{-1}D^2_{\rm dist}U)$, while $g_\epsilon\to g$ in $L^n(K)$. Positivity passes to the limit (and holds throughout $B_2$ by the pointwise arithmetic--geometric mean inequality and positivity of the singular Hessian). This proves the first inequality in \eqref{eq:local-defect-bounds}. For the second, apply \eqref{eq:local-exterior-powers} with $j=1$ and use $A-P=P^{1/2}(M-I)P^{1/2}$ and Fatou's lemma on $B_1$.
\end{proof}

\begin{lem}[Linear constant-density comparison]\label{lem:linear-comparison}
Let $u$ be a strictly convex $C^1$ Aleksandrov solution as in \eqref{eq:aleksandrov}.
Fix $z\in\Omega$ and $h>0$ with $S=S_u(z,h)\Subset\Omega$. Assume $\mu_u(S)\le C_d\mu_u(\beta S)$ with $C_d\ge1$ and $0<\beta<1$. Let $v_S$, $\widetilde u$
and $V$ be as in \eqref{eq:comparison-dirichlet} and \eqref{eq:comparison-normalization}.
Put $O=T_S(S)$ and $O_a=T_S(S_u(z,ah))$ for $0<a<1$. Then, for every fixed $a\in(0,1)$, with $C=C(n,a,C_d,\beta)$,
\begin{align}
 \fint_{O_a}\|D^2\widetilde u-D^2V\|\,dy&\le C\delta_S\label{eq:sharp-linear-comparison}\\
 \intertext{and}
 \fint_{S_u(z,ah)}\|D^2u-D^2v_S\|\dx
 &\le C\alpha_S\delta_S .\label{eq:sharp-original-comparison}
\end{align}
Moreover, the singular part of the distributional Hessian satisfies
$(\operatorname{tr}D_s^2\widetilde u)(O_a)\le C\delta_S^2$.
\end{lem}
\begin{proof}
All constants in the proof depend only on $n,a,C_d,\beta$.
In \eqref{eq:normalized-comparison-problem}, $c=\fint_O\widetilde f$ has positive upper and lower bounds by \eqref{eq:mean-normalized}. Further,
\eqref{eq:one-section-comparison} and \eqref{eq:oscillation-normalization} imply
\[
 \|\widetilde u-V\|_{L^\infty(O)}\le C\delta_S
 \quad\text{and}\quad
 \|(\widetilde f/c)^{1/n}-1\|_{L^n(O)}=|O|^{1/n}\delta_S .
\]
Let $d_a$ be as in \eqref{eq:normalized-inner-sections}. Cover $O_a$ by at most $C$ balls of radius $r=d_a/8$ centered in $O_a$. Their doubles have distance at least $d_a/2$ from $\partial O$. On each doubled ball, \eqref{eq:comparison-interior-ellipticity}
bounds $D^2V$ and its inverse. Apply \lemref{lem:local-defect} to the rescaled potentials
$r^{-2}\widetilde u(y_j+r\,\cdot)$ and $r^{-2}V(y_j+r\,\cdot)$ with $d=C\delta_S\le2C$.
Summing \eqref{eq:local-defect-bounds} over the cover and using $|O_a|\ge v_a>0$ from
\eqref{eq:normalized-inner-sections} proves \eqref{eq:sharp-linear-comparison}.
Ellipticity bounds the singular trace by the singular part of $\mathcal N$ on each ball. Transforming the singular measure by $T_S$ and using $|\det A_S|^{-1}\le |S|/|B_1|$ gives
\[
 (\operatorname{tr}D_s^2u)(S_u(z,ah))\le C\alpha_S|S|\delta_S^2 .
\]
Finally \eqref{eq:change-hessian} transforms the mean difference back to $S_u(z,ah)$
with factor at most $h\|A_S\|^2=\alpha_S$, proving \eqref{eq:sharp-original-comparison}.
\end{proof}

\subsection{The good set and its complement}

\begin{lem}\label{lem:concentration}
Let $u$ be a strictly convex $C^1$ Aleksandrov solution as in \eqref{eq:aleksandrov}.
Fix $L>1$, $x\in\Omega$, and $h>0$ with $\widehat S:=S_u(x,Lh)\Subset\Omega$. Put $S:=S_u(x,h)$.
Suppose that $\eta_f(\widehat S)\le2^{-n}$. There exist $c_{\rm g},C_{\rm g},C_V=C_V(L),C>0$, depending only
on $n,L$, with the following property. If $\varepsilon\ge0$ and
$\delta_{\widehat S}\le\varepsilon$,
then there is a measurable set $G_S\subset S$ such that
\begin{align}
 c_{\rm g}\alpha_S&\le\|D^2u\|\le C_{\rm g}\alpha_S
      \quad\text{a.e. on }G_S,\label{eq:good-hessian}\\
 |S\setminus G_S|&\le C_V\varepsilon\,|S|\label{eq:bad-volume}
 \intertext{and}
 \int_{S\setminus G_S}\|D^2u(x)\|\dx&\le C\varepsilon\,\alpha_S|S|.
 \label{eq:bad-mass}
\end{align}
\end{lem}

\begin{proof}
By \eqref{eq:osc-dc} on $\widehat S$ we can take
$\beta=1/2$ and $C_d=2^{n+1}$ in \lemref{lem:linear-comparison}.
Set $O_{\rm in}:=T_{\widehat S}(S)$ and define $\widetilde u,V$ by
\eqref{eq:comparison-normalization} with $S$ replaced by $\widehat S$.
Equations \eqref{eq:sharp-linear-comparison} and
\eqref{eq:comparison-interior-ellipticity}, with $a=1/L$, give
\begin{equation}\label{eq:concentration-normalized-bounds}
 \int_{O_{\rm in}}\|D^2\widetilde u-D^2V\|\,dy\le C\varepsilon\,|O_{\rm in}|
 \quad\text{and}\quad \lambda_{\rm g} I\le D^2V\le \Lambda_{\rm g} I\ \text{on }O_{\rm in},
\end{equation}
where $\lambda_{\rm g},\Lambda_{\rm g}>0$ depend only on $n,L$.
On the set where $D^2\widetilde u$ is defined, put
\[
 G:=\{y\in O_{\rm in}:\|D^2\widetilde u(y)-D^2V(y)\|\le \lambda_{\rm g}/2\}.
\]
By \eqref{eq:concentration-normalized-bounds}, for almost every $y\in G$,
\[
 (\lambda_{\rm g}/2)I\le D^2V(y)-(\lambda_{\rm g}/2)I\le D^2\widetilde u(y)
 \le D^2V(y)+(\lambda_{\rm g}/2)I\le(\Lambda_{\rm g}+\lambda_{\rm g}/2)I.
\]
Chebyshev's inequality and \eqref{eq:concentration-normalized-bounds} give
\[
 |O_{\rm in}\setminus G|\le\frac2{\lambda_{\rm g}}\int_{O_{\rm in}}\|D^2\widetilde u-D^2V\|\,dy
 \le\frac{2C}{\lambda_{\rm g}}\varepsilon\,|O_{\rm in}|.
\]
Moreover,
\[
 \int_{O_{\rm in}\setminus G}\|D^2\widetilde u\|
 \le \int_{O_{\rm in}}\|D^2\widetilde u-D^2V\|+\Lambda_{\rm g}|O_{\rm in}\setminus G|
 \le C\varepsilon\,|O_{\rm in}|.
\]
We now return to $S$, where the size of the Hessian depends on the ellipsoid of $\widehat S$. Take $G_S:=T_{\widehat S}^{-1}(G)$. The measure transformation in
\eqref{eq:change-integral}, with $S$ replaced by $\widehat S$, gives
\[
 \frac{|S\setminus G_S|}{|S|}
 =\frac{|O_{\rm in}\setminus G|}{|O_{\rm in}|}\le C_V\varepsilon,
 \qquad\text{where }C_V:=2C/\lambda_{\rm g}.
\]
This proves \eqref{eq:bad-volume}. By \eqref{eq:change-good},
\begin{equation}\label{eq:good-set-before-rescaling}
 \frac{\lambda_{\rm g}}2\alpha_{\widehat S}\le\|D^2u\|
 \le(\Lambda_{\rm g}+\lambda_{\rm g}/2)\alpha_{\widehat S}\quad\text{a.e. on }G_S.
\end{equation}
Also, \eqref{eq:change-integral} yields
\begin{equation}\label{eq:bad-set-before-rescaling}
 \int_{S\setminus G_S}\|D^2u(x)\|\dx
 \le\alpha_{\widehat S}|\det A_{\widehat S}|^{-1}
       \int_{O_{\rm in}\setminus G}\|D^2\widetilde u\|
 \le C\varepsilon\,\alpha_{\widehat S}|S|.
\end{equation}
By \eqref{eq:size-comparison},
$C_L^{-1}\alpha_S\le\alpha_{\widehat S}\le C_L\alpha_S$.
Taking $c_{\rm g}:=\lambda_{\rm g}/(2C_L)$ and $C_{\rm g}:=C_L(\Lambda_{\rm g}+\lambda_{\rm g}/2)$,
\eqref{eq:good-set-before-rescaling} gives \eqref{eq:good-hessian}.
Equation~\eqref{eq:bad-set-before-rescaling} gives \eqref{eq:bad-mass}
after absorbing $C_L$ into $C$.
\end{proof}

\subsection{Mean Hessian norm and absolute continuity}

\begin{coro}[Mean Hessian norm on an inner section]\label{cor:buffered-hessian-average}
Let $u$ and $f$ satisfy the solution hypotheses of \thmref{thm:relative-hessian}.
Let $S:=S_u(x,h)$ and $\widehat S:=S_u(x,Lh)\Subset\Omega$ with $L>1$.
If $\max\{\eta_f(S),\eta_f(\widehat S)\}\le2^{-n}$, then
\begin{equation}\label{eq:buffered-hessian-average}
 c\alpha_S\le\fint_S\|D^2_{\rm ac}u\|\dx
 \le\frac{(\Delta u)(S)}{|S|}\le C\alpha_S ,
\end{equation}
where $c,C>0$ depend only on $n,L$.
If $S_0\Subset\Omega$ is a section and $\eta_f(R)\le2^{-n}$ for every section
$R\Subset S_0$, then $D_s^2u=0$ in $S_0$.
\end{coro}
\begin{proof}
By \eqref{eq:osc-dc}, both sections satisfy \eqref{eq:doubling-definition}
with $C_d=2^{n+1}$ and $\beta=1/2$. Normalize $S$ as in
\lemref{lem:geometry}\textup{(i)} and write $O:=T_S(S)$,
$U:=\widetilde u$ and $H:=D^2_{\rm ac}U$.
For $E\subset O$ at distance at least $d>0$ from $\partial O$, take
$\chi\in C_c^\infty(O)$ with $0\le\chi\le1$, $\chi=1$ on $E$ and
$\|D^2\chi\|_\infty\le C_n d^{-2}$, by mollifying the indicator of the
$d/2$-neighborhood of $E$ at radius $d/4$. Since $-1\le U\le0$,
\begin{equation}\label{eq:trace-cutoff}
 \int_E\operatorname{tr}H\,dy\le(\Delta U)(E)
 \le\int_O U\Delta\chi\,dy\le C_n d^{-2}|O|.
\end{equation}
By \eqref{eq:change-hessian}, the set
$\{\widetilde f<\widetilde f_O/2\}$ in $O$ has measure at most
$\eta_f(S)|O|$, since $\fint_S(1-f/f_S)_+\dx=\eta_f(S)/2$.
Choose $\gamma^n=3/4$ and put $E:=\{\gamma y:y\in O\}$.
Since $B_1\subset O$, convexity implies $E+(1-\gamma)B_1\subset O$.
By \eqref{eq:trace-cutoff} with $d=1-\gamma$, choose $M=M(n)$ so that
$|\{y\in E:\operatorname{tr}H(y)>M\}|\le |O|/4$.
Consequently on a set of measure at least $|O|/4$ we have
\[
 \det H=\widetilde f\ge\widetilde f_O/2\ge(2n^2)^{-n}/2
 \quad\text{and}\quad \operatorname{tr}H\le M
\]
by \eqref{eq:mean-normalized}. There $H\ge (2n^2)^{-n}I/(2M^{n-1})$.
Equation~\eqref{eq:change-hessian} now yields the lower bound in
\eqref{eq:buffered-hessian-average}.

Normalize $\widehat S$ and denote its normalized potential by $\widehat U$.
Apply \eqref{eq:trace-cutoff} to $T_{\widehat S}(S)$ with $d=d_{1/L}$
from \eqref{eq:normalized-inner-sections}. The affine change of variables
for the Hessian measure, $|\widehat S|\le L^n|S|$ and
\eqref{eq:size-comparison} imply
\[
 (\Delta u)(S)\le
 \frac{Lh\|A_{\widehat S}\|^2}{|\det A_{\widehat S}|}
 (\Delta\widehat U)(T_{\widehat S}(S))
 \le C_{n,L}\alpha_{\widehat S}|\widehat S|
 \le C'_{n,L}\alpha_S|S|.
\]

For the last assertion take a section $P:=S_u(z,H_0)\Subset S_0$ and
a compact null set $K\subset P^{1/8}$. Fix an open set
$K\subset V\Subset P$ and let $\sigma$ be as in \eqref{eq:cover-engulf}
for $P$, using \eqref{eq:osc-dc}. At each $y\in K$ choose $0<t<H_0/8$
with $S_u(y,2t)\Subset V$ by strict convexity. Put $R:=S_u(y,t)$,
$R^\sigma:=S_u(y,\sigma t)$ and $w:=\|D^2_{\rm ac}u\|$.
By \eqref{eq:buffered-hessian-average} with $L=2$ on $R$ and $L=1/\sigma$
on $R^\sigma$, \eqref{eq:size-comparison} and $|R^\sigma|\ge\sigma^n|R|$,
\[
 (\Delta u)(R)\le C_n\alpha_R|R|\le C'_n\int_{R^\sigma}w\dx .
\]
From a finite cover of $K$ by $R^\sigma$ retain disjoint contractions
in decreasing order of height. By \eqref{eq:cover-engulf} the corresponding
sections $R_j$ cover $K$. Hence
\[
 (\Delta u)(K)\le\sum_j(\Delta u)(R_j)
 \le C'_n\sum_j\int_{R_j^\sigma}w\dx\le C'_n\int_V w\dx .
\]
Since $w$ is locally integrable, the infimum over $V$ is zero.
Inner regularity yields $\Delta u\ll dx$ on $P^{1/8}$.
These inner sections cover $S_0$, so positivity of the Hessian measure
implies $D_s^2u=0$ in $S_0$.
\end{proof}

\section{Comparison on nested sections}\label{sec:bmo}

In this section $D^2u$ denotes $D^2_{\rm ac}u$. For every section $S\Subset\Omega$, write
\[
 \mathcal E(D^2u;S):=\fint_S\|D^2u-(D^2u)_S\|\dx.
\]

\subsection{Normalization of successive comparisons}

Let $f\in L^1_{\mathrm{loc}}(\Omega)$ be nonnegative, and let $u\in C^1(\Omega)$ be a
strictly convex Aleksandrov solution of $\det D^2u=f$ in $\Omega$. Fix $x\in\Omega$ and
$h_0>0$ with $S_0:=S_u(x,h_0)\Subset\Omega$. Assume
\begin{equation}\label{eq:bmo-density-hypothesis}
 \eta_f(R)\le2^{-n}\qquad
 \text{for }R=S_u(x,t),\quad 0<t\le h_0.
\end{equation}
For $\tau\in(0,1)$, fixed in \lemref{lem:successive-normalization}, and every integer $j\ge0$, define
$S_j:=S_u(x,\tau^jh_0)$ and let $v_j$ be the convex solution of
\begin{equation}\label{eq:successive-dirichlet}
 \left\{
 \begin{aligned}
 \det D^2v_j&=f_{S_j} &&\text{in }S_j,\\
 v_j&=u &&\text{on }\partial S_j.
 \end{aligned}
 \right.
\end{equation}
For every integer $j\ge0$, set
\[
 T_j:=T_{S_j},\quad A_j:=A_{S_j},\quad h_j:=\tau^jh_0
 \quad\text{and}\quad O_j:=T_j(S_j).
\]
For every integer $j\ge0$ and $y\in O_j$, define
\begin{equation}\label{eq:successive-V-definition}
 V_j(y):=h_j^{-1}\bigl(v_j(T_j^{-1}y)-u(x)
       -\la\nabla u(x),T_j^{-1}y-x\ra-h_j\bigr).
\end{equation}
For every integer $j\ge1$ and $y\in O_j$, define
\begin{equation}\label{eq:successive-W-definition}
 W_j(y):=h_j^{-1}\bigl(v_{j-1}(T_j^{-1}y)-u(x)
       -\la\nabla u(x),T_j^{-1}y-x\ra-h_j\bigr).
\end{equation}

For every integer $j\ge0$ and $y\in\rn$, write
\[
 T_j\circ T_{j+1}^{-1}(y)=J_jy+z_j^{\rm tr}
 \quad\text{where}\quad J_j:=A_j A_{j+1}^{-1}\ \text{and}\ z_j^{\rm tr}:=T_j(c_{S_{j+1}}).
\]

\begin{lem}[Normalization and ellipticity of successive comparisons]\label{lem:successive-normalization}
Let $u$ be a strictly convex $C^1$ Aleksandrov solution as in \eqref{eq:aleksandrov}. Fix $x\in\Omega$ and
$h_0>0$ with $S_0:=S_u(x,h_0)\Subset\Omega$.
Assume $\eta_f(R)\le2^{-n}$ for $R=S_u(x,t)$, $0<t\le h_0$.
Then there exists $\tau\in(0,1)$ depending only on $n$ with the following property.
Put $q:=1/2$ and $S_j:=S_u(x,\tau^j h_0)$ for $j\ge0$. For the normalizations
$T_j,A_j$ and comparisons $v_j,V_j,W_j$ defined in
\eqref{eq:successive-dirichlet}--\eqref{eq:successive-W-definition}, one has
\begin{equation}\label{eq:successive-geometric-conclusion}
 \|A_jA_{j+1}^{-1}\|\le q\quad\text{and}\quad
 \|A_{j+1}A_j^{-1}\|\le n/\tau
 \quad\forall j\ge0.
\end{equation}
For all integers $k>j\ge0$,
\begin{equation}\label{eq:bmo-descendant-diameter}
 \diam{T_j(S_k)}\le 2n q^{k-j}.
\end{equation}
There exist $d,\lambda_{\rm ch},\Lambda_{\rm ch}>0$, depending only on $n$, and, for every
integer $m\ge2$, a constant $C_m>0$, depending only on
$n,m$, such that, for every
integer $j\ge1$ and every $y\in O_j$ with
$\dist{y,T_j(S_{j+1})}<2d$,
\begin{equation}\label{eq:successive-interior-ellipticity}
 \lambda_{\rm ch} I\le D^2V_j(y)\le \Lambda_{\rm ch} I\quad\text{and}\quad
 \lambda_{\rm ch} I\le D^2W_j(y)\le \Lambda_{\rm ch} I
\end{equation}
and
\begin{equation}\label{eq:successive-interior-derivatives}
 \|D^m V_j(y)\|+\|D^m W_j(y)\|\le C_m.
\end{equation}
Moreover,
\begin{equation}\label{eq:successive-interior-separation}
 \dist{T_j(S_{j+1}),\partial O_j}\ge4d
 \quad\forall j\ge1.
\end{equation}
\end{lem}
\begin{proof}

Equations \eqref{eq:bmo-density-hypothesis} and \eqref{eq:osc-dc}
give \eqref{eq:doubling-definition} with $C_d=2^{n+1}$ and $\beta=1/2$.
Choose $0<\tau\le1/16$ small enough that $\diam{T_j(S_{j+1})}\le1$
for every $j\ge0$, by \eqref{eq:normalized-section-shrinking}. Convexity gives
$x+\tau(S_j-x)\subset S_{j+1}$. Thus
\begin{equation}\label{eq:bmo-transition-inclusions}
 (1-\tau)T_j(x)+\tau B_1\subset T_j(S_{j+1})\subset z_j^{\rm tr}+J_jB_n
 \quad\text{and}\quad z_j^{\rm tr}+J_jB_1\subset T_j(S_{j+1}).
\end{equation}
The widths in each unit direction $e$ in the first chain
of inclusions in \eqref{eq:bmo-transition-inclusions} satisfy
$2\tau\le2n|J_j^{\mathsf T}e|$ for every $|e|=1$, so
\[
 \|J_j^{-1}\|^{-1}=\min_{|e|=1}|J_j^{\mathsf T}e|\ge\tau/n.
\]
The second inclusion of \eqref{eq:bmo-transition-inclusions} and
$\diam{T_j(S_{j+1})}\le1$ yield $2\|J_j\|\le1$.
Consequently
\begin{equation}\label{eq:bmo-transition-bounds}
 \|J_j^{-1}\|\le n/\tau
 \quad\text{and}\quad
 \|J_j\|\le q=1/2
 \quad\forall j\ge0.
\end{equation}
This proves \eqref{eq:successive-geometric-conclusion}.
For integers $k>j\ge0$, the linear part of $T_j\circ T_k^{-1}$ is
$J_j\cdots J_{k-1}$. By \eqref{eq:bmo-transition-bounds} and $T_k(S_k)\subset B_n$,
\[
 \diam{T_j(S_k)}
 \le\left(\prod_{i=j}^{k-1}\|J_i\|\right)\diam{T_k(S_k)}
 \le 2nq^{k-j},
\]
which proves \eqref{eq:bmo-descendant-diameter}.

Equations \eqref{eq:normalized-inner-sections},
\eqref{eq:comparison-interior-ellipticity}, and
\eqref{eq:comparison-interior-derivatives} imply, for every $j\ge1$ and every integer $m\ge2$,
\[
 \ell_{d_\tau/2} I\le D^2V_{j-1}\le L_{d_\tau/2} I\quad\text{on }T_{j-1}(S_j)
 \quad\text{and}\quad
 \|D^m V_{j-1}\|_{L^\infty(T_{j-1}(S_j))}\le C_m.
\]
Here $\ell_{d_\tau/2}$ and $L_{d_\tau/2}$ depend only on $n,\tau$, and $C_m$ depends only on $n,\tau,m$.
For every $y\in O_j$, \eqref{eq:successive-V-definition} and
\eqref{eq:successive-W-definition}, with $h_j=\tau h_{j-1}$, give
\[
 W_j(y)=\tau^{-1}V_{j-1}(J_{j-1}y+z_{j-1}^{\rm tr})+\tau^{-1}-1.
\]
In particular,
\begin{equation}\label{eq:successive-hessian-transform}
 D^2W_j(y)=\tau^{-1}J_{j-1}^{\mathsf T}
 D^2V_{j-1}(J_{j-1}y+z_{j-1}^{\rm tr})J_{j-1}.
\end{equation}
For every integer $m\ge2$, every $y\in O_j$, and all unit vectors
$e_1,\ldots,e_m$, the higher-order chain rule gives
\[
 \begin{aligned}
 D^m W_j(y)[e_1,\ldots,e_m]
 &=\tau^{-1}D^m V_{j-1}(J_{j-1}y+z_{j-1}^{\rm tr})
       [J_{j-1}e_1,\ldots,J_{j-1}e_m].
 \end{aligned}
\]
For $y\in O_j$ one has $J_{j-1}y+z_{j-1}^{\rm tr}=T_{j-1}T_j^{-1}y\in T_{j-1}(S_j)$.
Apply \eqref{eq:bmo-transition-bounds} to the quadratic form in
\eqref{eq:successive-hessian-transform} and to each $J_{j-1}e_i$ in
the derivative of order $m$. Then
\begin{equation}\label{eq:successive-transformed-bounds}
 \frac{\ell_{d_\tau/2}\tau}{n^2}I\le D^2W_j\le\frac{L_{d_\tau/2} q^2}{\tau}I
 \quad\text{and}\quad \|D^m W_j\|_{L^\infty(O_j)}\le\frac{q^m C_m}{\tau}
 \quad\forall\,m\in\mathbb N\ \text{with }m\ge2.
\end{equation}
By \eqref{eq:normalized-inner-sections},
\eqref{eq:comparison-interior-ellipticity} and
\eqref{eq:comparison-interior-derivatives} apply to $V_j$ on a
neighborhood of $T_j(S_{j+1})$ of width depending only on $n,\tau$.

Choose $d>0$ smaller than one quarter of the uniform distance $d_\tau$ in
\eqref{eq:normalized-inner-sections}; this proves \eqref{eq:successive-interior-separation}. The bounds \eqref{eq:successive-interior-ellipticity} and
\eqref{eq:successive-interior-derivatives} follow from \eqref{eq:comparison-interior-ellipticity},
\eqref{eq:comparison-interior-derivatives}, and
\eqref{eq:successive-transformed-bounds}.
\end{proof}

\subsection{Third derivatives and Hessian oscillation}

\begin{lem}[Third derivatives of successive differences]\label{lem:successive-third-derivatives}
Let $u$ be a strictly convex $C^1$ Aleksandrov solution as in \eqref{eq:aleksandrov}. Fix $x\in\Omega$ and
$h_0>0$ with $S_0:=S_u(x,h_0)\Subset\Omega$.
Assume $\eta_f(R)\le2^{-n}$ for $R=S_u(x,t)$, $0<t\le h_0$.
Take $\tau$ from \lemref{lem:successive-normalization}, set $S_j=S_u(x,\tau^j h_0)$ for $j\ge0$,
and let $v_j$ be the convex Aleksandrov solution of \eqref{eq:successive-dirichlet}. For every integer $j\ge1$,
set $O_j=T_{S_j}(S_j)$ and $Z_j:=V_j-W_j$ there, with
$V_j,W_j$ defined by \eqref{eq:successive-V-definition} and \eqref{eq:successive-W-definition}. Then there exists $C>0$, depending
only on $n$, such that, for every integer $j\ge1$,
\begin{equation}\label{eq:bmo-schauder}
 \|D^3Z_j\|_{L^\infty(T_j(S_{j+1}))}
 \le C\bigl(\delta_{S_j}+\delta_{S_{j-1}}\bigr).
\end{equation}
\end{lem}
\begin{proof}
Apply \eqref{eq:bmo-sup-comparison} to the solution $v_\ell$ of
\eqref{eq:successive-dirichlet} on $S_\ell$. Then $\|u-v_\ell\|_{L^\infty(S_\ell)}\le Ch_\ell\delta_{S_\ell}$
for $\ell=j,j-1$. Using \eqref{eq:successive-V-definition} and
\eqref{eq:successive-W-definition}, the triangle inequality on
$S_j\subset S_{j-1}$, and $h_{j-1}/h_j=\tau^{-1}$, we obtain
\begin{equation}\label{eq:successive-sup}
 \|V_j-W_j\|_{L^\infty(O_j)}
 \le C(\delta_{S_j}+\tau^{-1}\delta_{S_{j-1}})\quad\forall j\ge1.
\end{equation}

The two comparison equations have different constant right-hand sides. Their difference can be estimated using the density oscillation on the larger section.
In $L^n(S_j,dx/|S_j|)$, the norms of $f^{1/n}$ and the constant
$f_{S_{j-1}}^{1/n}$ are $f_{S_j}^{1/n}$ and $f_{S_{j-1}}^{1/n}$,
respectively. The reverse triangle inequality therefore gives
\begin{equation}\label{eq:successive-density-means}
 |f_{S_j}^{1/n}-f_{S_{j-1}}^{1/n}| \le\left(\fint_{S_j}|f^{1/n}-f_{S_{j-1}}^{1/n}|^n\dx\right)^{1/n} \le\left(\frac{|S_{j-1}|}{|S_j|}\right)^{1/n} f_{S_{j-1}}^{1/n}\delta_{S_{j-1}}.
\end{equation}
Convex homothety gives $|S_{j-1}|/|S_j|\le\tau^{-n}$. Moreover,
\begin{equation}\label{eq:successive-mean-normalization}
 h_j^{-1}|\det A_j|^{-2/n}f_{S_{j-1}}^{1/n}
 =\tau^{-1}|\det J_{j-1}|^{2/n}
   h_{j-1}^{-1}|\det A_{j-1}|^{-2/n}f_{S_{j-1}}^{1/n}.
\end{equation}
By \eqref{eq:change-hessian} and \eqref{eq:mean-normalized},
\[
 h_{j-1}^{-1}|\det A_{j-1}|^{-2/n}f_{S_{j-1}}^{1/n}
 =\left(\fint_{O_{j-1}}\det D^2V_{j-1}\,dy\right)^{1/n}
 \le C(n).
\]
Here \eqref{eq:osc-dc} permits $C_d=2^{n+1}$ and $\beta=1/2$ in
\eqref{eq:mean-normalized}. Using \eqref{eq:bmo-transition-bounds} in
\eqref{eq:successive-mean-normalization} bounds its right-hand side by
$C(n)\tau^{-1}q^2$.
For every integer $j\ge1$, the determinant transformation gives
\[
 \det D^2V_j=h_j^{-n}|\det A_j|^{-2}f_{S_j}
 \quad\text{and}\quad
 \det D^2W_j=h_j^{-n}|\det A_j|^{-2}f_{S_{j-1}}.
\]
For every integer $j\ge1$, set
\begin{equation}\label{eq:successive-forcing-definition}
 \gamma_j^*:=h_j^{-1}|\det A_j|^{-2/n}
       (f_{S_j}^{1/n}-f_{S_{j-1}}^{1/n}).
\end{equation}
Equations \eqref{eq:successive-density-means} and
\eqref{eq:successive-mean-normalization} give
\begin{equation}\label{eq:successive-forcing-bound}
 |\gamma_j^*|\le
 h_j^{-1}|\det A_j|^{-2/n}f_{S_{j-1}}^{1/n}
 \left(\frac{|S_{j-1}|}{|S_j|}\right)^{1/n}\delta_{S_{j-1}}
 \le C(n)\tau^{-2}q^2\delta_{S_{j-1}}
 \le C\delta_{S_{j-1}}.
\end{equation}
To obtain an equation for $Z_j$ in the coordinates of $S_j$, interpolate between the two Hessians in the determinant.
For every $y\in O_j$ and $t\in[0,1]$, define
\[
 B_{j,t}(y):=(1-t)D^2W_j(y)+tD^2V_j(y) \quad\text{and}\quad a_j(y):=\int_0^1\frac1n(\det B_{j,t}(y))^{1/n}B_{j,t}(y)^{-1}\,dt.
\]
For every $y\in O_j$ and $t\in[0,1]$,
\[
 \frac{d}{dt}(\det B_{j,t})^{1/n}
 =\frac1n(\det B_{j,t})^{1/n}\operatorname{tr}(B_{j,t}^{-1}D^2Z_j).
\]
Integrating from $0$ to $1$ gives
\begin{equation}\label{eq:successive-linear-equation}
 \operatorname{tr}(a_jD^2Z_j)=(\det D^2V_j)^{1/n}-(\det D^2W_j)^{1/n}=\gamma_j^*.
\end{equation}
By \eqref{eq:successive-transformed-bounds} and
\eqref{eq:comparison-interior-ellipticity}, there are $\ell_0,L_0>0$,
depending only on $n$ after fixing $\tau$, such that
$\ell_0I\le B_{j,t}\le L_0I$ for every $y\in O_j$ with
$\dist{y,T_j(S_{j+1})}<2d$ and every $t\in[0,1]$,
where $d$ satisfies \eqref{eq:successive-interior-separation}. Hence
\[
 \frac{\ell_0}{nL_0}I
 \le\frac1n(\det B_{j,t})^{1/n}B_{j,t}^{-1}
 \le\frac{L_0}{n\ell_0}I.
\]
Integration in $t$ gives
\[
 \frac{\ell_0}{nL_0}I\le a_j\le\frac{L_0}{n\ell_0}I.
\]
For every $j\ge1$, $t\in[0,1]$, and $\ell\in\{1,\ldots,n\}$,
apply the following identities with $B:=B_{j,t}$:
\begin{equation}\label{eq:matrix-differentiation-identities}
 \partial_\ell(B^{-1})=-B^{-1}(\partial_\ell B)B^{-1} \quad\text{and}\quad \partial_\ell(\det B)^{1/n} =\frac1n(\det B)^{1/n}\operatorname{tr}(B^{-1}\partial_\ell B).
\end{equation}
Equations \eqref{eq:matrix-differentiation-identities} with $B=B_{j,t}$, their successive derivatives, and
\eqref{eq:comparison-interior-derivatives} and
\eqref{eq:successive-transformed-bounds} bound every derivative
of $a_j$ uniformly for $y\in O_j$ with
$\dist{y,T_j(S_{j+1})}<2d$.
With $d$ fixed in \lemref{lem:successive-normalization}, for every
integer $r\ge1$ there is $C_r=C(n,r)>0$ such that
\begin{equation}\label{eq:successive-coefficient-derivatives}
 \|D^ra_j(y)\|\le C_r
 \quad\forall j\ge1,\quad\forall y\in O_j
 \text{ with }\dist{y,T_j(S_{j+1})}<2d.
\end{equation} For every integer $j\ge1$, define
\[
 N_j:=\{y\in O_j:\dist{y,T_j(S_{j+1})}<2d\}
\]
and
\[
 N'_j:=\{y\in O_j:\dist{y,T_j(S_{j+1})}<d\}.
\]
Then $\overline{N_j}\subset O_j$ and
$\dist{N'_j,\partial N_j}\ge d$. Since $N_j=T_j(S_{j+1})+B(0,2d)$, the set $N_j$ is convex;
$N_j\subset O_j\subset B_n$ gives $\diam{N_j}\le2n$. Thus \eqref{eq:successive-coefficient-derivatives}, with $r=1,2$, implies
\[
 [Da_j]_{C^{1/2}(N_j)}
 \le C\bigl(\|Da_j\|_{L^\infty(N_j)}
           +\|D^2a_j\|_{L^\infty(N_j)}\bigr)\le C.
\]
Also $[\gamma_j^*]_{C^{1/2}(N_j)}=0$ and
$\|\gamma_j^*\|_{C^{1/2}(N_j)}=|\gamma_j^*|$, since \eqref{eq:successive-forcing-definition} is independent of $y$.
Using \eqref{eq:successive-coefficient-derivatives}, the interior
Schauder estimate for \eqref{eq:successive-linear-equation} gives
\begin{equation}\label{eq:successive-first-schauder}
 \|Z_j\|_{C^{2,1/2}(N'_j)}
 \le C\bigl(\|Z_j\|_{L^\infty(O_j)}+|\gamma_j^*|\bigr)
 \le C(\delta_{S_j}+\delta_{S_{j-1}}),
\end{equation}
by \eqref{eq:successive-sup} and \eqref{eq:successive-forcing-bound}.
The forcing in \eqref{eq:successive-linear-equation} is constant. Thus differentiation leaves only the coefficient derivative on the right, and we obtain
\begin{equation}\label{eq:successive-differentiated-equation}
 \operatorname{tr}(a_jD^2(\partial_\ell Z_j))=-\operatorname{tr}((\partial_\ell a_j)D^2Z_j)
 \quad\forall\ell=1,\ldots,n.
\end{equation}
The right-hand side of \eqref{eq:successive-differentiated-equation} satisfies
\begin{equation}\label{eq:successive-forcing-holder}
 \|\operatorname{tr}((\partial_\ell a_j)D^2Z_j)\|_{C^{1/2}(N'_j)}
 \le C\|\partial_\ell a_j\|_{C^{1/2}(N'_j)}
          \|D^2Z_j\|_{C^{1/2}(N'_j)} 
 \le C(\delta_{S_j}+\delta_{S_{j-1}}).
\end{equation}
Equation \eqref{eq:successive-first-schauder} also gives
\begin{equation}\label{eq:successive-gradient-bound}
 \|\partial_\ell Z_j\|_{L^\infty(N'_j)}
 \le C(\delta_{S_j}+\delta_{S_{j-1}})
 \quad\forall\ell=1,\ldots,n.
\end{equation}
Applying the interior Schauder estimate to
\eqref{eq:successive-differentiated-equation}, using
\eqref{eq:successive-coefficient-derivatives},
\eqref{eq:successive-forcing-holder}, and
\eqref{eq:successive-gradient-bound}, gives, for every $\ell=1,\ldots,n$,
\begin{equation}\label{eq:successive-second-schauder}
 \begin{aligned}
 \|D^2\partial_\ell Z_j\|_{L^\infty(T_j(S_{j+1}))}
 &\le C\bigl(\|\partial_\ell Z_j\|_{L^\infty(N'_j)}
       +\|\operatorname{tr}((\partial_\ell a_j)D^2Z_j)\|_{C^{1/2}(N'_j)}\bigr).
 \end{aligned}
\end{equation}
Combining \eqref{eq:successive-second-schauder} with
\eqref{eq:successive-gradient-bound} and \eqref{eq:successive-forcing-holder} proves
\eqref{eq:bmo-schauder}.

The estimates \eqref{eq:successive-first-schauder} and
\eqref{eq:successive-second-schauder} use
\cite[Theorems~6.2 and~6.17]{GT} on the nested
domains $N_j$, $N'_j$, and $T_j(S_{j+1})$, separated by $d$.
\end{proof}

\begin{remark}
Replacing the density by its mean on each section introduces the constant
$\gamma_j^*$ in \eqref{eq:successive-linear-equation} when two successive
means differ. By \eqref{eq:successive-forcing-bound},
$|\gamma_j^*|\le C(n)\delta_{S_{j-1}}$. In
\cite[Lemma~2.2 and (2.18)--(2.19)]{JianWang}, Jian and Wang estimated
third derivatives of successive comparisons and summed their Hessian differences.
\end{remark}

\begin{lem}[Oscillation of successive comparisons]\label{lem:successive-comparisons}
Let $u$ be a strictly convex $C^1$ Aleksandrov solution as in \eqref{eq:aleksandrov}. Fix $x\in\Omega$ and
$h_0>0$ with $S_0:=S_u(x,h_0)\Subset\Omega$.
Assume $\eta_f(R)\le2^{-n}$ for $R=S_u(x,t)$, $0<t\le h_0$.
Take $\tau$ from \lemref{lem:successive-normalization}, set $S_j=S_u(x,\tau^j h_0)$ for $j\ge0$,
and let $v_j$ be the convex Aleksandrov solution of \eqref{eq:successive-dirichlet}. Let $q:=1/2$.
Then there exists $C>0$, depending only on $n$, such that, for all
integers $k>j\ge1$,
\begin{equation}\label{eq:successive-comparison}
 \sup_{y\in S_k}
 \|D^2(v_j-v_{j-1})(y)-D^2(v_j-v_{j-1})(x)\|
 \le Cq^{k-j}\alpha_{S_j}(\delta_{S_j}+\delta_{S_{j-1}}).
\end{equation}
For every integer $k\ge1$,
\begin{equation}\label{eq:initial-comparison}
 \sup_{y\in S_k}\|D^2v_0(y)-D^2v_0(x)\|
 \le Cq^k\alpha_{S_0}.
\end{equation}
\end{lem}
\begin{proof}
For integers $k>j\ge1$ and $y\in S_k$, the segment joining
$T_jx$ and $T_jy$ lies in the convex set $T_j(S_{j+1})$.
The fundamental theorem of calculus along this segment implies
\[
 \|D^2Z_j(T_jy)-D^2Z_j(T_jx)\|
 \le\|D^3Z_j\|_{L^\infty(T_j(S_{j+1}))}|T_jy-T_jx|.
\]
Equations \eqref{eq:successive-V-definition} and
\eqref{eq:successive-W-definition}, with $Z_j=V_j-W_j$, give
\begin{equation}\label{eq:successive-difference-transform}
 D^2(v_j-v_{j-1})(y)
 =h_jA_j^{\mathsf T}D^2Z_j(T_jy)A_j.
\end{equation}
Subtracting \eqref{eq:successive-difference-transform} evaluated at $x$ from the same equation evaluated at $y$, taking norms, and using
$h_j\|A_j\|^2=\alpha_{S_j}$, \eqref{eq:bmo-schauder}, and
\eqref{eq:bmo-descendant-diameter}, we obtain
\[
 \sup_{y\in S_k}
 \|D^2(v_j-v_{j-1})(y)-D^2(v_j-v_{j-1})(x)\|
 \le C q^{k-j}\alpha_{S_j}
        \bigl(\delta_{S_j}+\delta_{S_{j-1}}\bigr).
\]
This proves \eqref{eq:successive-comparison}.
For every integer $k\ge1$, \eqref{eq:comparison-interior-derivatives}
with derivative order $3$ and \eqref{eq:bmo-descendant-diameter}
with $j=0$ give
\[
 \sup_{y\in S_k}\|D^2v_0(y)-D^2v_0(x)\| \le h_0\|A_0\|^2 \|D^3V_0\|_{L^\infty(T_0(S_1))}\diam{T_0(S_k)} \le C\alpha_{S_0}q^k.
\]
This proves \eqref{eq:initial-comparison}.
\end{proof}

\subsection{Telescoping the comparison estimates}

\begin{prop}[Telescoping estimate for the Hessian]\label{prop:linear-telescope}
Let $u$ be a strictly convex $C^1$ Aleksandrov solution as in \eqref{eq:aleksandrov}.
Let $\tau$ and $q=1/2$ be as in \lemref{lem:successive-normalization}.
There exists $C>0$, depending only on $n$, with the following property. Let $x_0\in\Omega$ and $h_0>0$
satisfy $S_0:=S_u(x_0,h_0)\Subset\Omega$. Assume $\eta_f(R)\le2^{-n}$ for $R=S_u(x_0,t)$, $0<t\le h_0$.

For every integer $j\ge0$, define $S_j:=S_u(x_0,\tau^jh_0)$.
Then, for every integer $k\ge1$,
\begin{equation}\label{eq:linear-telescope}
 \mathcal E(D^2u;S_k)
 \le C\left[q^k\alpha_{S_0}+\alpha_{S_{k-1}}\delta_{S_{k-1}}
     +\sum_{j=1}^{k-1}q^{k-j}\alpha_{S_j}(\delta_{S_j}+\delta_{S_{j-1}})\right].
\end{equation}
\end{prop}

\begin{proof}
Use the constants $\tau,q$ and comparison functions $v_j$ from
\lemref{lem:successive-comparisons} with $x=x_0$.
For every constant matrix $P\in\mathbb R^{n\times n}$, the triangle
inequality gives
\[
 \mathcal E(D^2u;S_k)
 \le \fint_{S_k}\|D^2u-P\|\dx+\|(D^2u)_{S_k}-P\|
 \le 2\fint_{S_k}\|D^2u-P\|\dx.
\]
On $S_k$, the last comparison available on a larger section is $v_{k-1}$. We therefore take $P:=D^2v_{k-1}(x_0)$ for $k\ge1$.
On $S_k$, the identity
$v_{k-1}=v_0+\sum_{j=1}^{k-1}(v_j-v_{j-1})$ yields
\begin{align}
 \mathcal E(D^2u;S_k)
 &\le 2\fint_{S_k}\|D^2u-D^2v_{k-1}\|\dx
       +2\sup_{y\in S_k}\|D^2v_0(y)-D^2v_0(x_0)\|\notag\\
 &\quad+2\sum_{j=1}^{k-1}\sup_{y\in S_k}
    \|D^2(v_j-v_{j-1})(y)-D^2(v_j-v_{j-1})(x_0)\|.\label{eq:telescope-decomposition}
\end{align}

In \eqref{eq:telescope-decomposition} use \eqref{eq:sharp-original-comparison} with
$S=S_{k-1}$ and $a=\tau\le1/16$. The first average is at most
$C(n,\tau)\alpha_{S_{k-1}}\delta_{S_{k-1}}$.
Equations \eqref{eq:initial-comparison} and \eqref{eq:successive-comparison}
bound the remaining two terms by the initial and summed terms in \eqref{eq:linear-telescope}.
\end{proof}

\begin{lem}[Two-sided comparison of section sizes]\label{lem:size-growth}
Let $u$ be a strictly convex $C^1$ Aleksandrov solution as in \eqref{eq:aleksandrov}.
Fix $x_0\in\Omega$ and $h_0>0$ with $S_0=S_u(x_0,h_0)\Subset\Omega$.
Suppose $\eta_f(R)\le2^{-n}$ for $R=S_u(x_0,t)$, $0<t\le h_0$.
For $j\ge0$ put $S_j:=S_u(x_0,\tau^jh_0)$ with $\tau$ from
Proposition~\ref{prop:linear-telescope}. Then there exist $C_0,C_1\ge1$,
depending only on $n$, such that
\begin{equation}\label{eq:size-growth}
 C_0^{-1}\exp\!\left(-C_1\sum_{i=j}^{k}\delta_{S_i}\right)
 \le\frac{\alpha_{S_k}}{\alpha_{S_j}}
 \le C_0\exp\!\left(C_1\sum_{i=j}^{k}\delta_{S_i}\right)
 \qquad\forall\,0\le j<k.
\end{equation}
\end{lem}
\begin{proof}
Put $M_i:=D^2v_i(x_0)$ for $i\ge0$. For $i\ge1$, apply
\eqref{eq:successive-interior-ellipticity} at $T_ix_0$. By
\eqref{eq:successive-V-definition} and \eqref{eq:successive-W-definition},
\begin{equation}\label{eq:both-comparison-matrices}
 \lambda_{\rm ch} h_iA_i^{\mathsf T}A_i\le M_i
 \quad\text{and}\quad
 \lambda_{\rm ch} h_iA_i^{\mathsf T}A_i\le M_{i-1}.
\end{equation}
At $y=x_0$, substitute \eqref{eq:both-comparison-matrices} into
\eqref{eq:successive-difference-transform} and use \eqref{eq:successive-first-schauder}.
For every $\zeta\in\rn$ and $i\ge1$,
\[
 \begin{aligned}
 |\la(M_i-M_{i-1})\zeta,\zeta\ra|
 &\le C(\delta_{S_i}+\delta_{S_{i-1}})h_i|A_i\zeta|^2\\
 &\le (C/\lambda_{\rm ch})(\delta_{S_i}+\delta_{S_{i-1}})
       \min_{\ell\in\{i-1,i\}}\la M_\ell\zeta,\zeta\ra .
 \end{aligned}
\]
The minimum of the two quadratic forms bounds the increment relative to either matrix. Consequently,
\begin{equation}\label{eq:two-matrix-order}
 \frac{M_{i-1}}{1+(C/\lambda_{\rm ch})(\delta_{S_i}+\delta_{S_{i-1}})}
 \le M_i\le
 \bigl[1+(C/\lambda_{\rm ch})(\delta_{S_i}+\delta_{S_{i-1}})\bigr]M_{i-1}.
\end{equation}
For $0\le j<k$, the product of the factors on the right satisfies
\[
 \prod_{i=j+1}^k\bigl[1+(C/\lambda_{\rm ch})(\delta_{S_i}+\delta_{S_{i-1}})\bigr]
 \le \exp\!\left((2C/\lambda_{\rm ch})\sum_{i=j}^k\delta_{S_i}\right).
\]
By \eqref{eq:successive-V-definition},
\eqref{eq:normalized-inner-sections}, and \eqref{eq:comparison-interior-ellipticity}
at $T_ix_0$, one has
\begin{equation}\label{eq:metric-at-center}
 c h_iA_i^{\mathsf T}A_i\le M_i\le C h_iA_i^{\mathsf T}A_i
 \qquad\forall i\ge0 .
\end{equation}
Taking operator norms in \eqref{eq:metric-at-center} yields
$c\alpha_{S_i}\le\|M_i\|\le C\alpha_{S_i}$. Iteration of
\eqref{eq:two-matrix-order} from $i=j+1$ to $i=k$ proves \eqref{eq:size-growth}.
\end{proof}

\section{Relative Hessian oscillation and localized integrability}\label{sec:main-proof}

\subsection{Initial heights and differentiation on sections}

\begin{lem}\label{lem:initial-heights}
Let $u$ be a strictly convex $C^1$ Aleksandrov solution as in \eqref{eq:aleksandrov}.
Fix $x_0\in\Omega$ and $h_0>0$ with $S_0=S_u(x_0,h_0)\Subset\Omega$.
Assume $\eta_f(R)\le2^{-n}$ for $R=S_0$ and every section $R\Subset S_0$. Then there exist $\tau_0\in(0,1/8)$ and
$C>0$, depending only on $n$, such that
\begin{equation}\label{eq:initial-size}
 S_u(x,2\tau_0h_0)\Subset S_0\quad\text{and}\quad
 \alpha_{S_u(x,\tau_0h_0)}\le C\alpha_{S_0}\qquad\forall x\in S_0^{1/8} .
\end{equation}
\end{lem}
\begin{proof}
By \eqref{eq:osc-dc}, take $\beta=1/2$ and $C_d=2^{n+1}$.
With $\tau_0=\sigma_g/32$, formula \eqref{eq:recenter} at height $h_0/8$ implies
\[
 \overline{S_u(x,2\tau_0h_0)}\subset S_u(x,\sigma_g h_0/8)
 \subset S_u(x_0,h_0/4)\Subset S_0\qquad\forall x\in S_0^{1/8} .
\]
The inclusion provides a common starting height. To compare the corresponding Hessian averages we also need a lower bound for the widths at that height.
Normalize $S_0$ by $T_{S_0}$. Write $O=T_{S_0}(S_0)$ and
$\widetilde u(y)=h_0^{-1}\delta_u(x_0,T_{S_0}^{-1}y)-1$ for $y\in O$.
By \eqref{eq:normalized-inner-sections}, $\dist{T_{S_0}(S_0^{1/8}),\partial O}\ge d$
for some dimensional $d>0$. Since $-1\le \widetilde u\le0$, directional
difference quotients of length $d/4$ give
$|\nabla \widetilde u|\le4/d$ within distance $d/2$ of $T_{S_0}(S_0^{1/8})$.
For $r_*=\min\{d/4,\tau_0d/16\}$, $y\in T_{S_0}(S_0^{1/8})$, and $|z-y|<r_*$,
\[
 \delta_{\widetilde u}(y,z)\le |\widetilde u(z)-\widetilde u(y)|+|\nabla \widetilde u(y)|\,|z-y|
 \le (8/d)|z-y|<\tau_0.
\]
For $x\in S_0^{1/8}$ set $R=S_u(x,\tau_0h_0)$. Since
$\delta_{\widetilde u}(T_{S_0}x,T_{S_0}z)=h_0^{-1}\delta_u(x,z)$, we have
$x+r_*A_{S_0}^{-1}B_1\subset R$. The minimum width of this
ellipsoid is $2r_*/\|A_{S_0}\|$. By \eqref{eq:minimum-width-bounds},
\[
 2r_*/\|A_{S_0}\|\le w_{\min}(R)\le 2n/\|A_R\|
 \qquad
 \text{and}\qquad \alpha_R\le\tau_0(n/r_*)^2\alpha_{S_0}.
\]
\end{proof}

\begin{lem}\label{lem:section-differentiation}
Let $u$ be a strictly convex $C^1$ Aleksandrov solution as in \eqref{eq:aleksandrov}.
Fix $x_0\in\Omega$ and $h_0>0$ with $S_0=S_u(x_0,h_0)\Subset\Omega$.
Suppose $\eta_f(R)\le2^{-n}$ for $R=S_0$ and all sections $R\Subset S_0$.
Take $\tau_0$ from \eqref{eq:initial-size}.
Then for every $g\in L^1(S_0)$,
\begin{equation}\label{eq:section-differentiation}
 \lim_{h\downarrow0}\fint_{S_u(x,h)}g\,dx=g(x)
 \qquad\text{for almost every }x\in S_0^{1/8} .
\end{equation}
For each $x\in S_0^{1/8}$, $h\mapsto\fint_{S_u(x,h)}g\,dx$ is continuous
on $(0,\tau_0h_0]$.
\end{lem}
\begin{proof}
Take $\sigma$ from \eqref{eq:cover-engulf} and put
$b=\min\{\tau_0,\sigma/8\}h_0$. Set
\[
 \mathcal M g(x):=\sup_{0<h<b}\fint_{S_u(x,h)}|g(y)|\,dy
 \qquad\forall\,x\in S_0^{1/8}.
\]
Take $(x_i,h_i)\to(x,h)$ in $S_0^{1/8}\times(0,\tau_0h_0]$. By continuity of
$\delta_u$, $\mathbf1_{S_u(x_i,h_i)}(y)\to\mathbf1_{S_u(x,h)}(y)$ for
$y\in S_0\setminus\partial S_u(x,h)$. The boundary of this convex set is null.
All sections lie in $S_0$ by \eqref{eq:initial-size}. Dominated convergence yields
\[
 \frac{\int_{S_0}g\,\mathbf1_{S_u(x_i,h_i)}\,dy}
      {\int_{S_0}\mathbf1_{S_u(x_i,h_i)}\,dy}
 \longrightarrow \frac{\int_{S_u(x,h)}g\,dy}{|S_u(x,h)|}.
\]

Let $K$ be a compact subset of $\{x\in S_0^{1/8}:\mathcal M g(x)>t\}$,
where $t>0$. For each $x\in K$ choose $0<h_x<b$ at which the
average of $|g|$ exceeds $t$. From a finite cover of $K$ by these
sections select one of largest height, discard those meeting it, and
repeat. Write $R_i=S_u(x_i,h_i)$ for the pairwise disjoint selected
sections. Applying \eqref{eq:cover-engulf} with heights
$h_x/\sigma,h_i/\sigma\le h_0/8$ places each discarded section inside
one of the sections $S_u(x_i,h_i/\sigma)$. Convexity implies
$x_i+\sigma(S_u(x_i,h_i/\sigma)-x_i)\subset R_i$, so
\[
 |K|\le\sigma^{-n}\sum_i|R_i|
 \le\frac{\sigma^{-n}}{t}\sum_i\int_{R_i}|g|\dx
 \le\frac{\sigma^{-n}}t\|g\|_{L^1(S_0)}.
\]
Inner regularity gives the same bound for $|\{\mathcal M g>t\}|$.
For $\varphi\in C_c(S_0)$ the averages converge to $\varphi(x)$,
since strict convexity makes $\min_{|y-x|=r}\delta_u(x,y)>0$ on every
sphere with $\overline{B(x,r)}\subset S_0$. Hence the exceptional
set on which $\limsup_{h\downarrow0}|\fint_{S_u(x,h)}g\,dy-g(x)|>2t$
lies in $\{\mathcal M(g-\varphi)>t\}\cup\{|g-\varphi|>t\}$ and has
measure at most $(1+\sigma^{-n})\|g-\varphi\|_{L^1(S_0)}/t$.
Approximation in $L^1(S_0)$ proves \eqref{eq:section-differentiation}.
\end{proof}

\subsection{Selection by the mean of the Hessian norm}

\begin{lem}[A Gurov--Reshetnyak estimate on sections]\label{lem:section-gr}
Let $u$ be a strictly convex $C^1$ Aleksandrov solution as in \eqref{eq:aleksandrov}.
Fix $x_0\in\Omega$ and $h_0>0$ with $S_0=S_u(x_0,h_0)\Subset\Omega$.
Assume $\eta_f(R)\le2^{-n}$ for $R=S_0$ and every section $R\Subset S_0$.
Let $w\in L^1(S_0)$ be nonnegative and write $w_R:=\fint_R w\dx$
for measurable $R\subset S_0$ with $|R|>0$. Take $\tau_0$ from \eqref{eq:initial-size}, and fix $0<h_b\le\tau_0h_0$. Suppose that $\omega_{\rm GR}>0$ and $K_{\rm av}\ge1$ satisfy
\begin{align}
 \fint_S |w-w_S|\dx&\le\omega_{\rm GR} w_S
 \quad S=S_u(x,h),\quad\forall\,x\in S_0^{1/8},\quad\forall\,0<h\le h_b\label{eq:gr-osc}\\
 \intertext{and}
 w_{S_u(x,h_b)}&\le K_{\rm av} w_{S_0^{1/8}}\qquad\forall x\in S_0^{1/8}.\label{eq:gr-start}
\end{align}
Let $p>1$, put $\sigma_{\rm GR}:=5\omega_{\rm GR}/(2\nu)$ with $\nu$ from
\eqref{eq:intersection}, and suppose that
\begin{equation}\label{eq:gr-parameters}
 2\sigma_{\rm GR} p\le\log(3/2).
\end{equation}
Then
\begin{equation}\label{eq:gr-conclusion}
 \left(\fint_{S_0^{1/8}} w^p\dx\right)^{1/p}\le7^{1/p}K_{\rm av}^{1-1/p}w_{S_0^{1/8}} .
\end{equation}
\end{lem}
\begin{proof}
\emph{Contraction of the superlevel integral.}
If $w_{S_0^{1/8}}=0$, then $w=0$ almost everywhere on $S_0^{1/8}$. Assume $w_{S_0^{1/8}}>0$ and
take $\sigma$ from \eqref{eq:cover-engulf} and put $b_{\rm GR}:=1+2\sigma_{\rm GR}$.
By \eqref{eq:gr-parameters}, $0<\sigma_{\rm GR}\le\log(3/2)/(2p)<1/4$.
For $t\ge K_{\rm av}w_{S_0^{1/8}}$ set $\Phi(t)=\int_{S_0^{1/8}\cap\{w>t\}}w\dx$.
At every $x\in S_0^{1/8}\cap\{w>b_{\rm GR} t\}$ where \eqref{eq:section-differentiation}
holds for $g=w$, the averages tend to $w(x)>b_{\rm GR} t$. By
\eqref{eq:gr-start} the average at height $h_b$ is at most $t$.
Continuity in Lemma~\ref{lem:section-differentiation} gives
$0<h_x<h_b$ such that $w_S=(1+\sigma_{\rm GR})t$ for $S=S_u(x,h_x)$.
Since $\int_S(w-w_S)\dx=0$, \eqref{eq:gr-osc} yields
\[
 \int_S(w-w_S)_+\dx=\int_S(w_S-w)_+\dx
 =\tfrac12\int_S|w-w_S|\dx
 \le\tfrac12\omega_{\rm GR}(1+\sigma_{\rm GR})t|S|.
\]
On $S\cap\{w\le t\}$ one has $w_S-w\ge\sigma_{\rm GR}t$.
On $S\cap\{w>b_{\rm GR}t\}$ one has
$w-w_S>\sigma_{\rm GR}t$ and hence
$w\le (1+2\sigma_{\rm GR})(w-w_S)/\sigma_{\rm GR}$.
Using $\omega_{\rm GR}/(2\sigma_{\rm GR})=\nu/5$ and $\sigma_{\rm GR}<1/4$, we obtain
\begin{align}
 \frac{|S\cap\{w\le t\}|}{|S|}
 &\le\frac{(1+\sigma_{\rm GR})\omega_{\rm GR}}{2\sigma_{\rm GR}}
 \le\frac{\nu}{4}\label{eq:average-selected-low}\\
 \intertext{and}
 \frac{1}{t|S|}\int_{S\cap\{w>b_{\rm GR}t\}}w\dx
 &\le\frac{(1+\sigma_{\rm GR})(1+2\sigma_{\rm GR})\omega_{\rm GR}}{2\sigma_{\rm GR}}
 \le\frac{3\nu}{8}.\label{eq:average-selected-high}
\end{align}
Only the portion inside $S_0^{1/8}$ contributes to $\Phi(t)$. The intersection estimate supplies this portion even for centers near its boundary.
For $S^\sigma=S_u(x,\sigma h_x)$, \eqref{eq:intersection} and
\eqref{eq:average-selected-low} imply
\[
 \int_{S^\sigma\cap S_0^{1/8}\cap\{w>t\}}w\dx
 \ge t\bigl(|S^\sigma\cap S_0^{1/8}|-|S\cap\{w\le t\}|\bigr)
 \ge\tfrac{3\nu}{4}\,t|S|.
\]
It follows from \eqref{eq:average-selected-high} that
\begin{equation}\label{eq:relative-tail-section}
 \int_{S\cap\{w>b_{\rm GR} t\}}w\dx
 \le\tfrac12\int_{S^\sigma\cap S_0^{1/8}\cap\{w>t\}}w\dx .
\end{equation}
The contraction appears on the right of \eqref{eq:relative-tail-section}, so disjointness is needed only for the contracted sections.
Let $K\subset S_0^{1/8}\cap\{w>b_{\rm GR} t\}$ be compact and suppose \eqref{eq:section-differentiation}
holds with $g=w$ at each $x\in K$. From a finite cover by the sections
$S_u(x,\sigma h_x)$ choose one of largest height, discard those meeting it,
and repeat. For the chosen centers $x_i$, the sets $S_u(x_i,\sigma h_{x_i})$
are disjoint and \eqref{eq:cover-engulf} implies $K\subset\bigcup_i S_u(x_i,h_{x_i})$.
By \eqref{eq:relative-tail-section} and disjointness of the contracted sections,
\[
 \int_K w\dx
 \le\sum_i\int_{S_u(x_i,h_{x_i})\cap\{w>b_{\rm GR}t\}} w\dx
 \le\tfrac12\sum_i\int_{S_u(x_i,\sigma h_{x_i})\cap S_0^{1/8}\cap\{w>t\}} w\dx
 \le\tfrac12\Phi(t).
\]
Since \eqref{eq:section-differentiation} holds almost everywhere on $S_0^{1/8}$,
inner regularity of $w\,dx$ yields
\begin{equation}\label{eq:tail-contraction}
 \Phi(b_{\rm GR} t)\le\tfrac12\Phi(t)\qquad\forall t\ge K_{\rm av}w_{S_0^{1/8}} .
\end{equation}

\emph{Integration of the superlevel estimates.}
Each increase in level costs a factor $b_{\rm GR}^{p-1}$ when passing from $w$ to $w^p$. To sum against the factor $1/2$ in \eqref{eq:tail-contraction}, use \eqref{eq:gr-parameters} to obtain
\begin{equation}\label{eq:threshold}
 b_{\rm GR}^{p-1}\le e^{2\sigma_{\rm GR}(p-1)}\le3/2 .
\end{equation}
Put $t_0=K_{\rm av}w_{S_0^{1/8}}$. On $S_0^{1/8}\cap\{w\le t_0\}$, $w^p\le t_0^{p-1}w$.
On $S_0^{1/8}\cap\{b_{\rm GR}^jt_0<w\le b_{\rm GR}^{j+1}t_0\}$,
$w^p\le (b_{\rm GR}^{j+1}t_0)^{p-1}w$. By \eqref{eq:tail-contraction},
$\Phi(b_{\rm GR}^j t_0)\le2^{-j}\int_{S_0^{1/8}}w\dx$ for every $j\ge0$.
Sum over the disjoint level sets and use \eqref{eq:threshold} to obtain
\[
 \fint_{S_0^{1/8}}w^p\dx
 \le t_0^{p-1}w_{S_0^{1/8}}
 \left(1+\frac{b_{\rm GR}^{p-1}}{1-b_{\rm GR}^{p-1}/2}\right)
 \le 7 K_{\rm av}^{p-1}(w_{S_0^{1/8}})^p .
\]
Taking the $p$th root proves \eqref{eq:gr-conclusion}.
\end{proof}

\subsection{Relative oscillation on nested sections}\label{subsec:linear-comparison}
Fix $\tau$ as in \lemref{lem:successive-normalization}. Let $C_*$ be the coefficient needed in the exponential in \eqref{eq:relative-scale-by-scale}, as determined by \eqref{eq:two-matrix-order} below. Choose $\varepsilon_*>0$ so that
\begin{equation}\label{eq:sharp-smallness}
 n\varepsilon_*\le2^{-n}\quad\text{and}\quad \sqrt\tau\, e^{C_*\varepsilon_*}\le3/4 .
\end{equation}
The two conclusions of \thmref{thm:relative-hessian} on a chain use different information about the same comparisons. We first retain each $\delta_{S_j}$, then estimate the result in terms of their maximum.
\begin{proof}[Proof of \thmref{thm:relative-hessian}]
We first assume \eqref{eq:centered-small} and write $D^2u$ for $D^2_{\rm ac}u$. By \eqref{eq:relative-osc-equivalence} and \eqref{eq:sharp-smallness}, \eqref{eq:bmo-density-hypothesis} holds. On each centered section $S$, $f_S>0$ and $\det D^2_{\rm ac}u=f$ almost everywhere imply $\fint_S\|D^2u\|\dx>0$. Write $h_j=\tau^jh_0$, $S_j=S_u(x,h_j)$,
$A_j=A_{S_j}$ and $\delta_j=\delta_{S_j}$ for $j\ge0$, and put
$\varepsilon_k=\max_{0\le j\le k}\delta_j$ for $k\ge1$.
By \eqref{eq:sharp-smallness}, \eqref{eq:buffered-hessian-average} applies
with $S=S_k$, $\widehat S=S_{k-1}$ and $L=1/\tau$, so that
$\fint_{S_k}\|D^2u\|\dx\ge c(n)\alpha_{S_k}$.
The estimate in the original coordinates involves both $\alpha_{S_j}/\alpha_{S_k}$ and $\|A_jA_k^{-1}\|$. We bound these factors by comparing the two quadratic forms.
Choose the dimensional constant $C_*$ in $L_{j,k}$ in \eqref{eq:relative-scale-by-scale} at least $3C/\lambda_{\rm ch}$,
where $C/\lambda_{\rm ch}$ is the coefficient in \eqref{eq:two-matrix-order}.
Iterating \eqref{eq:two-matrix-order} and applying \eqref{eq:metric-at-center} at $j$ and $k$ yields, for $0\le j<k$,
\[
 h_j A_j^{\mathsf T}A_j\le C L_{j,k}^{2/3}h_k A_k^{\mathsf T}A_k,\qquad
 \alpha_{S_j}/\alpha_{S_k}\le C L_{j,k}^{2/3} \quad\text{and}\quad \|A_jA_k^{-1}\|\le C L_{j,k}^{1/3}\tau^{(k-j)/2}.
\]
Thus $|A_j(y-x)|\le2n\|A_jA_k^{-1}\|$ for $y\in S_k$ by John's inclusion.
In \eqref{eq:telescope-decomposition}, integrate the third derivative bound
\eqref{eq:bmo-schauder} along $[T_jx,T_jy]$ for $1\le j<k$, using
\eqref{eq:comparison-interior-derivatives} for $j=0$. Apply \eqref{eq:sharp-original-comparison}
on $S_{k-1}$ with $a=\tau$ to the first average. Dividing by the lower bound
$c(n)\alpha_{S_k}$ from \eqref{eq:buffered-hessian-average} and using
\eqref{eq:successive-difference-transform}, we obtain
\begin{multline}\label{eq:relative-chain-scales}
 \frac{\mathcal E(D^2u;S_k)}{\fint_{S_k}\|D^2u\|\dx}
 \le C L_{0,k}\tau^{k/2}+C L_{k-1,k}\delta_{k-1}\\
 {}+C\sum_{j=1}^{k-1}L_{j,k}\tau^{(k-j)/2}(\delta_j+\delta_{j-1})
 \qquad\forall\,k\ge1.
\end{multline}
Since $L_{j+1,k}\le L_{j,k}$, shifting the index of $\delta_{j-1}$ in \eqref{eq:relative-chain-scales} proves \eqref{eq:relative-scale-by-scale} after enlarging its dimensional prefactor.

Set $a:=\sqrt\tau$ and $b:=ae^{C_*\varepsilon_k}$. By \eqref{eq:sharp-smallness}, $b\le3/4$, and hence
\[
 \sum_{j=0}^{k-1}L_{j,k}a^{k-1-j}\delta_j
 \le e^{2C_*\varepsilon_k}\varepsilon_k\sum_{j=0}^{k-1}b^j\le C\varepsilon_k .
\]
Moreover $L_{0,k}a^k\le e^{C_*\varepsilon_k}b^k$ and
\[
 b^k-a^k=(b-a)\sum_{j=0}^{k-1}b^j a^{k-1-j}\le4(b-a)\le C\varepsilon_k .
\]
Substitution in \eqref{eq:relative-scale-by-scale} proves
\begin{equation}\label{eq:rate-chain-maximum}
 \frac{\mathcal E(D^2u;S_k)}{\fint_{S_k}\|D^2u\|\dx}
 \le C(n)\bigl(\tau^{k/2}+\varepsilon_k\bigr)\qquad\forall\, k\ge1 .
\end{equation}

An arbitrary height can be made the last height of a geometric chain by varying its initial height within a factor of $1/\tau$.
For $0<h\le\tau h_0$ choose $k\ge1$ with $\tau^{k+1}h_0<h\le\tau^kh_0$.
The initial height $t=h/\tau^k$ satisfies $\tau h_0<t\le h_0$.
The section $S_u(x,t)$ satisfies \eqref{eq:centered-small}.
Applying \eqref{eq:rate-chain-maximum} there gives \eqref{eq:relative-hessian-rate}
since $\varepsilon_k\le\varepsilon$ on this chain and
$\sqrt{h/t}\le\tau^{-1/2}\sqrt{h/h_0}$.
For $\tau h_0<h\le h_0$ the triangle inequality bounds the ratio by
$2\le2\tau^{-1/2}\sqrt{h/h_0}$. Choose $C_{\mathrm{rel}}$ to cover both
height ranges and \eqref{eq:rate-chain-maximum}.
Under \eqref{eq:relative-parent-hypothesis}, \eqref{eq:relative-osc-equivalence} implies $\eta_f(R)\le n\varepsilon_*\le2^{-n}$ for every section $R\Subset S_0$. Thus \corref{cor:buffered-hessian-average} identifies this density with the weak Hessian throughout $S_0$. Every $S_u(y,t)\Subset S_0$ satisfies \eqref{eq:centered-small} with center $y$ and height $t$.
With $\tau_0=\sigma_g/32$, \eqref{eq:recenter} at $r=h_0/8$ yields
$\overline{S_u(y,\tau_0h_0)}\subset S_u(x,h_0/4)\Subset S_0$
for $y\in S_0^{1/8}$.

Assume \eqref{eq:relative-vmo-definition}. Fix nonempty open sets
$U\Subset U'\Subset\Omega$ and $0<\varepsilon\le\varepsilon_*$.
Choose $r>0$ with $\overline{B(x,r)}\subset U'$ for $x\in\overline U$.
Strict convexity and continuity give
\[
 \min_{x\in\overline U,\ |y-x|=r}\delta_u(x,y)>0.
\]
Choose $h_*>0$ below this minimum with
$\mathcal V_{f,U'}(h_*)\le\varepsilon^n$. By \eqref{eq:small-sections-inside},
$S_u(x,h_*)\Subset U'$ for all $x\in\overline U$.
By \eqref{eq:subsection-height} and \eqref{eq:relative-osc-equivalence},
\eqref{eq:relative-parent-hypothesis} holds on every $S_u(x,h_0)$
with $x\in\overline U$ and $0<h_0\le h_*$. These sections cover $U$,
so $u\in W^{2,1}_{\mathrm{loc}}(U)$.
For $x\in U$ use \eqref{eq:relative-hessian-rate} with initial height $h_*$.
For $0<s\le h_*$ this yields
\[
 \sup_{\substack{x\in U,\ 0<h\le s\\S=S_u(x,h)\Subset U}}
 \frac{\mathcal E(D^2u;S)}{\fint_S\|D^2u\|\dx}
 \le C_{\mathrm{rel}}\bigl(\sqrt{s/h_*}+\varepsilon\bigr).
\]
Take the upper limit as $s\downarrow0$.
Letting $\varepsilon\downarrow0$ proves \eqref{eq:relative-hessian-vmo}.
\end{proof}

\begin{prop}[Sharp height decay at constant density]\label{prop:height-sharp}
For every $n\ge2$, the uniformly convex solution
\begin{equation}\label{eq:constant-height-example}
 u(x)=\frac{x_1^2}{2(1+x_2)}+\frac{(1+x_2)^3}{6}
      +\frac12\sum_{j=3}^n x_j^2
 \qquad\forall\,x\in B(0,1/4)
\end{equation}
has $\det D^2u=1$, and there exist $c,h_1>0$ such that
\[
 \frac{\fint_S\|D^2u-(D^2u)_S\|\dx}{\fint_S\|D^2u\|\dx}\ge c\sqrt h
 \qquad\forall\,0<h\le h_1\quad\text{where }S=S_u(0,h).
\]
\end{prop}
\begin{proof}
Here $u_{11}=(1+x_2)^{-1}$, $u_{12}=-x_1(1+x_2)^{-2}$, and
$u_{22}=1+x_2+x_1^2(1+x_2)^{-3}$. The first $2\times2$ block has determinant
one and bounded trace. The other eigenvalues equal one, so $u$ is uniformly
convex, $\det D^2u=1$ and $D^2u(0)=I$. Fix $h_0>0$ with
$S_u(0,h_0)\Subset B(0,1/4)$ and put $S=S_u(0,h)$ for $0<h\le h_0$.
Uniform convexity bounds $h^{-1/2}S$ in a fixed ball. Taylor's formula at
$0$ yields $h^{-1}\delta_u(0,\sqrt h\,z)\to |z|^2/2$ uniformly on that ball.
Hence $\mathbf 1_{h^{-1/2}S}\to\mathbf 1_{B(0,\sqrt2)}$ almost everywhere.
Since $(u_{11}(\sqrt h\,z)-1)/\sqrt h\to-z_2$ uniformly there and $z_2$
has zero mean on $B(0,\sqrt2)$, dominated convergence yields
\begin{equation}\label{eq:constant-height-lower}
 \lim_{h\downarrow0}\frac1{\sqrt h}\fint_S|u_{11}-(u_{11})_S|\dx
 =\fint_{B(0,\sqrt2)}|z_2|\,dz>0
 \quad\text{and}\quad
 \lim_{h\downarrow0}\fint_S\|D^2u\|\dx=1 .
\end{equation}
As $\|D^2u-(D^2u)_S\|\ge |u_{11}-(u_{11})_S|$, \eqref{eq:constant-height-lower}
yields the lower bound in the statement. In particular, no function
$o(\sqrt{h/h_0})$ as $h\downarrow0$ can replace the first term of
\eqref{eq:relative-hessian-rate} for this solution.
\end{proof}

\begin{proof}[Proof of the equivalence in \thmref{thm:relative-hessian}]
To prove \textup{(i)}$\Rightarrow$\textup{(ii)}, take
$A=(\inf_{0<t\le\varepsilon_*}\Theta(t)/t)^{-1}$ in
\eqref{eq:relative-hessian-rate}, so that $\varepsilon\le A\Theta(\varepsilon)$
for every $0<\varepsilon\le\varepsilon_*$. Conversely, assume \textup{(ii)}.
For $0<\varepsilon\le\varepsilon_*$, let
$u_\varepsilon(x):=(|x|^2+\varepsilon\max\{x_1,0\}^2)/2$ for $x\in\rn$.
Its gradient is the identity on $\{x_1\le0\}$ and maps
$(x_1,x')$ to $((1+\varepsilon)x_1,x')$ on $\{x_1>0\}$. Thus
$f_\varepsilon=1+\varepsilon\mathbf 1_{\{x_1>0\}}$. On every section $R$,
\[
 |(f_\varepsilon/(f_\varepsilon)_R)^{1/n}-1|
 \le |f_\varepsilon/(f_\varepsilon)_R-1|\le\varepsilon .
\]
On $S=S_{u_\varepsilon}(0,h)$, $h>0$, changing variables by
$y_1=\sqrt{1+\varepsilon}\,x_1$ on $\{x_1>0\}$ yields
$q_\varepsilon:=|S\cap\{x_1>0\}|/|S|=(1+\sqrt{1+\varepsilon})^{-1}$.
The only varying Hessian entry is $(u_\varepsilon)_{11}$, so
\begin{equation}\label{eq:jump-relative-lower}
 \frac{\fint_S\|D^2u_\varepsilon-(D^2u_\varepsilon)_S\|\dx}
      {\fint_S\|D^2u_\varepsilon\|\dx}
 =\frac{2\varepsilon q_\varepsilon(1-q_\varepsilon)}
        {1+\varepsilon q_\varepsilon}
 =\frac{2\varepsilon}{(1+\sqrt{1+\varepsilon})^2}
 \ge\frac{\varepsilon}{3}\qquad\forall\,h>0.
\end{equation}
At $h_0=1$, \textup{(ii)} therefore implies
$\varepsilon/3\le C_{\mathrm{rel}}(\sqrt h+A\Theta(\varepsilon))$
for $0<h\le1$. Letting $h\downarrow0$ proves \textup{(i)}.
\end{proof}

\begin{proof}[Proof of \corref{cor:relative-powers}]
Write $\delta_j:=\delta_{S_j}$ for $S_j=S_u(x,\tau^jh_0)$.
The bound $\delta_j\le K\tau^{j\theta}$ controls every factor $L_{j,k}$ in
\eqref{eq:relative-scale-by-scale}, since $\sum_{j\ge0}\delta_j\le K/(1-\tau^\theta)$.
In particular, the sum in \eqref{eq:relative-scale-by-scale} satisfies
\[
 \sum_{j=0}^{k-1}L_{j,k}\tau^{(k-1-j)/2}\delta_j
 \le C(n,K,\theta)\tau^{k/2}\sum_{j=0}^{k-1}\tau^{j(\theta-1/2)} .
\]
The geometric sum is bounded by $C_\theta\tau^{k(\theta-1/2)}$ for
$\theta<1/2$, by $k$ at equality and by $C_\theta$ for $\theta>1/2$.
For arbitrary $0<h\le\tau h_0$, restart at $t$ with
$\tau h_0<t\le h_0$ and $h=\tau^kt$.
The power hypothesis still holds with $t$ in place of $h_0$, and $t/h_0>\tau$.
For $h>\tau h_0$ the ratio is at most two. This proves \eqref{eq:relative-powers}.

For $a=2\theta\in(0,1)$ take
\begin{equation}\label{eq:subcritical-example}
 u(x)=|x|^2/2+|x_1|^{2+a}\qquad\forall\,x\in B_1.
\end{equation}
Then $f(x)=1+(2+a)(1+a)|x_1|^a$ and
$u_{11}(te_1)-u_{11}(0)=(2+a)(1+a)t^a$ for $0<t<1$.

For $\theta=1/2$, define $P_3(x):=x_1^3-3x_1x_2^2$ and set
\begin{equation}\label{eq:critical-example}
 w(x):=P_3(x)\log|x|\quad\forall\,0<|x|<1 \quad\text{and}\quad w(0):=0 .
\end{equation}
Homogeneity gives $|D^j w(x)|\le C_n |x|^{3-j}(1+|\log |x||)$ for $0\le j\le3$.
Hence $w\in C^2(B_1)$ with $D^2w(0)=0$.
Choose $\varpi>0$ small enough that $u(x):=|x|^2/2+\varpi w(x)$ has
$\tfrac12 I\le D^2u\le2I$ on $B_1$. Since $\Delta P_3=0$ and
$\la x,\nabla P_3(x)\ra=3P_3(x)$,
\[
 \Delta w(x)=(n+4)P_3(x)/|x|^2\qquad\forall\,x\in B_1\setminus\{0\} .
\]
This homogeneous function of degree one has bounded gradient away from the origin
and extends continuously to zero there. In $\det(I+\varpi D^2w)$ the linear
term is $\varpi\Delta w$. For each $2\le m\le n$, the gradient of the term of
degree $m$ has norm bounded by
\[
 C_n\varpi^m\|D^2w(x)\|^{m-1}|D^3w(x)|
 \le C_{n,\varpi}|x|^{m-1}(1+|\log |x||)^m .
\]
The right-hand side is bounded. Integration on segments, splitting at zero
if necessary, shows $f\in C^{0,1}(B_1)$. Finally
\[
 u_{11}(te_1)-u_{11}(0)=\varpi(6t\log t+5t)\qquad\forall\,0<t<1.
\]
On the same ray $\Delta w(te_1)=(n+4)t$ and
$\|D^2w(te_1)\|^2=O(t^2(1+|\log t|)^2)=o(t)$. Hence
$f(te_1)=1+\varpi(n+4)t+o(t)$ as $t\downarrow0$.
In both examples $D^2u(0)=I$, and on a sufficiently small fixed ball
$\lambda I\le D^2u\le\Lambda I$. Sections in that ball have diameter at most
$C\sqrt h$. The density is $C^{0,2\theta}$ there, so the mean value theorem
for the $n$th root on $[\lambda^n,\Lambda^n]$ yields $\delta_S\le C h^\theta$.
Choose $h_0$ small enough that \eqref{eq:relative-parent-hypothesis} holds
on $S_u(0,h_0)$ and its subsections, using \eqref{eq:subsection-height}.
For $r=\sqrt h$, the indicators of $r^{-1}S_u(0,h)$ converge almost everywhere
to that of $B_{\sqrt2}$, as in \eqref{eq:constant-height-lower}.
For $\theta<1/2$, $r^{-2\theta}(u_{11}(rz)-1)=(2+2\theta)(1+2\theta)|z_1|^{2\theta}$.
For $\theta=1/2$, homogeneity gives, uniformly on bounded sets,
\[
 \frac{D^2w(rz)}{r\log r}=D^2P_3(z)+\frac{D^2 w(z)}{\log r}\longrightarrow D^2P_3(z).
\]
Both limiting fields have positive mean oscillation on $B_{\sqrt2}$,
and $\fint_{S_u(0,h)}\|D^2u\|\dx\to1$. Dominated convergence therefore
gives the matching lower bounds in the first two cases of \eqref{eq:relative-powers}.
For $\theta>1/2$, Proposition~\ref{prop:height-sharp} supplies the last lower bound.
\end{proof}

\section{Proof of the sharp integrability estimates}\label{sec:sharp-proof}
\begin{proof}[Proof of the sectional estimates in \thmref{thm:rh} and of \corref{cor:localized-sharp}]
With $\varepsilon_*$ from \eqref{eq:sharp-smallness}, $\nu$ from
\eqref{eq:intersection}, and $C_{\rm rel}$ from \eqref{eq:relative-hessian-rate}, set
\begin{equation}\label{eq:choice-cn}
 c_n:=\min\left\{\varepsilon_*,\frac{\nu\log(3/2)}{20C_{\rm rel}}\right\}.
\end{equation}
For every $p>1$, \eqref{eq:choice-cn} and \eqref{eq:sharp-smallness} imply
$\varepsilon_p=c_n/p\le\varepsilon_*$. Thus \eqref{eq:small-osc} implies the hypotheses of
\corref{cor:localized-sharp}. It suffices to prove the sectional estimate under those hypotheses.
Take the least integer $m\ge1$ such that $\tau^{m/2}\le\varepsilon_p$, and put
$h_b=\tau^m\tau_0 h_0$. For $x\in S_0^{1/8}$ and $0<h\le h_b$, set
$S_j=S_u(x,\tau^{j-m}h)$ for $0\le j\le m$. The initial section lies
compactly in $S_0$ by \eqref{eq:initial-size}. All its concentric sections satisfy \eqref{eq:centered-small} with $\varepsilon=\varepsilon_p$ by \eqref{eq:localized-sharp}. Moreover, \corref{cor:buffered-hessian-average} identifies the Hessian density with the weak Hessian on $S_0$.
Put $S:=S_m$ and $P:=(D^2u)_S$. Subtracting $\|P\|$ and using the triangle inequality bounds the scalar mean oscillation by $2\fint_S|\|D^2u\|-\|P\||\dx\le2\mathcal E(D^2u;S)$. Hence \eqref{eq:rate-chain-maximum} at $k=m$ implies
\begin{equation}\label{eq:sharp-gr-osc}
 \fint_S\left|\|D^2u(x)\|-\fint_S\|D^2u(y)\|\,dy\right|\dx\le2\mathcal E(D^2u;S)\le4C_{\mathrm{rel}}\varepsilon_p \fint_S\|D^2u(y)\|\,dy.
\end{equation}
Minimality of $m$ implies $m\le1+2\log(1/\varepsilon_p)/\log(1/\tau)$, so
$(m+1)\varepsilon_p\le C(n)$. In \eqref{eq:buffered-hessian-average},
the parents of $S_u(x,h_b)$ and $S_0^{1/8}$ have heights $h_b/\tau\le\tau_0h_0$
and $h_0$, respectively. The hypothesis $\eta_f\le2^{-n}$ holds on each parent and its inner section. By \eqref{eq:size-growth},
\eqref{eq:initial-size}, and \eqref{eq:size-comparison} with $L=8$,
\begin{equation}\label{eq:sharp-gr-start}
 \begin{aligned}
 \fint_{S_u(x,h_b)}\|D^2u(y)\|\,dy
 &\le C\alpha_{S_u(x,h_b)}\le C e^{C_1(m+1)\varepsilon_p}\alpha_{S_0}\\
 &\le K_{\rm lin}\fint_{S_0^{1/8}}\|D^2u(y)\|\,dy
 \qquad\forall x\in S_0^{1/8}.
 \end{aligned}
\end{equation}
Apply Lemma~\ref{lem:section-gr} with $w=\|D^2u\|$, $K_{\rm av}=K_{\rm lin}$, and $\omega_{\rm GR}=4C_{\mathrm{rel}}c_n/p$. Equation~\eqref{eq:sharp-gr-osc} verifies
\eqref{eq:gr-osc}, \eqref{eq:sharp-gr-start} verifies \eqref{eq:gr-start},
and $2\sigma_{\rm GR}p=5\omega_{\rm GR}p/\nu=20C_{\rm rel}c_n/\nu\le\log(3/2)$.
By \eqref{eq:gr-conclusion}, \eqref{eq:rh} holds with
$C_{\mathrm{RH}}(n)=\max\{7,K_{\rm lin}\}$.
This proves \corref{cor:localized-sharp}. For the remaining conclusions of
\thmref{thm:rh}, assume \eqref{eq:small-osc} throughout $S_0$.
For every $w\in S_0$ choose $r_w>0$ with $S_u(w,8r_w)\Subset S_0$.
Equation~\eqref{eq:small-osc} also holds on each section $S_u(w,8r_w)$.
A finite cover of each compact subset of $S_0$ by $S_u(w,r_w)$ and
\eqref{eq:rh} imply $D^2u\in L^p_{\mathrm{loc}}(S_0)$.
\corref{cor:buffered-hessian-average} identifies these derivatives
with the weak Hessian. For $E:=\{x\in S_0:f(x)=0\}$,
\[
 \fint_R\mathbf 1_E\dx\le\delta_R^n\le\varepsilon^n<1
 \qquad\forall R\Subset S_0\text{ sections},
\]
since $|(f/f_R)^{1/n}-1|=1$ on $E\cap R$. On each $S_u(w,8r_w)$,
\eqref{eq:relative-osc-equivalence} and $\varepsilon\le\varepsilon_*$
imply $\eta_f(R)\le n\varepsilon_*\le2^{-n}$ for
$R=S_u(w,8r_w)$ and all its subsections. By \eqref{eq:section-differentiation}
with $g=\mathbf 1_E$, we have $\mathbf 1_E\le\varepsilon^n<1$ almost everywhere
on $S_u(w,r_w)$. A countable subcover of $S_0$ therefore implies $|E|=0$.

\end{proof}

\begin{proof}[Proof of \corref{cor:directional-rh}]
The affine invariance of the sectional hypothesis lets us contract all directions perpendicular to a prescribed one.
Fix $e\in\sn$. Let $P_e:=e\otimes e$ be the orthogonal projection onto
$\re e$. For $0<t\le1$, put $A_t:=P_e+t(I-P_e)$ and
$u_t(y):=u(A_ty)$ for $y\in A_t^{-1}\Omega$.
The map $A_t$ is symmetric and invertible, so $u_t$ is strictly convex
and $C^1$. Since $\nabla u_t(y)=A_t\nabla u(A_ty)$,
\eqref{eq:aleksandrov} implies
\[
 \mu_{u_t}(F)=|\det A_t|\,\mu_u(A_tF)
 =\int_F|\det A_t|^2f(A_ty)\,dy
 \qquad\forall F\subset A_t^{-1}\Omega\text{ Borel}.
\]
Write $f_t(y):=|\det A_t|^2f(A_ty)$. For $x\in\Omega$ and $h>0$
with $R=S_u(x,h)\Subset\Omega$,
\begin{equation}\label{eq:directional-sections}
 S_{u_t}(A_t^{-1}x,h)=A_t^{-1}R
 \quad\text{and}\quad
 \operatorname{osc}_n(f_t;A_t^{-1}R)=\operatorname{osc}_n(f;R).
\end{equation}
Indeed, $\delta_{u_t}(A_t^{-1}x,y)=\delta_u(x,A_ty)$ for all $y\in A_t^{-1}\Omega$,
and $(f_t)_{A_t^{-1}R}=|\det A_t|^2 f_R$ by change of variables.
By \eqref{eq:directional-sections}, \eqref{eq:small-osc} holds on
$A_t^{-1}S_0$ with the same $\varepsilon$. Apply \eqref{eq:rh} to $u_t$
on $A_t^{-1}S_0^{1/8}$. Substituting $x=A_ty$ and
$D^2u_t(y)=A_tD^2u(A_ty)A_t$ yields, for every $0<t\le1$,
\[
 \left(\fint_{S_0^{1/8}}\|A_tD^2u(x)A_t\|^p\dx\right)^{1/p}
 \le C_{\mathrm{RH}}(n)\fint_{S_0^{1/8}}\|A_tD^2u(x)A_t\|\dx.
\]
Since $A_t\to P_e$ as $t\downarrow0$ and $D^2u(x)\ge0$ almost everywhere,
\[
 \lim_{t\downarrow0}\|A_tD^2u(x)A_t\|
 =\|P_eD^2u(x)P_e\|=\la D^2u(x)e,e\ra\qquad\text{for a.e. }x\in S_0^{1/8}.
\]
For $0<t\le1$, $\|A_t\|=1$, so $\|A_tD^2u(x)A_t\|\le\|D^2u(x)\|$
almost everywhere. By \eqref{eq:rh}, $\|D^2u\|\in L^p(S_0^{1/8})$.
Dominated convergence proves \eqref{eq:directional-rh}.
For $S=S_0^{1/8}$, positivity of $M=(D^2u)_S$ follows from strict convexity
and $u\in W^{2,1}_{\rm loc}(S_0)$ as in \eqref{eq:affine-mean}.
Apply the same change of variables with $M^{-1/2}$ in place of $A_t$.
The transformed mean matrix equals $I$, so its mean Hessian norm is at most $n$.
\end{proof}

\subsection{Vanishing relative oscillation}
\begin{proof}[Characterization in Proposition~\ref{prop:relative-converse}]
The matrix $D^2u$ is positive semidefinite almost everywhere and is locally integrable
by \eqref{eq:hessian-decomposition}. On each $S\Subset\Omega$, $f_S>0$ by the
Aleksandrov maximum principle stated after \eqref{eq:aleksandrov}. Since
$\det D^2u=f$ almost everywhere, $D^2u$ is positive definite on a subset of
$S$ of positive measure. Integrating each directional quadratic form yields $M_S>0$.

Assume \textup{(i)}. Fix nonempty open sets $U\Subset U'\Subset\Omega$, $Q>1$, and
$0<\varepsilon\le\min\{\varepsilon_*,c_n/Q\}$. As in the proof of
\eqref{eq:relative-hessian-vmo}, choose $h_*>0$ such that
$S_u(x,h_*)\Subset U'$ for every $x\in U$ and
$\mathcal V_{f,U'}(h_*)\le\varepsilon^n$. By \eqref{eq:subsection-height}
and \eqref{eq:relative-osc-equivalence}, the initial sections and all of their
subsections satisfy $\delta_R\le\varepsilon$. Thus \eqref{eq:affine-mean} gives
\[
 e_1(S)\le nC_{\rm rel}\bigl(\sqrt{h/h_*}+\varepsilon\bigr)
 \qquad\forall\,x\in U,\quad S=S_u(x,h),\quad 0<h\le h_* .
\]
Taking the upper limit as $h\downarrow0$ uniformly in $x$ and then letting
$\varepsilon\downarrow0$ proves $e_1(S)\to0$.

For $8h\le h_*$ use $S_u(x,8h)$ as the parent in \corref{cor:directional-rh}
with $p=Q$. Its inner section is $S$, and $\delta_R\le c_n/Q$ on the parent
and its subsections. The last conclusion of that corollary yields
$e_Q(S)\le 1+nC_{\rm RH}(n)$. For $1<q<Q$, choose $0<\vartheta<1$ with
$1/q=\vartheta+(1-\vartheta)/Q$. H\"older's inequality for $dx/|S|$ gives
$e_q(S)\le e_1(S)^\vartheta e_Q(S)^{1-\vartheta}$. Given $q$, take $Q>q$
to obtain \textup{(iii)}. Taking $q=n$ proves \textup{(ii)}.

To recover the density from \textup{(ii)}, write $\|v\|_{n,S}:=(\fint_S|v|^n\dx)^{1/n}$
and $d:=(\det B_S)^{1/n}$. The geometric mean of the eigenvalues of $B_S$
lies between the smallest and largest, so $|d-1|\le\|B_S-I\|$ almost everywhere.
Also $d^n=f/\det M_S$, and hence $(f/f_S)^{1/n}=d/\|d\|_{n,S}$.
The reverse triangle inequality gives $|\|d\|_{n,S}-1|\le e_n(S)$.
When $e_n(S)<1$, the triangle inequality therefore yields
\[
 \delta_S=\frac{\|d-\|d\|_{n,S}\|_{n,S}}{\|d\|_{n,S}}
 \le\frac{\|d-1\|_{n,S}+|\|d\|_{n,S}-1|}{1-e_n(S)} .
\]
This proves \eqref{eq:affine-vmo-converse}. Now $\eta_f(S)\le n\delta_S$
by \eqref{eq:relative-osc-equivalence}, so \textup{(ii)} implies \textup{(i)}.
\end{proof}

\begin{proof}[Proof of \corref{cor:relative-vmo}]
Fix $x_0\in U$ and $0<h_0\le\rho_p$ such that
$S_0:=S_u(x_0,h_0)\Subset U$.
For $S=S_0$ and every section $S\Subset S_0$, its height is at most
$\rho_p$ by \eqref{eq:subsection-height}. Hence
\eqref{eq:relative-osc-equivalence} gives
\[
 \operatorname{osc}_n(f;S)^n\le\eta_f(S)
 \le\mathcal V_{f,U}(\rho_p)\le\varepsilon_p^n.
\]
Thus \eqref{eq:small-osc} holds, and \thmref{thm:rh}
gives \eqref{eq:rh}.
Let $K\Subset U$ be compact. For each $x\in K$, choose $r_x>0$ with
$\overline{B(x,r_x)}\subset U$ and
$0<h_x<\min\{\rho_p,\min_{|y-x|=r_x}\delta_u(x,y)\}$.
Then $S_u(x,h_x)\Subset U$ by \eqref{eq:small-sections-inside}.
Choose $x_1,\ldots,x_N\in K$ such that
$K\subset\bigcup_{j=1}^N S_j^{1/8}$, where $S_j:=S_u(x_j,h_{x_j})$. By \eqref{eq:rh},
\[
 \int_K\|D^2u(x)\|^p\dx
 \le\sum_{j=1}^N\int_{S_j^{1/8}}\|D^2u(x)\|^p\dx<\infty.
\]
Under \eqref{eq:relative-vmo-definition}, for every $p>1$ and $U\Subset\Omega$
open, $\mathcal V_{f,U}(\rho_p)\le(c_n/p)^n$ for some $\rho_p>0$.
\end{proof}
\subsection{Proof of the Orlicz estimate}\label{subsec:orlicz-proof}

\begin{proof}[Proof of \thmref{thm:orlicz}]
Fix a nonempty compact $K\subset U$ and choose $r>0$ such that
$K+\overline B_{2r}\subset U$. Set $M:=1+\sup_U|\nabla u|$.
By strict convexity and compactness,
\[
 \min_{\substack{x\in K\\ |y-x|=r}}\delta_u(x,y)>0 .
\]
Since $\delta_u(x,y)\le2M|x-y|$ whenever $x\in K$ and $y\in B(x,r)$,
by \eqref{eq:small-sections-inside} we may choose $h_K\in(0,h_U]$ so that
\begin{equation}\label{eq:orlicz-inner-balls}
 B(x,h/(16M))\subset S^{1/8}\Subset S\Subset U\qquad\text{where }S=S_u(x,h),
 \quad\forall\,x\in K,\quad\forall\,0<h\le h_K .
\end{equation}
Decrease $h_K$ so that $\omega(h_K)<c_n/2$. For each section $S$ in \eqref{eq:orlicz-inner-balls}, every subsection has
height at most $h$ by \eqref{eq:subsection-height}. Thus
\eqref{eq:orlicz-height} bounds \eqref{eq:small-osc-def} by $\omega(h)$.
Taking $p=c_n/\omega(h)$ in \thmref{thm:rh} proves local $W^{2,1}$
regularity on the parent and yields \eqref{eq:rh} on $S^{1/8}$.
Since $K$ was arbitrary, $u\in W^{2,1}_{\rm loc}(U)$.

The exponent $p=c_n/\omega(h)$ increases as $h$ decreases. To use it in a distribution estimate, we also need the dependence of the first Hessian moment on $h$.
Choose $H\le h_K$ so that $n\omega(H)\le2^{-n}$. For $x\in K$, John's outer inclusion and
the ball in \eqref{eq:orlicz-inner-balls} bound $\alpha_{S_u(x,H)}$ uniformly
on $K$. For $h_j=\tau^j H$, monotonicity gives
\[
 \sum_{i=0}^j\omega(h_i)\le\omega(H)+|\log\tau|^{-1} I_H(h_j).
\]
Apply \eqref{eq:size-growth} from $H$ to $h_j$ and \eqref{eq:size-comparison}
from $h_j$ to $h$ for $h_{j+1}<h\le h_j$. With $S=S_u(x,h)$ the latter
inequality also yields $\alpha_{S^{1/8}}\le8n^2\alpha_S$. By
\eqref{eq:buffered-hessian-average} there exist $A_K\ge1$ and $D_n>0$ such that
\begin{equation}\label{eq:integrated-size}
 \alpha_S+C_{\mathrm{RH}}(n)\fint_{S_u(x,h/8)}\|D^2u(y)\|\,dy
 \le A_K\exp(D_n I_H(h))\qquad\forall\,x\in K,\quad\forall\,0<h\le H.
\end{equation}
If $I_H(0)<\infty$, cover $K$ by finitely many inner sections of height
$H/8$ with parents centered in $K$. On each parent \eqref{eq:orlicz-height}
and \eqref{eq:relative-osc-equivalence} verify the smallness hypothesis of
\lemref{lem:section-differentiation}. Apply \eqref{eq:section-differentiation}
to $\|D^2u\|$ and let $h\downarrow0$ in \eqref{eq:integrated-size}.

Cover $K$ by the inner eighths of finitely many parents of height $H$ centered in $K$, and take compact pieces of $K$ subordinate to this cover. For each piece and $0<h\le H$, cover the piece by contractions of $S_u(x,h/8)$, centered in that piece, with $\sigma$ from \eqref{eq:cover-engulf}. From a finite subcover retain disjoint contractions in decreasing height order. By \eqref{eq:cover-engulf} the full sections cover the piece. For each retained section $R$ we have $|R^\sigma|\ge\sigma^n|R|$ by convexity, so the sum of their volumes on each piece is at most $\sigma^{-n}|U|$. Applying \eqref{eq:rh} on each $R$ with parent $S_u(x,h)$, $p=c_n/\omega(h)$, and using \eqref{eq:integrated-size} and Chebyshev's inequality, we obtain
\begin{equation}\label{eq:height-tail}
 |K\cap\{\|D^2u\|>t\}|
 \le C_K\left(\frac{A_K\exp(D_n I_H(h))}{t}\right)^{c_n/\omega(h)}
 \qquad\forall t>0,\quad\forall\,0<h\le H .
\end{equation}

Take $\kappa_n=(D_n+n/c_n)^{-1}$. If $I_H(0)=\infty$ and $t\ge A_K$,
the positivity of $\omega$ determines $h_t$ uniquely. Since
$I_H(h_t)\ge\omega(h_t)\log(H/h_t)$, the power on the right of
\eqref{eq:height-tail} at $h=h_t$ is at most $(h_t/H)^n$.
This proves \eqref{eq:inverse-tail}. For
$|K|>0$ and $s>0$ sufficiently small, $C_Ks^n\le |K|s$. Taking $h_t=Hs$
in \eqref{eq:inverse-tail} gives
\[
 (\|D^2u\|)^*_K(s)\le A_K\exp(I_H(Hs)/\kappa_n)
 \quad\text{and}\quad
 I_H(Hs)=\int_s^1\omega(H\rho)\,\frac{d\rho}{\rho}\le I_1(s),
\]
where the inequality uses $H\le1$ and the monotonicity of $\omega$.
Divide the logarithmic bound by $I_1(s)$ and let $s\downarrow0$ to obtain
\eqref{eq:rearrangement-upper}. Proposition~\ref{prop:separable-orlicz}
proves \eqref{eq:rearrangement-lower} and the converse in the Dini criterion.
\end{proof}

\begin{proof}[Proof of \corref{cor:orlicz-regimes}]
Take $H$ small enough that the logarithmic bound holds on $(0,H]$, and apply
\thmref{thm:orlicz} with $\omega(h)=L[\log(e/h)]^{-\gamma}$ there. Write
$X_h=\log(e/h)$. Direct integration yields
\[
 I_H(h)=
 \begin{cases}
 L(X_h^{1-\gamma}-X_H^{1-\gamma})/(1-\gamma),&\gamma\ne1,\\
 L\log(X_h/X_H),&\gamma=1 .
 \end{cases}
\]
For $0<\gamma<1$, \eqref{eq:inverse-tail} is at most
$C_K\exp[-c_K(\log t)^{1/(1-\gamma)}]$ for large $t$. For $\gamma=1$,
$X_{h_t}=X_H(t/A_K)^{\kappa_n/L}$ and \eqref{eq:inverse-tail} is at most
$C_K'\exp[-c_Kt^{\kappa_n/L}]$. Integration against the derivatives of
the functions in \eqref{eq:orlicz-log-subcritical} and \eqref{eq:orlicz-log-critical}, with $b>0$ sufficiently small,
proves the two integrability assertions. For $\gamma>1$, $I_H(0)<\infty$.
The examples in Proposition~\ref{prop:separable-orlicz} below prove the
assertions about larger exponents.
\end{proof}

\begin{prop}[A separable example for a prescribed section modulus]\label{prop:separable-orlicz}
Let $\omega$ satisfy the hypotheses of the equivalence in \thmref{thm:orlicz}
and $\int_0^1\omega(h)\,dh/h=\infty$. There exist $0<r_0<1/2$ and a strictly
convex $C^1$ Aleksandrov solution in $(-r_0,r_0)^n$ satisfying
$\delta_{S_u(x,h)}\le\omega(h)$ on every compactly contained section of
sufficiently small height. For $K=[-r_0/2,r_0/2]^n$ and all sufficiently
large $t$, its distribution satisfies
\begin{equation}\label{eq:separable-inverse-tail}
 |K\cap\{\|D^2u\|>t\}|=2r_0^{n-1}r
 \qquad\text{where}\qquad
 I_{r_0^2}(r^2)=2\log(t)/\eta_n ,
\end{equation}
with $\eta_n>0$ depending only on $n$.
\end{prop}
\begin{proof}
Write $\psi(r)=\omega(r^2)$, choose $r_0$ so that $\psi(r_0)\le1/2$
and $\psi(r)/r$ is nonincreasing on $(0,r_0]$, and take $0<\eta_n\le1$.
Put
\[
 a(r)=\exp\!\left(\eta_n\int_r^{r_0}\psi(s)\,\frac{ds}{s}\right)
 \quad\text{and}\quad
 u(x)=\int_0^{|x_1|}(|x_1|-s)a(s)\,ds+\frac{|x'|^2}{2}.
\]
Since $1\le a(r)\le(r_0/r)^{1/2}$, the first derivative in $x_1$ is
absolutely continuous and strictly increasing. Changing variables in that
coordinate in the gradient map yields $d\mu_u=a(|x_1|)\,dx$.
In particular $\|D^2u\|=a(|x_1|)$ almost everywhere. The function
$u-|x|^2/2$ is convex, so every section of height $h$ lies in the ball
of radius $\sqrt{2h}$ about its center.

Let $J$ be the projection of such a section $S$ onto the first coordinate,
let $\ell=|J|$, and put $R=\sup_{s\in J}|s|$.
Since the density depends only on $x_1$, a bound on the transverse slices reduces its oscillation on $S$ to an integral over $J$.
For any slice of $S$ perpendicular to the first coordinate, the cones from that
slice to points approaching the two ends of $J$ have total volume approaching
$\ell/n$ times its area. Hence, for every nonnegative measurable $F$,
\begin{equation}\label{eq:orlicz-slices}
 \fint_S F(x_1)\dx\le\frac n\ell\int_J F(s)\,ds .
\end{equation}
Take $h$ so small that $2\sqrt{2h}\le r_0$ and recall
$\ell\le2\sqrt{2h}$. If $\operatorname{dist}(0,J)\ge\ell$, then
$\log(a(|s|)/a(R))\le\eta_n(R-|s|)\psi(\ell)/\ell\le\eta_n\psi(\ell)$
for $s\in J$ by the monotonicity of $\psi(r)/r$.
Otherwise $\ell/2\le R\le2\ell$ and, with $m=\eta_n\psi(R)\le1/2$,
$1\le a(|s|)/a(R)\le(R/|s|)^m$. For $0<y\le1$,
$y^{-m/n}-1\le(m/n)|\log y|y^{-m/n}$. Therefore \eqref{eq:orlicz-slices}
and $\int_0^1|\log y|^n y^{-m}\,dy=n!/(1-m)^{n+1}$ yield
\[
 \left(\fint_S\left|(a(|x_1|)/a(R))^{1/n}-1\right|^n\dx\right)^{1/n}
 \le C(n)\eta_n\omega(h).
\]
Indeed, in the first case $\psi(\ell)\le\max\{1,\ell/\sqrt h\}\omega(h)$.
In the second case the same bound holds with $R$ in place of $\ell$ and
$R/\ell\le2$. With $v=(a(|x_1|)/a(R))^{1/n}$ and
$N=(\fint_S v^n\dx)^{1/n}\ge1$, the reverse triangle inequality gives
$|N-1|\le(\fint_S|v-1|^n\dx)^{1/n}$. Thus
$\delta_S=(\fint_S|v/N-1|^n\dx)^{1/n}\le2C(n)\eta_n\omega(h)$.
Choose $\eta_n$ so that $2C(n)\eta_n\le1$.

The identity $\log a(r)=\eta_n I_{r_0^2}(r^2)/2$ and strict monotonicity
of $a$ yield \eqref{eq:separable-inverse-tail}. In particular the Hessian
is unbounded on every neighborhood of the origin.
Take $U=(-3r_0/4,3r_0/4)^n$. Since $|K|=r_0^n$, the choice $r=r_0s/2$
in \eqref{eq:separable-inverse-tail} gives
\[
 \log((\|D^2u\|)^*_K(s))=\frac{\eta_n}{2} I_{r_0^2}(r_0^2s^2/4)
 \ge\frac{\eta_n}{2}\bigl(I_1(s)-I_1(r_0^2)\bigr)
\]
for all sufficiently small $s>0$. This proves \eqref{eq:rearrangement-lower}.
For $\omega(h)=L[\log(e/h)]^{-\gamma}$, the function $\psi(r)/r$
is nonincreasing at all sufficiently small $r$. Substitution in
\eqref{eq:separable-inverse-tail} yields, as $t\to\infty$,
\[
 -\log|K\cap\{\|D^2u\|>t\}|\asymp
 \begin{cases}
  (\log t)^{1/(1-\gamma)},&0<\gamma<1,\\
  t^{2/(\eta_n L)},&\gamma=1 .
 \end{cases}
\]
For every larger exponent and every $b>0$, the corresponding exponential
weight in \eqref{eq:orlicz-log-subcritical} or \eqref{eq:orlicz-log-critical}, evaluated at $t$, times
$|K\cap\{\|D^2u\|>t\}|$ tends to infinity. This proves the sharpness
assertions in \corref{cor:orlicz-regimes}.
\end{proof}

\begin{prop}\label{prop:irregular-modulus}
There exists a continuous nondecreasing $\omega:[0,1]\to[0,\infty)$ with $\omega(0)=0$, $\omega(h)>0$ for $h>0$
and $\int_0^1\omega(h)\,dh/h=\infty$ for which \eqref{eq:orlicz-height}
forces $f$ to be constant almost everywhere on each connected component of $U$.
\end{prop}
\begin{proof}
Take $0<h_1<1/2$ and choose $2h_{j+1}<h_j$ by
$h_j^{n+2}\log(h_j/(2h_{j+1}))=1$. Put $\omega=h_j^{n+2}$ on
$[2h_{j+1},h_j]$, interpolate linearly on $[h_{j+1},2h_{j+1}]$,
and extend constantly to $[h_1,1]$. Each constant interval contributes
one to the integral. Fix a compact $K\subset U$. For $x\in K$ and all
large $j$, \eqref{eq:orlicz-inner-balls} implies
$B(x,c_Kh_j)\subset S_u(x,h_j)\Subset U$ with $c_K>0$ independent of $j$.
Writing $S=S_u(x,h_j)$, \eqref{eq:relative-osc-equivalence} yields
$\int_S|f-f_S|\dx\le n h_j^{n+2}\int_U f\dx$.
At these particular heights the oscillation bound compensates for a derivative of the mollifier. Subtracting $f_S$ under the convolution makes that cancellation explicit.
For a smooth mollifier $\rho$ supported in $B_1$, use
$\int\nabla\rho_{c_Kh_j}=0$ to obtain
\[
 \sup_{x\in K}|\nabla(f*\rho_{c_Kh_j})(x)|
 \le C_K h_j^{-n-1} n h_j^{n+2}\int_U f\dx\longrightarrow0 .
\]
Local $L^1$ convergence of the mollifications gives $\nabla f=0$
in distributions on $U$. On each component the constant is positive
by \eqref{eq:aleksandrov} and strict convexity. Interior constant-density
regularity on sections then yields local boundedness of the Hessian by
\lemref{lem:constant-density-regularity}.
\end{proof}

\begin{proof}[Proof of the estimates in \remref{rem:orlicz-huang}]
For $d>0$ and $0<\kappa<\kappa'<1$, put $h=t^{-d}$ in \eqref{eq:height-tail}.
Since $\omega(h)\to0$, $I_H(h)=o(\log(1/h))$ as $h\downarrow0$.
Hence $A_K\exp(D_n I_H(t^{-d}))/t\le t^{-\kappa'}$ for large $t$. Then
\[
 |K\cap\{\|D^2u\|>t\}|\le C_K t^{-\kappa' c_n/\omega(t^{-d})}\le C_K t^{-\kappa c_n/\omega(t^{-d})}.
\]
This proves \eqref{eq:orlicz-general-tail} and, at $d=1/2$, $\kappa=1/4$,
\eqref{eq:orlicz-distribution}.
The integrand in \eqref{eq:orlicz-young} is nondecreasing for $s\ge1$
and equals one at $s=1$, so $\Phi_\omega$ is increasing and convex.
Enlarge $T_K$ so that $3c_n/(16\omega(t^{-1/2}))\ge2$ for
$t\ge T_K$. Integration of \eqref{eq:orlicz-distribution} against
$\Phi_\omega'(t)$ gives
\[
 \int_K\Phi_\omega(\lVert D^2u\rVert)\dx
 \le |K|\Phi_\omega(T_K)+C_K\int_{T_K}^\infty t^{-2}\,dt
 =|K|\Phi_\omega(T_K)+C_K/T_K.
\]

Suppose \eqref{eq:orlicz-growth} holds and fix $a>0$. Choose $t_a\ge2$ so
that $a\log t\,\log(1/\psi(1/t))\le\log\Phi_\omega(t)$ for all $t\ge t_a$.
Then $\Psi_a(t)\le\Phi_\omega(t)$ for $t\ge t_a$. For $2\le t\le t_a$,
$\Psi_a(t)\le\Psi_a(t_a)$ and $\Phi_\omega(t)\ge t\ge2$ by
\eqref{eq:orlicz-young}. Hence $\sup_{t\ge2}\Psi_a(t)/\Phi_\omega(t)<\infty$.
Substitution of $t=\lVert D^2u\rVert$ on $K\cap\{\lVert D^2u\rVert\ge2\}$
and \eqref{eq:orlicz-modular} prove \eqref{eq:orlicz-huang} with this
supremum as $C_a$.

Conversely, suppose \eqref{eq:orlicz-huang} holds with $C_a$ for every
solution in the statement. For each $t\ge2$, take
$u_t(x):=t|x|^2/2$ on $\rn$, $U=B_1$, and $K=\overline B_{1/2}$.
Then $\det D^2u_t=t^n$, $\operatorname{osc}_n(t^n;S)=0$ on every section,
and $\lVert D^2u_t\rVert=t$. Dividing \eqref{eq:orlicz-huang} by $|K|$
yields $\Psi_a(t)\le C_a\Phi_\omega(t)$ for every $t\ge2$.
This proves the formula for the least constant. Since $\Phi_\omega(t)\ge t$,
\[
 0\le\limsup_{t\to\infty}
 \frac{\log t\,\log(1/\psi(1/t))}{\log\Phi_\omega(t)}
 \le\frac1a\qquad\forall a>0 .
\]
Letting $a\to\infty$ proves \eqref{eq:orlicz-growth}.
\end{proof}

\section{Sharpness of the integrability threshold}\label{sec:limitations}
\begin{prop}[A coordinate power]\label{prop:coordinate-power}
Fix $n\ge2$ and $0<\varsigma<1$ and set $\Omega:=(-1,1)^n$.
For every $x=(x_1,x')\in\Omega$, where $x'=(x_2,\ldots,x_n)$, define
\[
 u(x):=\frac{|x_1|^{2-\varsigma}}{(1-\varsigma)(2-\varsigma)}
             +\frac12|x'|^2 .
\]
Then $u\in C^1(\Omega)\cap W^{2,1}_{\mathrm{loc}}(\Omega)$ is strictly
convex and an Aleksandrov solution of $\det D^2u=|x_1|^{-\varsigma}$ in $\Omega$.
For every $p>1$,
\[
 u\in W^{2,p}_{\mathrm{loc}}(\Omega)\quad\Longleftrightarrow\quad \varsigma p<1.
\]
For $f_b(x)=|x_1|^b$ there exist dimensional constants $K_n\ge1$ and
$0<a_n<1/4$ with $K_na_n\le\varepsilon_*$ such that
\begin{equation}\label{eq:coordinate-osc}
 \operatorname{osc}_n(f_b;R)\le K_n|b|
 \quad\forall\,R\subset\rn\text{ bounded, nonempty, open and convex},
 \quad |b|\le a_n .
\end{equation}
\end{prop}
\begin{proof}
For every $t\in(-1,1)$, set
$\psi(t):=|t|^{2-\varsigma}/((1-\varsigma)(2-\varsigma))$. Then
\[
 \psi'(t)=\frac{\operatorname{sgn}(t)|t|^{1-\varsigma}}{1-\varsigma}
 =\int_0^t|s|^{-\varsigma}\,ds\quad\forall t\in(-1,1),
\]
and
\[
 \psi''(t)=|t|^{-\varsigma}\quad\text{for a.e. }t\in(-1,1).
\]
The function $\psi'$ is continuous and strictly increasing, and
\[
 \int_{-r}^r|t|^{-\varsigma}\,dt=\frac{2r^{1-\varsigma}}{1-\varsigma}<\infty
 \quad\forall r\in(0,1).
\]
Thus $u$ is strictly convex and belongs to
$C^1(\Omega)\cap W^{2,1}_{\mathrm{loc}}(\Omega)$.
For every Borel set $E\subset\Omega$ and $x'\in(-1,1)^{n-1}$,
define $E_{x'}:=\{t\in(-1,1):(t,x')\in E\}$.
Since $\nabla u(x)=(\psi'(x_1),x')$, the one-dimensional change
of variables for the absolutely continuous increasing map $\psi'$
and Fubini's theorem give
\[
 |\nabla u(E)|
 =\int_{(-1,1)^{n-1}}\int_{E_{x'}}\psi''(t)\,dt\,dx'
 =\int_E|x_1|^{-\varsigma}\dx.
\]
Since $D^2u=\operatorname{diag}(|x_1|^{-\varsigma},1,\ldots,1)$ almost
everywhere in $\Omega$, for $0<r<1$ and $p>1$,
\[
 \int_{(-r,r)^n}\|D^2u\|^p\dx
 =2(2r)^{n-1}\int_0^r t^{-\varsigma p}\,dt<\infty
 \quad\Longleftrightarrow\quad \varsigma p<1 .
\]
Every compact subset of $\Omega$ lies in one of these cubes.

To prove \eqref{eq:coordinate-osc}, put $M=\sup_R|x_1|$ and
$Z=|x_1|/M$. The Remez inequality for the polynomial $x_1$, applied on
$R$ to $\{Z<t\}$, gives $|\{Z<t\}\cap R|\le4nt|R|$ for $0<t<1$
\cite[Theorem~2 and Remark~2]{BrudnyiGanzburg}. Thus, for $X=-\log Z$,
\[
 \fint_R e^{X/2}\dx\le 1+2n\int_0^\infty e^{-s/2}\,ds=1+4n.
\]
For $|b|\le1/4$, the inequalities $|e^t-1|\le |t|e^{|t|}$ and
$X^ne^{X/4}\le C(n)e^{X/2}$ imply
\[
 \left(\fint_R|Z^{b/n}-1|^n\dx\right)^{1/n}\le C(n)|b|.
\]
The reverse triangle inequality bounds $|(\fint_R Z^b)^{1/n}-1|$
by the same quantity. Choose $a_n$ so that $(\fint_R Z^b)^{1/n}\ge1/2$
for $|b|\le a_n$. Dividing $Z^{b/n}$ by $(\fint_R Z^b)^{1/n}$ and
applying the triangle inequality proves \eqref{eq:coordinate-osc}.
Decrease $a_n$ so that $K_na_n\le\varepsilon_*$.
\end{proof}
\begin{proof}[Counterexample in Proposition~\ref{prop:relative-converse}]
Choose $0<\gamma\le a_n$ from \eqref{eq:coordinate-osc}, with $K_na_n\le\varepsilon_*$. On $\rn$ set
\[
 u(x)=\frac{|x_1|^{2+\gamma}}{(1+\gamma)(2+\gamma)}+\frac{|x'|^2}{2} \quad\text{where}\quad x=(x_1,x').
\]
Then $D^2u=\operatorname{diag}(|x_1|^\gamma,I_{n-1})$ is continuous and
$\|D^2u\|\ge1$, so \eqref{eq:height-controls-diameter} implies
\eqref{eq:relative-hessian-vmo}. By \eqref{eq:coordinate-osc} with $b=\gamma$,
$\delta_R\le\varepsilon_*$ on every bounded open convex $R\subset\rn$.
The map
$(y_1,y')\mapsto(h^{1/(2+\gamma)}y_1,h^{1/2}y')$ sends $S_u(0,1)$ onto
$S_u(0,h)$ and multiplies $f$ by $h^{\gamma/(2+\gamma)}$. Hence
\[
 \eta_f(S_u(0,h))=\eta_f(S_u(0,1))>0\qquad\forall h>0.
\]
\end{proof}

\begin{coro}[Optimal order of the oscillation threshold]\label{cor:necessary-thresholds}
Fix $n\ge2$. For $0<a\le b$, put $m_t:=(1-t)a+tb$ for $0\le t\le1$ and define
\[
 \begin{aligned}
 D_n(a,b)&:=\max_{0\le t\le1}\left((1-t)\big|(a/m_t)^{1/n}-1\big|^n+
 t\big|(b/m_t)^{1/n}-1\big|^n\right)^{1/n},\\
 A_n&:=\max_{0\le t\le1}\big(t(1-t)^n+(1-t)t^n\big)^{1/n}.
 \end{aligned}
\]
For $p>1$ put $\lambda_p:=(p-1)/(p+1)$. In each nonempty open convex $\Omega\subset\rn$,
consider all strictly convex Aleksandrov solutions $u\in C^1(\Omega)$ of
$\det D^2u=f$ with nonnegative $f\in L^1_{\rm loc}(\Omega)$, and all
$x_0\in\Omega$, $h_0>0$ with $S_0=S_u(x_0,h_0)\Subset\Omega$.
Let $\varepsilon_p^{\rm opt}$ be the supremum of the thresholds $\varepsilon$
for which $\delta_R\le\varepsilon$ on $R=S_0$ and every section $R\Subset S_0$
implies $u\in W^{2,p}_{\rm loc}(S_0)$ and \eqref{eq:rh}
on $S_0^{1/8}$ for all such solutions and sections,
with $C_{\mathrm{RH}}(n)$ in \eqref{eq:rh} replaced by a constant depending only on $n,p$. Then
\[
 \frac{c_n}{p}\le\varepsilon_p^{\rm opt}\le D_n(\lambda_p,\lambda_p^{-1}),
 \qquad \limsup_{p\to\infty}p\,\varepsilon_p^{\rm opt}\le\frac{4A_n}{n}.
\]
In particular $C_{\rm up}(n):=\sup_{p>1}pD_n(\lambda_p,\lambda_p^{-1})<\infty$.
For $n=2$ the finite-$p$ upper bound is $(\sqrt{p+1}-\sqrt{p-1})/\sqrt p$.
\end{coro}
\begin{proof}[Proof of \corref{cor:necessary-thresholds} and the equivalence in \thmref{thm:rh}]
The lower bound for $\varepsilon_p^{\rm opt}$ follows from \eqref{eq:small-osc}
and \eqref{eq:rh} in \thmref{thm:rh}.
In \cite[Theorem~1.2]{LYYZ}, Lu, Yan, Yu and Zhou constructed, for
each $0<\lambda<1$, a strictly convex $v\in C^1(\mathbb R^2)$ with
$\lambda\le d\mu_v/dx\le\lambda^{-1}$, $\mu_v\ll dx$,
$v(x)=|x|^2/2$ off $Q:=(0,1)^2$ and
$D^2v\notin L^{(1+\lambda)/(1-\lambda)}(Q)$.
Take $\lambda=\lambda_p$, so $(1+\lambda_p)/(1-\lambda_p)=p$.
For $n=2$ take $u:=v$ and $K:=\overline Q$. For $n>2$ put
$u(x,z):=v(x)+|z|^2/2$ and $K:=\overline Q\times\overline B_1^{n-2}$.
Then $\nabla u(x,z)=(\nabla v(x),z)$, so $d\mu_u=d\mu_v\,dz$ and
$\int_K\|D^2u\|^p\ge |B_1^{n-2}|\int_Q\|D^2v\|^p=\infty$ by Fubini's theorem.
In either case $u-|\cdot|^2/2$ is bounded. Hence
$K\subset S_0:=S_u(0,h_0)\Subset\rn$ for $h_0>\max_K\delta_u(0,\cdot)$.

Let $R$ be a section with $0<a\le f\le b$ almost everywhere and $a<b$.
Set $m:=f_R$ and $t:=(m-a)/(b-a)$. Then $m=m_t$. Define $\Phi_m(v):=|(v/m)^{1/n}-1|^n$ for $v>0$.
Then $\Phi_m'(v)=m^{-1}\operatorname{sgn}(w)|w|^{n-1}$ with $w:=1-(m/v)^{1/n}$.
Both $w$ and $\Phi_m'$ are increasing in $v$. Averaging the chord bound for
$\Phi_m$ on $[a,b]$ yields
\begin{equation}\label{eq:threshold-chord}
 \delta_R^n\le (1-t)\Phi_{m_t}(a)+t\Phi_{m_t}(b)\le D_n(a,b)^n .
\end{equation}
For $a=\lambda_p$ and $b=\lambda_p^{-1}$, \eqref{eq:threshold-chord}
holds on $S_0$ and every subsection. Since $u\notin W^{2,p}_{\rm loc}(S_0)$,
$\varepsilon_p^{\rm opt}\le D_n(\lambda_p,\lambda_p^{-1})$.

For $a\le v,m\le b$ the mean value theorem yields
$|(v/m)^{1/n}-1|\le |v-m|/(na)$. Taking $v=a,b$ and $m=m_t$ gives
\[
 (1-t)\Phi_{m_t}(a)+t\Phi_{m_t}(b)\le
 \left(\frac{b-a}{na}\right)^n\big((1-t)t^n+t(1-t)^n\big).
\]
Maximizing over $t$ with $a=\lambda_p$ and $b=\lambda_p^{-1}$, we obtain
\[
 pD_n(\lambda_p,\lambda_p^{-1})\le
 \frac{4p^2 A_n}{n(p-1)^2}\longrightarrow\frac{4A_n}{n}
 \qquad\text{as }p\to\infty .
\]
Also $D_n(a,b)\le2$ by the $L^n$ triangle inequality for the weights $1-t,t$,
since $((1-t)a+tb)/m_t=1$. Thus $C_{\rm up}(n)<\infty$.

For $n=2$, $a=\lambda_p$ and $b=a^{-1}$, use
$(1-t)\sqrt a+t\sqrt b=(m_t+1)/(\sqrt a+\sqrt b)$ in \eqref{eq:threshold-chord}.
Then
\[
 (1-t)\Phi_{m_t}(a)+t\Phi_{m_t}(b)
 =2-\frac{2(m_t+1)}{\sqrt{m_t}(\sqrt a+1/\sqrt a)}
 \le\frac{2(1-\sqrt a)^2}{1+a}.
\]
Equality holds at $t=a/(1+a)$ since $m_t=1$. Taking square roots yields
$D_2(\lambda_p,\lambda_p^{-1})=(\sqrt{p+1}-\sqrt{p-1})/\sqrt p$.

The coordinate-power example also proves the order $p^{-1}$ directly. For every $p>1$, take $\varsigma=1/p$ in Proposition~\ref{prop:coordinate-power}.
If $p\ge 1/a_n$, \eqref{eq:coordinate-osc} with $b=-1/p$ yields
$\delta_R\le K_n/p$. For $1<p<1/a_n$, the $L^n$ triangle inequality gives
$\delta_R\le(\fint_R f/f_R\,\dx)^{1/n}+1=2\le 2/(a_n p)$.
Since $u_{11}=|x_1|^{-1/p}$ almost everywhere and $\int_0^r t^{-1}\,dt=\infty$
for every $0<r<1$, $u\notin W^{2,p}_{\rm loc}(S_0)$ on every section
$S_0\Subset(-1,1)^n$ centered at $0$. Thus the coordinate-power family alone yields $\varepsilon_p^{\rm opt}\le\max\{K_n,2/a_n\}/p$.

For \textup{(i)}$\Rightarrow$\textup{(ii)} in \thmref{thm:rh}, suppose
$0<M_d<\infty$. With $a=c_n/M_d$ one has $a\,d(p)\le c_n/p$ for all
$p>1$, so $\varepsilon\le a\,d(p)$ implies \eqref{eq:small-osc}.
If $M_d=0$, then $d(p)=0$ for every $p>1$ and the same implication
holds for every $a>0$. Conversely,
if $a\,d(p)\ge D_n(\lambda_p,\lambda_p^{-1})$ for some $p>1$,
\eqref{eq:threshold-chord} makes the solution constructed from
\cite[Theorem~1.2]{LYYZ} admissible in \textup{(ii)}, although
$\int_K\|D^2u\|^p=\infty$ for $K\subset S_0$ compact.
Thus $a\,d(p)<D_n(\lambda_p,\lambda_p^{-1})$ for every $p>1$.
Multiplying by $p$ and taking the supremum yields $aM_d\le C_{\rm up}(n)$.
\end{proof}
Let $\nu_n$ be the probability measure on $(-1,1)$ with density proportional to
$(1-s^2)^{(n-1)/2}$. For $c\ge0$ put $L_c(s):=\log|c+s|$ for $s\ne-c$ and define
\[
 \mathcal K_n:=\frac1n\sup_{c\ge0}\left\|L_c-\int L_c\,d\nu_n\right\|_{L^n(\nu_n)} .
\]
\begin{prop}[Upper bound from coordinate powers]\label{prop:coord-constant}
For the threshold of \corref{cor:necessary-thresholds},
\begin{equation}\label{upper}
 \limsup_{p\to\infty}p\varepsilon_p^{\rm opt}\le\min\{\mathcal K_n,4A_n/n\}.
\end{equation}
\end{prop}
\begin{proof}
Use the extension to $\rn$ of the coordinate power of Proposition~\ref{prop:coordinate-power}, with $\zeta=1/p$. Write $\phi_\zeta(t):=|t|^{2-\zeta}/[(1-\zeta)(2-\zeta)]$. For a section centered at $x_0$ of height $h$, put $c:=|x_{0,1}|/(2h)^{1/(2-\zeta)}$, scale $x_1$ by $(2h)^{1/(2-\zeta)}$ and translate and scale the transverse coordinates by $\sqrt{2h}$. Up to reflection the resulting domain is
\[
 E_{\zeta,c}:=\{(t,z):2[\phi_\zeta(t)-\phi_\zeta(c)-\phi'_\zeta(c)(t-c)]+|z|^2<1\},
 \quad c\ge0 .
\]
The density becomes a constant times $|t|^{-\zeta}$. For bounded $c$, these domains lie in a common ball for $0<\zeta\le1/4$ by uniform superlinear growth. If $\zeta\downarrow0$ and $c\to c_0$, their characteristic functions converge almost everywhere to that of $B_1((c_0,0))$ by local $C^1$ convergence. By slicing this ball, $t-c_0$ has law $\nu_n$ under normalized volume. Put $m:=\fint_{E_{\zeta,c}}|t|^{-\zeta}$. On the common ball the difference quotients of $|t|^{-\zeta}$ in $L^1$ and of $|t|^{-\zeta/n}$ in $L^n$ are dominated respectively by
$C(1+|\log|t||)(1+|t|^{-1/4})$ and $C(1+|\log|t||)(1+|t|^{-1/(4n)})$.
Thus $(m-1)/\zeta\to-\int L_{c_0}\,d\nu_n$. Subtract $m^{1/n}$ from $|t|^{-\zeta/n}$ and divide by $\zeta m^{1/n}$. Dominated convergence gives the limit
\[
 \lim_{\zeta\downarrow0,\,c\to c_0}\frac{\delta_{E_{\zeta,c}}}{\zeta}
 =\frac1n\left\|L_{c_0}-\int L_{c_0}\,d\nu_n\right\|_{L^n(\nu_n)} .
\]

If $c\to\infty$, the tangent deficit at $c/2$ and $3c/2$ is at least $C c^{2-\zeta}$ by $\phi_\zeta''(t)=|t|^{-\zeta}$. Hence $c/2<t<3c/2$ and $|t-c|\le C c^{\zeta/2}$ throughout the domain. Hence $|\log(t^{-\zeta}/m)|\le C\zeta c^{-1+\zeta/2}$ and $\delta_{E_{\zeta,c}}/\zeta\le Cc^{-7/8}$ for $0<\zeta\le1/4$. This proves convergence of the supremum by taking near maximizers and testing each fixed $c$. For $\zeta=1/p$, $u_{11}=|x_1|^{-1/p}\notin L^p_{\rm loc}(S_u(0,1))$. Every subsection occurs among the rescaled domains just considered, so $\varepsilon_p^{\rm opt}\le\sup_{c\ge0}\delta_{E_{1/p,c}}$. Combining this estimate with Corollary~\ref{cor:necessary-thresholds} proves \eqref{upper}.
\end{proof}

\begin{prop}[Sharpness of the distribution estimate]\label{prop:distribution-sharp}
For every $n\ge2$ there exists $p_n>1$ such that for every $p\ge p_n$
there is a strictly convex $C^1$ Aleksandrov solution on $\rn$ with
$1/2\le f\le3/2$ almost everywhere and $c_n/p<\varepsilon\le C_n/p$
in \eqref{eq:small-osc-def} for $S_0:=S_u(0,4)$.
Put $D:=S_0^{1/8}$, $W:=\|D^2u\|$ and $W_D:=\fint_D W\dx$. Then
\begin{equation}\label{eq:distribution-sharp}
 \frac{|\{x\in D:W(x)>tW_D\}|}{|D|}\asymp_n t^{-p}
 \qquad\forall\,t\ge2 .
\end{equation}
Moreover, $\|f-1\|_{L^\infty(\rn)}\le C_n/p$.
\end{prop}
\begin{proof}
Following the anisotropic dilations in \cite[Example~1]{Wang}, set
$\mathcal D_r:=\operatorname{diag}(r^{1+s},r^{1-s})$ for $r>0$ and $|s|\le1/4$.
For $z\in\mathbb R^2\setminus\{0\}$ let $\rho(z)$ be the unique positive
root of $|\mathcal D_r^{-1}z|^2=1$. Indeed,
$z_1^2r^{-2(1+s)}+z_2^2r^{-2(1-s)}$ has negative derivative and decreases
from infinity to zero. Put $\rho(0):=0$ and $v_s(z):=\rho(z)^2/2$.
Thus $v_s$ is smooth in $(s,z)$ off $z=0$ by the implicit function theorem. Since $v_0(z)=|z|^2/2$, boundedness of $\partial_s D^2v_s$ on
$[-1/4,1/4]\times\partial B_1$ yields
\begin{equation}\label{eq:tail-circle}
 \|D^2v_s(\omega)-I\|\le C|s|\qquad\forall\,|\omega|=1 .
\end{equation}
Differentiating $v_s(\mathcal D_r z)=r^2v_s(z)$ at $z=\omega$ yields
\begin{equation}\label{eq:tail-scaling}
 \nabla v_s(\mathcal D_r\omega)=r^2\mathcal D_r^{-1}\nabla v_s(\omega)
 \quad\text{and}\quad
 D^2v_s(\mathcal D_r\omega)=r^2\mathcal D_r^{-1}D^2v_s(\omega)\mathcal D_r^{-1}.
\end{equation}
Take $s:=1/p$ with $p$ sufficiently large. For $0<r\le1$,
$|\mathcal D_r\omega|\ge r^{1+s}$, so both
$v_s(\mathcal D_r\omega)/|\mathcal D_r\omega|$ and
$|\nabla v_s(\mathcal D_r\omega)|$ are $O(r^{1-s})$.
Thus $v_s\in C^1(\mathbb R^2)$ and $\nabla v_s(0)=0$.
By \eqref{eq:tail-circle} and \eqref{eq:tail-scaling}, $D^2v_s>0$ off zero.
The derivative along each line is continuous and strictly increasing on
either side of any crossing of zero. Hence $v_s$ is strictly convex.

Put $u(z,z'):=v_s(z)+|z'|^2/2$ for $z'\in\mathbb R^{n-2}$,
omitting the last term for $n=2$. The gradient is injective and maps
$\{z=0\}$ into itself. Change of variables off this null set gives
$d\mu_u=f\dx$ with $f=\det D^2u$ almost everywhere.
Since $\det\mathcal D_r=r^2$, \eqref{eq:tail-scaling} preserves the determinant.
Thus \eqref{eq:tail-circle} implies $\|f-1\|_\infty\le C_ns\le1/2$.
On $D=\{\rho(z)^2+|z'|^2<1\}$ the largest eigenvalue of
$r^2\mathcal D_r^{-2}$ at $r=\rho(z)>0$ is $r^{-2s}$. Therefore
\begin{equation}\label{eq:tail-radius}
 (1-Cs)\rho(z)^{-2s}\le W(z,z')\le(1+Cs)\rho(z)^{-2s}
 \qquad\text{a.e. in }D .
\end{equation}
Since $|\{\rho<R\}|=\pi R^2$ in the plane, integration in $z'$ yields, for $0<R\le1$,
\begin{equation}\label{eq:tail-vol}
 \frac{|\{x\in D:\rho(z)<R\}|}{|D|}
 =\frac n2\int_0^{R^2}(1-v)^{(n-2)/2}\,dv
 =1-(1-R^2)^{n/2}\in[R^2,nR^2/2].
\end{equation}
Integrate \eqref{eq:tail-vol} at $R=t^{-1/(2s)}$ for $t\ge1$ to obtain
\[
 0\le\fint_D(\rho(z)^{-2s}-1)\dx
 \le\frac n2\int_1^\infty t^{-1/s}\,dt=\frac{ns}{2(1-s)} .
\]
Hence $W_D=1+O_n(s)$ by \eqref{eq:tail-radius}. For $t\ge2$ set
$R_\pm:=((1\pm C_ns)/t)^{1/(2s)}$, increasing $C_n$ and taking
$p_n\ge2C_n$. Then \eqref{eq:tail-radius} implies, up to null sets,
\[
 D\cap\{\rho<R_-\}\subset D\cap\{W>tW_D\}\subset D\cap\{\rho<R_+\}.
\]
Apply \eqref{eq:tail-vol} at $R_\pm$. Since
$|\log(1\pm C_ns)|\le2C_ns$, both $R_\pm^2$ are comparable to $t^{-p}$
with dimensional constants. This proves \eqref{eq:distribution-sharp}.

By \eqref{eq:distribution-sharp},
$\fint_D(W/W_D)^p\dx\ge c(n)p\int_2^\infty dt/t=\infty$,
so \thmref{thm:rh} forces $\varepsilon>c_n/p$.
Since $1/2\le f\le3/2$, Remark~\ref{rem:huang-interior-lp} yields
$\delta_R\le(2/n)\operatorname{mosc}^{(n)}_R f\le(4/n)\|f-1\|_\infty$
on every section $R$, so \eqref{eq:small-osc-def} yields $\varepsilon\le C_n/p$.
\end{proof}

\end{document}